\documentclass[11pt]{article}
\usepackage[T1]{fontenc}
\usepackage[a4paper,margin=1in]{geometry}
\usepackage{amsmath,amssymb,amsthm,mathtools,microtype,longtable,array}
\usepackage[colorlinks=true,linkcolor=blue,citecolor=blue,urlcolor=blue]{hyperref}
\numberwithin{equation}{section}
\newtheorem{theorem}{Theorem}[section]
\newtheorem{proposition}[theorem]{Proposition}
\newtheorem{lemma}[theorem]{Lemma}
\newtheorem{corollary}[theorem]{Corollary}
\theoremstyle{remark}
\newtheorem{remark}[theorem]{Remark}
\newcommand{\E}{\mathbb E}
\allowdisplaybreaks[2]
\title{\bfseries A sharp Sobolev trace inequality in the unit ball}
\author{Yimei Li}
\hypersetup{pdfauthor={Yimei Li}}
\date{}
\begin{document}
\maketitle
\begin{abstract}
For $n\ge2$, we establish the sharp Sobolev trace inequality
\[
 \|u\|_{\frac{2n}{n-1}}^2\le \|u\|_2^2+
 \frac{2^{1-\frac{1}{n}}}{n-1}\langle u,\Lambda u\rangle
\]
for every $u\in H^{1/2}(\mathbb S^n)$ satisfying
$\int_{\mathbb S^n}\xi |u|^{\frac{2n}{n-1}}\,d\sigma=0$.
Here $\Lambda$ is the Dirichlet-to-Neumann operator for the unit ball $B^{n+1}$,
and the norms and the pairing $\langle u,\Lambda u\rangle$ use the normalized surface
measure $d\sigma$ on $\mathbb S^n$.
Both coefficients are optimal, and equality holds if and only if $u$ is constant.
Our inequality sharpens the estimate of Chen--Wei--Wu~\cite{CWW} by removing $\varepsilon$
from the coefficient of $\langle u,\Lambda u\rangle$ and replacing $C_\varepsilon\|u\|_2^2$
by $\|u\|_2^2$.
It is the trace analogue of the sharp gradient inequality
on the sphere under a similar condition, proved by Wei--Yan--Ye~\cite{WYY}.
\end{abstract}



\section{Introduction}\label{sec:intro}

For $n\ge2$, let $B^{n+1}=\{X\in\mathbb R^{n+1}:|X|<1\}$ and $\mathbb S^n=\partial B^{n+1}$.
On $\mathbb S^n$, we use the normalized surface measure
\begin{equation}\label{def:measures}
 d\sigma=\frac{dS}{|\mathbb S^n|},\qquad |\mathbb S^n|=\int_{\mathbb S^n}dS,
\end{equation}
where $dS$ is surface area measure. Writing $\xi=(\xi_1,\ldots,\xi_{n+1})$ for a point of $\mathbb S^n$, we use
\begin{equation}\label{def:norms}
 \int f:=\int_{\mathbb S^n} f(\xi)\,d\sigma(\xi),\qquad
 \|f\|_\ell=\left(\int |f|^\ell\right)^{1/\ell},\quad 1\le\ell<\infty.
\end{equation}
Let $\operatorname{Tr}$ denote the Sobolev trace. We use the trace space and its dual
\begin{equation}\label{def:trace-space}
 H^{1/2}(\mathbb S^n)=\operatorname{Tr}H^1(B^{n+1};\mathbb R),\qquad
 H^{-1/2}(\mathbb S^n)=\bigl(H^{1/2}(\mathbb S^n)\bigr)^*.
\end{equation}
By the Sobolev trace theorem and the Lax--Milgram theorem, every $u\in H^{1/2}(\mathbb S^n)$
has a unique harmonic extension $U_u\in H^1(B^{n+1})$ satisfying
\begin{equation}\label{def:harmonic}
 \Delta U_u(X)=0\quad(X\in B^{n+1}),\qquad
 \operatorname{Tr}U_u=u.
\end{equation}
Define the Dirichlet-to-Neumann operator
$\Lambda:H^{1/2}(\mathbb S^n)\to H^{-1/2}(\mathbb S^n)$
as
\begin{equation}\label{def:DN}
 \langle u,\Lambda g\rangle
 =\frac1{|\mathbb S^n|}\int_{B^{n+1}}\nabla U_u\cdot\nabla U_g\,dx,
 \qquad u,g\in H^{1/2}(\mathbb S^n).
\end{equation}
For smooth $g$, $\Lambda g=\partial_{\mathbf n}U_g$, where $\mathbf n(\xi)=\xi$
is the outward unit normal. Taking $g=u$ in \eqref{def:DN} gives
\begin{equation}\label{def:dirichlet-integral}
 \langle u,\Lambda u\rangle
 =\frac1{|\mathbb S^n|}\int_{B^{n+1}}|\nabla U_u|^2\,dx.
\end{equation}

Escobar \cite{Escobar} determined the sharp constant and the cases of equality for the critical trace inequality on the half-space.
For $u\in H^{1/2}(\mathbb S^n)$, Beckner's inequality \cite{Beckner} and \eqref{def:dirichlet-integral} give
\begin{equation}\label{eq:classical}
 \|u\|_{\frac{2n}{n-1}}^2\le\|u\|_2^2+\frac{2}{n-1}\langle u,\Lambda u\rangle.
\end{equation}
For $u\in H^{1/2}(\mathbb S^n)$ with $\int\xi|u|^{2n/(n-1)}=0$ and any $\varepsilon>0$,
Chen--Wei--Wu \cite{CWW} proved
\begin{equation}\label{eq:CWW}
 \|u\|_{\frac{2n}{n-1}}^2\le C_\varepsilon\|u\|_2^2+
 \left(\frac{2^{1-\frac{1}{n}}}{n-1}+\varepsilon\right)
 \langle u,\Lambda u\rangle,
\end{equation}
where $C_\varepsilon=C(n,\varepsilon)>0$.
Nazaret \cite{Nazaret} proved related sharp trace inequalities on the half-space. Li and Zhu \cite{LiZhu} and Jin and Xiong \cite{JinXiong} studied such inequalities on compact manifolds with boundary, and Ache and Chang \cite{AcheChang} proved a sharp fourth-order trace inequality on the ball.

For $n\ge3$ and $u\in H^1(\mathbb S^n)$, stereographic projection gives the
Aubin--Talenti inequality \cite{Aubin76,Talenti} on $\mathbb S^n$
\[
 \|u\|_{\frac{2n}{n-2}}^2
 \le \|u\|_2^2+\frac{4}{n(n-2)}
       \int_{\mathbb S^n}|\nabla_Su|^2\,d\sigma,
\]
where $\nabla_S$ is the spherical gradient and $d\sigma$ is the normalized
measure in \eqref{def:measures}.
Under $\int_{\mathbb S^n}\xi|u|^{2n/(n-2)}\,d\sigma=0$, Aubin \cite{Aubin79}
reduced the coefficient of $\int_{\mathbb S^n}|\nabla_Su|^2\,d\sigma$ to $2^{2-2/n}/[n(n-2)]+\varepsilon$ for arbitrarily small $\varepsilon>0$, with a coefficient of $\|u\|_2^2$ that depends on $\varepsilon$.
For extensions to polynomial constraints and compact manifolds, see \cite{HW,Putterman,SunZou}.
For $n\ge3$ and $u\in H^1(\mathbb S^n)$ with $\int\xi|u|^{2n/(n-2)}=0$,
Frank--Jin--Wang--Xiong \cite{FJWX} proved
\[
 \|u\|_{\frac{2n}{n-2}}^2
 \le B_n\|u\|_2^2+\frac{2^{2-\frac{2}{n}}}{n(n-2)}
       \int_{\mathbb S^n}|\nabla_Su|^2\,d\sigma,
\]
where $B_n<\infty$ depends only on $n$. The gradient coefficient is optimal. Their proof combines stereographic averaging with quantitative stability of the Euclidean Sobolev inequality \cite{BianchiEgnell,FigalliZhang}.
Zhou and Zou \cite{ZZconstraints} obtained the optimal gradient coefficient with a finite $L^2$ coefficient under integral conditions of orders one, two and three.
On closed manifolds, see \cite{HebeyVaugon,AubinLi,Druet} for bounds on the $L^2$ coefficient when the gradient coefficient is sharp.
Under the integral condition, Chang and Yang \cite{ChangYang} and Li \cite{Li96} reduced the gradient coefficient while keeping the $L^2$ coefficient equal to $1$.
Wei--Yan--Ye \cite{WYYeven} obtained both optimal coefficients for functions satisfying $u(-\xi)=u(\xi)$ and for axially symmetric functions satisfying the integral condition.
For $n\ge3$ and $u\in H^1(\mathbb S^n)$ with $\int\xi |u|^{2n/(n-2)}=0$,
Wei--Yan--Ye \cite{WYY} proved
\begin{equation}\label{eq:WYY}
 \|u\|_{\frac{2n}{n-2}}^2
 \le\|u\|_2^2+\frac{2^{2-\frac{2}{n}}}{n(n-2)}
       \int_{\mathbb S^n}|\nabla_Su|^2\,d\sigma.
\end{equation}
Both coefficients in \eqref{eq:WYY} are optimal, and equality holds precisely for constants.
We now turn to the trace inequality.

\begin{theorem}\label{thm:main}
Let $n\ge2$. Use $d\sigma$ and $\|\cdot\|_\ell$ from \eqref{def:measures} and \eqref{def:norms},
and $H^{1/2}(\mathbb S^n)$ and $\Lambda$ from \eqref{def:trace-space} and \eqref{def:DN}. For every $u\in H^{1/2}(\mathbb S^n)$ satisfying
$\int_{\mathbb S^n}\xi |u|^{\frac{2n}{n-1}}\,d\sigma=0$, we have
\begin{equation}\label{eq:main}
 \|u\|_{\frac{2n}{n-1}}^2\le \|u\|_2^2+
       \frac{2^{1-\frac{1}{n}}}{n-1}\langle u,\Lambda u\rangle .
\end{equation}
Both coefficients are optimal, and equality holds if and only if $u$ is constant.
\end{theorem}

\begin{remark}
Theorem~\ref{thm:main} sharpens the estimate of Chen--Wei--Wu
\cite[Theorem~6(ii)]{CWW} by removing $\varepsilon$ from the coefficient of
$\langle u,\Lambda u\rangle$ in \eqref{eq:CWW} and replacing $C_\varepsilon$ by $1$.
The centering condition reduces the coefficient of $\langle u,\Lambda u\rangle$
in Beckner's inequality \eqref{eq:classical} by a factor of $2^{-1/n}$.
For the spherical gradient, Wei--Yan--Ye \cite[Theorem~1.1]{WYY}
obtained the corresponding factor $2^{-2/n}$ in \eqref{eq:WYY}.
In both cases the optimal coefficient of $\|u\|_2^2$ is $1$.
\end{remark}

\textit{Proof outline for Theorem~\ref{thm:main}.}
For $u\in H^{1/2}(\mathbb S^n)$, denote the right-hand side of \eqref{eq:main} by
\begin{equation}\label{def:quadratic-energy}
 \mathcal E(u)=\|u\|_2^2+\frac{2^{1-1/n}}{n-1}\langle u,\Lambda u\rangle .
\end{equation}
By homogeneity, we may normalize $\int |u|^{2n/(n-1)}=1$.
We then need to show that $\mathcal E(u)\ge1$ under the  condition
$\int\xi|u|^{2n/(n-1)}=0$. The constant function $u\equiv1$ gives equality.

\textbf{1. Minimization over pairs $(u,\eta)$ (Section~\ref{sec:compactness}).}
A minimizing sequence may have a weak limit $u$ that fails to satisfy the two
constraints in \eqref{eq:original-minimum}. To account for the lost mass and its first moment,
we introduce the discrete measure $\eta=\sum_j\rho_j\delta_{e_j}$ from
\eqref{def:discrete-measure}, with $e_j\in\mathbb S^n$ and $\rho_j>0$.
We impose \eqref{eq:mx-constraints} on the pair $(u,\eta)$.
Theorem~\ref{thm:reduction} gives a minimizer of \eqref{eq:relaxed-minimum}.
If both $u$ and $\eta$ were nonzero, varying them together would give a negative
second variation by Proposition~\ref{prop:no-mixed-minimizer}.
If $u=0$, then
$\eta=(\delta_e+\delta_{-e})/2$ for some $e\in\mathbb S^n$ by Theorem~\ref{thm:reduction}(i), and
$2^{-1/n}\sum_j\rho_j^{(n-1)/n}=2^{1-1/n}(1/2)^{(n-1)/n}=1$. If $\eta=0$, then $u$ is a smooth positive
solution of the Euler--Lagrange equation \eqref{def:critical-f} and satisfies
the stability condition \eqref{def:stability-f}.

\textbf{2. Choosing an admissible variation (Section~\ref{sec:variations}).}
When $\eta=0$, choose a unit eigenvector $e$ of $M$ in \eqref{def:integrals}
with $Me=\lambda e$ and set $x=e\cdot\xi$.
We add a multiple of $xu$ to the conformal variation $Z_e$ in \eqref{def:conformal-generator}
to obtain $\Phi_e$ in the tangent space $\mathcal T_u$ defined in \eqref{def:tangent-space}.
By Lemma~\ref{lem:constrained-variations} and \eqref{def:stability-f},
with $a=\mathcal E(u)$ in \eqref{def:quadratic-form}, we have
\[
 Q(\Phi_e,\Phi_e)\ge0,\qquad
 \Phi_e=\nabla_S x\cdot\nabla_S u-\frac{n-1}{2}xu
       +\frac{(n-1)(1-\lambda)}{2n\lambda}\,xu .
\]

\textbf{3. Proving $u\equiv1$ when $\eta=0$ (Sections~\ref{sec:high}--\ref{sec:two-cases}).}
Suppose $\eta=0$ and $u$ is nonconstant.
Let $m=\lambda_{\max}(M)$ as in \eqref{def:integrals} and choose $e\in\mathbb S^n$ with $Me=me$.
Let $r$ be as in \eqref{def:directional}. For $n=3$, Lemma~\ref{lem:three-r} gives $r<7/10$.
If $n\ge4$, or if $n=3$ and $m\ge3/10$, we obtain $Q(\Phi_e,\Phi_e)<0$,
contrary to Step~2.

If $n=3$ and $m<3/10$, we choose an orthonormal basis $e_1,\ldots,e_4$
with $Me_i=\lambda_i e_i$. Let $T_i$ be $T$ in \eqref{def:directional} for $e=e_i$.
In the weighted sum \eqref{eq:three-weighted-sum}, $\sum_{i=1}^4T_i=0$.
With $\omega(\lambda_i)>0$ from \eqref{def:three-weights}, we obtain
$\sum_{i=1}^4\omega(\lambda_i)Q(\Phi_{e_i},\Phi_{e_i})<0$, again contradicting Step~2.

For $n=2$ and $m\le2/3$, the first spherical harmonic estimate in
Theorem~\ref{thm:two-first-r} gives $r<3/4$, which contradicts the dual estimate
\eqref{eq:dual-j01} by Lemma~\ref{lem:low-exclusion}.
Lemma~\ref{lem:middle-exclusion} uses $r>3/8$ when $2/3<m\le6/7$, and
Lemma~\ref{lem:upper-exclusion} uses $r>8(1-m)/3$ when $6/7<m<1$.
Both lemmas conclude $Q(\Phi_e,\Phi_e)<0$, contrary to Step~2.
The cutoffs $2/3$ and $6/7$ are chosen to suit the estimates in each range, and their optimality is left open.

Thus if $\eta=0$, then $u$ is constant, and $\int u^{2n/(n-1)}=1$ gives $u\equiv1$.
Hence $I_*=\mathcal E(u)=\mathcal E(1)=1$ by \eqref{eq:relaxed-minimum}.
For $u=0$, Step~1 already gives $I_*=1$.
Homogeneity and \eqref{eq:absolute-value} give \eqref{eq:main} and its equality cases.
We conclude by proving that both coefficients are optimal.

For $n=2$, Theorem~\ref{thm:main} and the Dirichlet principle give the following corollary with $d\sigma=dS/(4\pi)$.

\begin{corollary}\label{cor:ball}
For every $v\in H^1(B^3)$ whose trace $u=\operatorname{Tr}v$ in \eqref{def:trace-space} satisfies
$\int_{\mathbb S^2}\xi|u|^4\,dS=0$, with $dS$ as in \eqref{def:measures}, we have
\begin{equation}\label{eq:ball-original}
 \left(\int_{\mathbb S^2}|u|^4\,dS\right)^{\frac{1}{2}}
 \le \frac{1}{\sqrt{2\pi}}\int_{B^3}|\nabla v|^2\,dx
          +\frac{1}{2\sqrt\pi}\int_{\mathbb S^2}|u|^2\,dS.
\end{equation}
Both coefficients are optimal, and equality holds if and only if $v$ is constant.
\end{corollary}

Section~\ref{sec:preliminaries} collects the preliminary estimates and identities.
Sections~\ref{sec:compactness} and~\ref{sec:variations} establish the variational
reduction and the stability estimates, respectively.
Sections~\ref{sec:high}, \ref{sec:four}, and~\ref{sec:three} treat $n\ge5$, $n=4$,
and $n=3$, respectively. Section~\ref{sec:two} develops the spectral and dual
estimates for $n=2$, and Section~\ref{sec:two-cases} applies them to complete the
classification. In Section~\ref{sec:main-proofs}, we prove Theorem~\ref{thm:main}
and Corollary~\ref{cor:ball}.

\section{Preliminaries}\label{sec:preliminaries}

For $j\ge0$, let $\mathcal H_j$ be the space of spherical harmonics of degree $j$.
For $u\in L^2(\mathbb S^n,d\sigma)$, write
\begin{equation}\label{def:harmonic-projection}
 u_j=\operatorname{proj}_{\mathcal H_j}u,\qquad u=\sum_{j\ge0}u_j\quad\text{in }L^2(d\sigma).
\end{equation}
The homogeneous harmonic polynomial with boundary value $u_j$ solves \eqref{def:harmonic}, so
\[
 U_{u_j}(r\xi)=r^ju_j(\xi),\qquad 0\le r<1,\quad \xi\in\mathbb S^n.
\]
Taking the normal derivative and using orthogonality give, for
$u\in H^{1/2}(\mathbb S^n)$,
\begin{equation}\label{def:harmonics}
 \Lambda u_j=ju_j,\qquad
 \langle u,\Lambda u\rangle=\sum_{j\ge0}j\|u_j\|_2^2 .
\end{equation}

\begin{lemma}\label{lem:spectral-kernel}
For $u\in H^{1/2}(\mathbb S^n)$, $\Lambda$ in \eqref{def:DN} satisfies
\begin{equation}\label{eq:absolute-value}
 \langle |u|,\Lambda|u|\rangle\le\langle u,\Lambda u\rangle,
\end{equation}
with equality if and only if $u\ge0$ a.e. or $u\le0$ a.e. on $\mathbb S^n$.
If $u\ge0$ and $e\in\mathbb S^n$, then with $u_j$ from \eqref{def:harmonic-projection} we have
\begin{equation}\label{eq:coordinate-bound}
 0\le \langle (e\cdot\xi)u,\Lambda((e\cdot\xi)u)\rangle-\langle (e\cdot\xi)^2u,\Lambda u\rangle
 \le\sum_{j\ge0}\frac{\|u_j\|_2^2}{2j+n+1}.
\end{equation}
\end{lemma}
\begin{proof}
For $0<s<1$ and $f\in L^1(\mathbb S^n)$, define
\begin{equation}\label{def:poisson-operator}
 T_sf(\xi)=\int_{\mathbb S^n}p_s(\xi,\eta)f(\eta)\,d\sigma(\eta),\qquad
 p_s(\xi,\eta)=\frac{1-s^2}{|s\xi-\eta|^{n+1}},\qquad A_s=\frac{I-T_s}{1-s}.
\end{equation}
For $f\in H^{1/2}(\mathbb S^n)$, the Poisson formula gives $T_sf(\xi)=U_f(s\xi)$,
where $U_f$ is the harmonic extension in \eqref{def:harmonic}.
By \eqref{def:harmonic-projection} and \eqref{def:harmonics}, $T_sf_j=s^jf_j$,
so $T_s=e^{(\log s)\Lambda}$ on $L^2(\mathbb S^n)$.
For $f,g\in H^{1/2}(\mathbb S^n)$, the bound $0\le(1-s^j)/(1-s)\le j$
and Cauchy--Schwarz allow us to apply dominated convergence.
As $s\uparrow1$, we have
\[
 \langle f,A_sg\rangle
 =\sum_{j\ge1}\frac{1-s^j}{1-s}\langle f_j,g_j\rangle
 \longrightarrow\langle f,\Lambda g\rangle .
\]
Let $U=U_u$ be as in \eqref{def:harmonic}. Since $|U|\in H^1(B^{n+1})$ has trace $|u|$,
we may let $s\uparrow1$ in the identity
\[
 \langle u,A_su\rangle-\langle |u|,A_s|u|\rangle
 =4\iint_{\{u(\xi)>0,\,u(\eta)<0\}}
 \frac{p_s(\xi,\eta)}{1-s}|u(\xi)u(\eta)|\,d\sigma(\xi)d\sigma(\eta),
\]
which follows from the symmetry of $p_s$. Since $p_s/(1-s)\ge(1+s)^{-n}\ge2^{-n}$,
the limit is positive if $u$ changes sign and zero otherwise. This proves
\eqref{eq:absolute-value} and its equality statement.

Write
\begin{equation}\label{def:ball-measure}
 B=B^{n+1},\qquad d\bar X=\frac{dX}{|\mathbb S^n|},\qquad x(X)=e\cdot X.
\end{equation}
For $u\ge0$, the symmetry $p_s(\xi,\eta)=p_s(\eta,\xi)$ gives
\[
 \begin{aligned}
 &\langle xu,A_s(xu)\rangle-\langle x^2u,A_su\rangle=\frac12\iint\frac{p_s(\xi,\eta)}{1-s}
 (x(\xi)-x(\eta))^2u(\xi)u(\eta)\,d\sigma(\xi)d\sigma(\eta)\ge0 .
 \end{aligned}
\]
Letting $s\uparrow1$ gives the lower bound in \eqref{eq:coordinate-bound}.
The Dirichlet principle for $xU$, weak harmonicity of $U$, and $|\nabla x|=1$ give
\[
 \begin{aligned}
 \langle xu,\Lambda(xu)\rangle-\langle x^2u,\Lambda u\rangle
 &\le\int_B\bigl(|\nabla(xU)|^2-\nabla(x^2U)\cdot\nabla U\bigr)\,d\bar X
 =\int_B U^2\,d\bar X\\
 &=\sum_{j\ge0}\|u_j\|_2^2\int_0^1r^{2j+n}\,dr
 =\sum_{j\ge0}\frac{\|u_j\|_2^2}{2j+n+1}.
 \end{aligned}
\]
For $j\ne k$, orthogonality gives $\int u_j u_k\,d\sigma=0$.
This proves the upper bound in \eqref{eq:coordinate-bound}.
\end{proof}
Replacing $u$ by $|u|$ also preserves both norms in \eqref{eq:main}
and the integral condition.

For nonconstant $u\in H^{1/2}(\mathbb S^n)$, let $U_u$ be its
harmonic extension from \eqref{def:harmonic}. With $d\bar X$ from \eqref{def:ball-measure} and $u_j$ from \eqref{def:harmonic-projection}, set
\begin{equation}\label{def:vector-spectral}
 V_0=\int_{B^{n+1}}X|\nabla U_u(X)|^2\,d\bar X,\qquad
 E_j=\frac{j\|u_j\|_2^2}{\langle u,\Lambda u\rangle}\quad(j\ge1).
\end{equation}
\begin{lemma}\label{lem:spectral-estimates}
Let $u\in H^{1/2}(\mathbb S^n)$ be nonconstant and $e\in\mathbb S^n$.
With $\Lambda$ from \eqref{def:DN} and $V_0,E_j$ from \eqref{def:vector-spectral}, we have
\begin{equation}\label{eq:vector-boundary}
 e\cdot V_0=\langle (e\cdot\xi)u,\Lambda u\rangle-\frac12\int (e\cdot\xi)u^2 .
\end{equation}
Also, $|V_0|\le \langle u,\Lambda u\rangle$ and
\begin{equation}\label{eq:spectral-vector}
 \frac{|V_0|}{\langle u,\Lambda u\rangle}\le\sum_{j\ge1}c_j\sqrt{E_jE_{j+1}},
 \qquad c_j=2\sqrt{\frac{j(j+n-1)}{(2j+n-1)(2j+n+1)}}.
\end{equation}
In particular,
\begin{equation}\label{eq:vector-harmonic-gain}
 \frac{|V_0|}{\langle u,\Lambda u\rangle}\le
 \begin{cases}
  1-\frac7{15}\displaystyle\sum_{j\ge1}\frac{E_j}{j},& n=2,\\[2pt]
  1-\frac12\displaystyle\sum_{j\ge1}\frac{E_j}{j},& n\ge3 .
 \end{cases}
\end{equation}
\end{lemma}
\begin{proof}
Take $\Lambda$ from \eqref{def:DN}, $d\bar X$ from \eqref{def:ball-measure} and $u_j$ from \eqref{def:harmonic-projection}.
By \eqref{def:harmonics} and \eqref{def:vector-spectral}, $\sum_{j\ge1}E_j=1$. For $U=U_u$ in \eqref{def:harmonic}, test with the extension $(e\cdot X)U$ of $(e\cdot\xi)u$. The divergence theorem applied to $U^2e$ gives
\[
 \langle(e\cdot\xi)u,\Lambda u\rangle
 =e\cdot V_0+\frac12\int_B e\cdot\nabla(U^2)\,d\bar X
 =e\cdot V_0+\frac12\int(e\cdot\xi)u^2 .
\]
Moreover, $|V_0|\le\int_B|X|\,|\nabla U|^2\,d\bar X\le\langle u,\Lambda u\rangle$.
By rotation, take $e=(0,\ldots,0,1)$, so $e\cdot\xi=\xi_{n+1}$.
Fix a spherical harmonic of degree $l\ge0$ on $\mathbb S^{n-1}$.
In the orthonormal basis of \cite[Theorem~1.5.1]{DaiXu}, let $Y_{j,l}$ denote
the corresponding harmonic of degree $j\ge l$ on $\mathbb S^n$.
The formula for Gegenbauer polynomials \cite[Section~18.9(i)]{DLMF} gives
\begin{equation}\label{def:coordinate-coefficients}
 \begin{aligned}
 \xi_{n+1}Y_{j,l}&=A_{j,l}Y_{j+1,l}+A_{j-1,l}Y_{j-1,l},\qquad j\ge l,\\
 A_{j,l}&=\sqrt{\frac{(j-l+1)(j+l+n-1)}{(2j+n-1)(2j+n+1)}},
 \qquad A_{l-1,l}=Y_{l-1,l}=0.
 \end{aligned}
\end{equation}
In \eqref{eq:vector-boundary}, the coefficient of $\int(e\cdot\xi)u_j u_{j+1}$ is
$j+(j+1)-1=2j$. Thus
\begin{equation}\label{eq:adjacent-vector}
 V_0=2\sum_{j\ge1}j\int\xi u_j u_{j+1}.
\end{equation}
The series converges absolutely since
$2j\|u_j\|_2\|u_{j+1}\|_2\le j\|u_j\|_2^2+(j+1)\|u_{j+1}\|_2^2$.
Since $(j+1)(j+n-1)-(j-l+1)(j+l+n-1)=l(l+n-2)\ge0$, \eqref{def:coordinate-coefficients} gives $A_{j,l}\le A_{j,0}$. Hence
\[
 \left|\int(e\cdot\xi)u_j u_{j+1}\right|\le A_{j,0}\|u_j\|_2\|u_{j+1}\|_2 .
\]
Dividing by $\langle u,\Lambda u\rangle$ and taking the supremum over $|e|=1$
gives \eqref{eq:spectral-vector} with $c_j=2A_{j,0}\sqrt{j/(j+1)}$.

To sum \eqref{eq:spectral-vector}, use the weighted arithmetic--geometric mean inequality
\[
 2c_j\sqrt{E_jE_{j+1}}\le
 \frac{j+1}{j}c_j^2 E_j+\frac{j}{j+1}E_{j+1},\qquad
 \frac{j+1}{j}c_j^2
 =1-\frac{(n-1)(n-3)}{(2j+n-1)(2j+n+1)}.
\]
For $n\ge3$, $\frac{j+1}{j}c_j^2\le1$. For $n=2$, $(2j+1)(2j+3)-15j=(j-1)(4j-3)\ge0$ gives $\frac{j+1}{j}c_j^2\le1+1/(15j)$.
Summing and using $\sum_{j\ge1}E_j=1$ and
$\sum_{j\ge1}jE_{j+1}/(j+1)=1-\sum_{j\ge1}E_j/j$ gives \eqref{eq:vector-harmonic-gain}.
\end{proof}

We now write the right sides of \eqref{eq:classical} and \eqref{eq:main} as quadratic forms.
Let $I$ be the identity and $\Lambda$ be as in \eqref{def:DN}. Define
\begin{align}
 P_1=I+\frac{2}{n-1}\Lambda,\label{def:P1}
\end{align}
and
\begin{align}
 L=2^{-1/n}P_1+(1-2^{-1/n})I
   =I+\frac{2^{1-1/n}}{n-1}\Lambda.\label{def:operators}
\end{align}
For $u\in H^{1/2}(\mathbb S^n)$, Beckner's inequality \eqref{eq:classical} reads
$\|u\|_{2n/(n-1)}^2\le\langle u,P_1u\rangle$.
By \eqref{def:quadratic-energy} and \eqref{def:operators}, $\mathcal E(u)=\langle u,Lu\rangle$.

The following lemma records an integration by parts formula and a conformal identity for $P_1$.

\begin{lemma}\label{lem:conformal-identities}
Let $u,F\in C^\infty(\mathbb S^n)$ with $u>0$.
Given $e\in\mathbb S^n$, set
\begin{equation}\label{def:conformal-generator}
 x(\xi)=e\cdot\xi,\qquad Z_e=\nabla_S x\cdot\nabla_Su-\frac{n-1}{2}xu .
\end{equation}
For $P_1$ as in \eqref{def:P1},
\begin{align}
 \int F u^{\frac{n+1}{n-1}}Z_e
 &=-\frac{n-1}{2n}\int(\nabla_S x\cdot\nabla_S F)u^{\frac{2n}{n-1}},
 \label{eq:conformal-ibp}\\
 P_1Z_e
 &=\nabla_S x\cdot\nabla_S(P_1u)-\frac{n+1}{2}xP_1u .
 \label{eq:conformal-cov}
\end{align}
\end{lemma}
\begin{proof}
Using \eqref{def:conformal-generator} and $\Delta_S x=-nx$, we obtain
$\frac{2n}{n-1}u^{\frac{n+1}{n-1}}Z_e=\operatorname{div}_S(u^{\frac{2n}{n-1}}\nabla_S x)$. Integration by parts gives
\eqref{eq:conformal-ibp}.

Let $\varphi_t$ and $J_t$ satisfy
\[
 \frac{d}{dt}\varphi_t(\xi)=\nabla_S x(\varphi_t(\xi)),\qquad
 \varphi_0(\xi)=\xi,\qquad \varphi_t^*d\sigma=J_t\,d\sigma.
\]
Here $\varphi_t^*$ denotes pullback by $\varphi_t$.
Since $\nabla_S^2 x=-xg_{\mathbb S^n}$, $\varphi_t$ is conformal.
For $P_1$ in \eqref{def:P1}, differentiate the covariance formula \cite[Section~2]{ChangGonzalez}
\[
 P_1\big(J_t^{\frac{n-1}{2n}}u\circ\varphi_t\big)
 =J_t^{\frac{n+1}{2n}}(P_1u)\circ\varphi_t
\]
at $t=0$. Differentiating $\varphi_t^*d\sigma=J_t\,d\sigma$ gives
\begin{equation}\label{eq:flow-jacobian-derivative}
 \left.\frac{d}{dt}J_t(\xi)\right|_{t=0}
 =\operatorname{div}_S(\nabla_S x)(\xi)=\Delta_S x(\xi)=-n x(\xi).
\end{equation}
Substituting \eqref{eq:flow-jacobian-derivative} and $J_0=1$ gives \eqref{eq:conformal-cov}.
\end{proof}

The following estimate extends the third moment bound of Wei--Yan--Ye
\cite[Lemma~2.4, (2.12)]{WYY} to any direction and any centered probability measure.

\begin{lemma}\label{lem:centered-vector-third}
Let $\mu$ be a probability measure on $\mathbb S^n$ satisfying $\int\xi\,d\mu=0$.
For $e\in\mathbb S^n$, write $x=e\cdot\xi$. Then
\begin{equation}\label{eq:centered-vector-third}
 \left|\int x^3\,d\mu\right|\le\left|\int \xi x^2\,d\mu\right|
 \le\left(\int x^2\,d\mu\right)\left(1-\int x^2\,d\mu\right).
\end{equation}
\end{lemma}
\begin{proof}
Set $v=x\xi-\bigl(\int x^2\,d\mu\bigr)e$.
Expanding the integrands and using $\int\xi\,d\mu=0$ and $\int x\,d\mu=0$, we get
\[
 \int\bigl(2(v\cdot\xi)v-|v|^2\xi\bigr)\,d\mu=\int x^2\xi\,d\mu,
 \qquad
 \int |v|^2\,d\mu=\left(\int x^2\,d\mu\right)\left(1-\int x^2\,d\mu\right).
\]
Since $|\xi|=1$, we have $|2(v\cdot\xi)v-|v|^2\xi|=|v|^2$.
The triangle inequality gives the upper bound, and taking the component
along $e$ gives the lower bound in \eqref{eq:centered-vector-third}.
\end{proof}

\section{Minimization over pairs \texorpdfstring{$(u,\eta)$}{(u, eta)}}\label{sec:compactness}

By \eqref{def:quadratic-energy} and \eqref{def:operators}, $\mathcal E(u)=\langle u,Lu\rangle$.
By homogeneity and \eqref{eq:absolute-value}, \eqref{eq:main} is equivalent to
\begin{equation}\label{eq:original-minimum}
 \inf\left\{\mathcal E(u): u\in H^{1/2}(\mathbb S^n),\ u\ge0,\
 \int u^{\frac{2n}{n-1}}=1,\ \int\xi u^{\frac{2n}{n-1}}=0\right\}=1.
\end{equation}
Following Wei--Yan--Ye \cite[Section~7]{WYY}, we consider measures of the form
\begin{equation}\label{def:discrete-measure}
 \eta=\sum_{j=1}^{J}\rho_j\delta_{e_j},\qquad e_j\in\mathbb S^n,\quad \rho_j>0.
\end{equation}
Here $J$ is a nonnegative integer or $\infty$, the points $e_j$ are distinct,
and $\delta_{e_j}$ is the Dirac measure at $e_j$. For $J=0$, we set $\eta=0$.
A pair $(u,\eta)$ is admissible if
$u\in H^{1/2}(\mathbb S^n)$, $u\ge0$ and
\begin{equation}\label{eq:mx-constraints}
 \int u^{\frac{2n}{n-1}}+\sum_j\rho_j=1,\qquad \int\xi u^{\frac{2n}{n-1}}+\sum_j\rho_j e_j=0.
\end{equation}
Suppose that, as $k\to\infty$, $u_k\rightharpoonup u$ in $H^{1/2}$ and
$|u_k-u|^{2n/(n-1)}d\sigma\rightharpoonup\eta$ with $\eta$ as in
\eqref{def:discrete-measure}. By \cite[Lemma~1]{CWW}, we have
\[
 \liminf_{k\to\infty}\mathcal E(u_k-u)
 \ge 2^{-\frac{1}{n}}\sum_{j=1}^{J}\rho_j^{\frac{n-1}{n}}.
\]
We therefore minimize over all admissible pairs and set
\begin{equation}\label{eq:relaxed-minimum}
 I_*=\inf_{(u,\eta)}\left\{\mathcal E(u)+2^{-\frac{1}{n}}\sum_j\rho_j^{\frac{n-1}{n}}\right\}.
\end{equation}
For every $u$ in \eqref{eq:original-minimum}, $(u,0)$ is admissible, so $I_*\le\mathcal E(u)$. In particular, $I_*\le\mathcal E(1)=1$.
Thus it suffices to prove $I_*=1$ in \eqref{eq:relaxed-minimum}.

Let $u\in H^{1/2}(\mathbb S^n)$ be nonnegative and let $a+b\cdot\xi$ be an affine
coefficient, with $a\in\mathbb R$ and $b\in\mathbb R^{n+1}$.
Using $L$ from \eqref{def:operators}, define
\begin{equation}\label{def:quadratic-form}
 Q(v,w)=\langle v,Lw\rangle-\frac{n+1}{n-1}
 \int(a+b\cdot\xi)u^{\frac{2}{n-1}}vw,
 \qquad v,w\in H^{\frac{1}{2}}(\mathbb S^n),
\end{equation}
and
\begin{equation}\label{def:tangent-space}
 \mathcal T_u=\left\{v\in H^{\frac{1}{2}}(\mathbb S^n):\int u^{\frac{n+1}{n-1}}v=0,
 \quad\int\xi u^{\frac{n+1}{n-1}}v=0\right\}.
\end{equation}

The next theorem reduces the proof of $I_*=1$ to showing that $u\equiv1$
for every minimizer $(u,\eta)$ with $u\not\equiv0$.

\begin{theorem}\label{thm:reduction}
The infimum $I_*$ in \eqref{eq:relaxed-minimum} is attained.
Let $(u,\eta)$ be any minimizer, with $\eta$ as in \eqref{def:discrete-measure}.
\begin{enumerate}
\renewcommand{\labelenumi}{(\roman{enumi})}
\item If $u=0$, then $\eta=(\delta_e+\delta_{-e})/2$ for some $e\in\mathbb S^n$.
Then $I_*=1$.
\item If $u\ne0$, then $\eta=0$ and $u$ is smooth and strictly positive.
With $L$ and $\mathcal E$ from \eqref{def:operators} and \eqref{def:quadratic-energy}, we have $\mathcal E(u)\le1$ and, for some $b\in\mathbb R^{n+1}$,
\begin{equation}\label{def:critical-f}
 Lu=(\mathcal E(u)+b\cdot\xi)u^{\frac{n+1}{n-1}},\qquad
 \int u^{\frac{2n}{n-1}}=1,\qquad \int\xi u^{\frac{2n}{n-1}}=0,
\end{equation}
and, for $Q$ in \eqref{def:quadratic-form} with $a=\mathcal E(u)$ and $\mathcal T_u$ in \eqref{def:tangent-space},
\begin{equation}\label{def:stability-f}
 Q(v,v)\ge0,\qquad v\in\mathcal T_u.
\end{equation}
\end{enumerate}
\end{theorem}
\begin{proof}
Lemma~\ref{lem:relaxed-attainment} proves existence, $I_*\le1$ in \eqref{eq:relaxed-minimum}, and (i) for $u=0$.
If $u\not\equiv0$, Proposition~\ref{prop:no-mixed-minimizer} gives $\eta=0$ in \eqref{def:discrete-measure}.
Lemma~\ref{lem:relaxed-stationarity} and Corollary~\ref{cor:relaxed-alternatives}(ii) then give (ii).
\end{proof}

We now prove the results used in Theorem~\ref{thm:reduction}.

\subsection{Existence and first variation}

\begin{lemma}\label{lem:relaxed-attainment}
The infimum $I_*$ in \eqref{eq:relaxed-minimum} is attained and $I_*\le1$. For any minimizer $(u,\eta)$, $\eta=\rho_1\delta_{e_1}+\rho_2\delta_{e_2}$
for some $\rho_1,\rho_2\ge0$ and $e_1,e_2\in\mathbb S^n$. If $u=0$, then
$\eta=(\delta_e+\delta_{-e})/2$ for some $e\in\mathbb S^n$ and $I_*=1$.
\end{lemma}
\begin{proof}
Write $q=(n-1)/n$.
By \eqref{eq:relaxed-minimum} and \eqref{def:quadratic-energy}, $(1,0)$ gives
$I_*\le\mathcal E(1)=1$.

\emph{Step 1. Reduce to two points.}
Let $J$ be the number of points in the representation \eqref{def:discrete-measure} of $\eta$.
Set
\begin{equation}\label{def:two-point-weights}
 s=\sum_{i=1}^{J}\rho_i,\qquad v=\sum_{i=1}^{J}\rho_i e_i,\qquad
 s_\pm=\frac{s\pm|v|}{2} .
\end{equation}
Choose $e\in\mathbb S^n$ with $|v|e=v$. Since $s_++s_-=s$ and $(s_+-s_-)e=v$,
replacing $\eta$ by $s_+\delta_e+s_-\delta_{-e}$ preserves \eqref{eq:mx-constraints}.
For each $i$, the triangle inequality gives
\[
 \rho_i=\Big|v-\sum_{j\ne i}\rho_j e_j\Big|\le |v|+s-\rho_i,\qquad \rho_i\le s_+.
\]
For $J=0,1$, we have $\sum_i\rho_i^q=s_+^q+s_-^q$. For $J\ge2$, let
$x=\rho_{i_0}=\max_i\rho_i$ and $F(t)=t^q+(s-t)^q$. Since $0<q<1$,
\[
 \begin{aligned}
 \sum_i\rho_i^q
 &\ge \left(\frac{s}{2}\right)^{q-1}\sum_i\rho_i
 =F\left(\frac{s}{2}\right)
 &&\left(x\le\frac{s}{2}\right),\\
 \sum_i\rho_i^q
 &\ge x^q+(s-x)^{q-1}\sum_{i\ne i_0}\rho_i=F(x)
 &&\left(x>\frac{s}{2}\right).
 \end{aligned}
\]
Since $F$ decreases on $[s/2,s]$ and $\max\{s/2,x\}\le s_+$,
\[
 \sum_i\rho_i^q\ge F\bigl(\max\{s/2,x\}\bigr)\ge F(s_+)=s_+^q+s_-^q .
\]
If $J\ge3$, at least one $\rho_i<s/2$ when $x\le s/2$, and
$\rho_i<s-x$ for all $i\ne i_0$ when $x>s/2$. Thus
$\sum_i\rho_i^q>s_+^q+s_-^q$ for $J\ge3$, and every minimizer has $J\le2$.

\emph{Step 2. Pass to the limit.}
By Step~1, we may choose a minimizing sequence
$(u^{(j)},\eta_j)$ with $u^{(j)}\ge0$ and
$\eta_j=s_{j,+}\delta_{e_j}+s_{j,-}\delta_{-e_j}$.
Let $u_k^{(j)}$ be the projections in \eqref{def:harmonic-projection}.
By \eqref{def:operators} and \eqref{def:harmonics},
$\sup_j\sum_{k\ge0}(1+k)\|u_k^{(j)}\|_2^2<\infty$.
By the compact embedding into $L^2$ and compactness of $[0,1]^2\times\mathbb S^n$,
we can choose a subsequence along which, as $j\to\infty$, we have
$u^{(j)}\to u\ge0$ a.e. and
\[
 u^{(j)}\overset{H^{1/2}}{\rightharpoonup}u,\qquad
 \|u^{(j)}-u\|_2\to0,\qquad
 s_{j,\pm}\to t_\pm,\quad e_j\to e .
\]
Set $h_j=u^{(j)}-u$. Since harmonic extension is bounded and linear,
$U_{h_j}\rightharpoonup0$ in $H^1(B^{n+1})$. The trace measures $|h_j|^{2n/(n-1)}d\sigma$
and the Dirichlet energy measures $\frac{2}{n-1}|\nabla U_{h_j}|^2\,d\bar X$
have bounded mass. Pass to a subsequence along which each converges weakly.
With \eqref{def:measures} and \eqref{def:ball-measure}, Chen--Wei--Wu
\cite[Lemma~1]{CWW} (see also \cite{Lions}) give
\begin{equation}\label{def:limit-measures}
 \begin{aligned}
 |h_j|^{\frac{2n}{n-1}}d\sigma &\rightharpoonup \nu=\sum_i s_i\delta_{z_i},\\
 \frac{2}{n-1}|\nabla U_{h_j}|^2\,d\bar X &\rightharpoonup\mu,
 &\mu(\overline{B^{n+1}})&\ge\sum_i s_i^q .
 \end{aligned}
\end{equation}
Here the $z_i\in\mathbb S^n$ are distinct and $s_i=\nu(\{z_i\})>0$.
The Br\'ezis--Lieb lemma \cite[Theorem~1]{BL}, applied to
$\psi^{(n-1)/(2n)}u^{(j)}$ for each continuous $\psi\ge0$ on $\mathbb S^n$,
gives the weak limit of $|u^{(j)}|^{2n/(n-1)}d\sigma$ using \eqref{def:limit-measures}.
The limits $s_{j,\pm}\to t_\pm$ and $e_j\to e$ give the weak limit of the discrete measures.
As $j\to\infty$ along the chosen subsequence, we therefore have
\[
 \begin{aligned}
 |u^{(j)}|^{\frac{2n}{n-1}}d\sigma
 &\rightharpoonup u^{\frac{2n}{n-1}}d\sigma+\nu,\\
 \eta_j &\rightharpoonup t_+\delta_e+t_-\delta_{-e}.
 \end{aligned}
\]
Set $\eta=\nu+t_+\delta_e+t_-\delta_{-e}$. Adding the two measures on each side,
\[
 |u^{(j)}|^{\frac{2n}{n-1}}d\sigma+\eta_j
 \rightharpoonup u^{\frac{2n}{n-1}}d\sigma+\eta .
\]
Passing to the limit in the integrals of $1$ and $\xi$ gives \eqref{eq:mx-constraints} for $(u,\eta)$.
Weak convergence gives $\langle h_j,Lu\rangle\to0$. Expanding $\mathcal E(u+h_j)$
and using $\|h_j\|_2\to0$ and \eqref{def:limit-measures} gives
\[
 \mathcal E(u^{(j)})=\mathcal E(u)+\mathcal E(h_j)+o(1),\qquad
 \lim_{j\to\infty}\mathcal E(h_j)=2^{-\frac{1}{n}}\mu(\overline{B^{n+1}}).
\]
If $z_i=\pm e$, then $\eta(\{z_i\})=s_i+t_\pm$ and
$(s_i+t_\pm)^q\le s_i^q+t_\pm^q$. Hence
\[
 \begin{aligned}
 I_*&\ge\mathcal E(u)+2^{-\frac{1}{n}}\Big(\sum_i s_i^q+t_+^q+t_-^q\Big)\\
 &\ge\mathcal E(u)+2^{-\frac{1}{n}}\sum_{z:\,\eta(\{z\})>0}\eta(\{z\})^q\ge I_* .
 \end{aligned}
\]
Thus $(u,\eta)$ attains the infimum in \eqref{eq:relaxed-minimum}.

\emph{Step 3. The case $u=0$.}
By Step~1, $\eta$ is supported on at most two points. Since $\sum_i\rho_i=1$
and $\sum_i\rho_i e_i=0$ by \eqref{eq:mx-constraints}, there are two points with
$e_2=-e_1$ and $\rho_1=\rho_2=1/2$. Hence $\eta=(\delta_{e_1}+\delta_{-e_1})/2$
and $I_*=2^{-1/n}2^{1-q}=1$.
\end{proof}

When $u\ne0$, the first variations in $u$, $\rho_i$, and $e_i$ give three equations
with the same Lagrange multipliers.
\begin{lemma}\label{lem:relaxed-stationarity}
Let $(u,\eta)$ minimize \eqref{eq:relaxed-minimum} with $u\not\equiv0$ and $\eta$ as in \eqref{def:discrete-measure}.
\begin{enumerate}
\renewcommand{\labelenumi}{(\roman{enumi})}
 \item The minimum is $I_*=\mathcal E(u)+2^{-1/n}\sum_i\rho_i^{(n-1)/n}\in(0,1]$,
with $\mathcal E$ from \eqref{def:quadratic-energy}. For $L$ in \eqref{def:operators},
there is a vector multiplier $b\in\mathbb R^{n+1}$ such that
\begin{equation}\label{eq:mx-stationary}
 Lu=(I_*+b\cdot\xi)u^{\frac{n+1}{n-1}}.
\end{equation}
For each $\rho_i>0$, we have
\begin{equation}\label{eq:point-stationarity}
 I_*+b\cdot e_i=(2\rho_i)^{-\frac{1}{n}},\qquad b=(b\cdot e_i)e_i.
\end{equation}
\item $u\in C^\infty(\mathbb S^n)$ and $\min_{\mathbb S^n}u>0$.
\end{enumerate}
\end{lemma}
\begin{proof}
\emph{(i) First variations.}
Take $\rho_i,e_i$ from \eqref{def:discrete-measure}.
We allow real-valued competitors $w$ and use $|w|^{2n/(n-1)}$ in
\eqref{eq:mx-constraints}. By \eqref{eq:absolute-value},
$\mathcal E(|w|)\le\mathcal E(w)$, so $(u,\eta)$ still minimizes
\eqref{eq:relaxed-minimum}. For the two integrals in \eqref{eq:mx-constraints}, set
\[
 \mathcal C(w)=\left(\int |w|^{\frac{2n}{n-1}},\ \int \xi |w|^{\frac{2n}{n-1}}\right),
 \qquad w\in H^{1/2}(\mathbb S^n).
\]
Since $2n/(n-1)>2$, $\mathcal C$ is $C^2$.
Suppose $(c,v)\in\mathbb R\times\mathbb R^{n+1}$ satisfies
\[
 0=\frac{n-1}{2n}(c,v)\cdot D\mathcal C(u)[\varphi]=
 \int(c+v\cdot\xi)u^{\frac{n+1}{n-1}}\varphi,\qquad \varphi\in H^{\frac{1}{2}}(\mathbb S^n).
\]
Test with $\varphi=(c+v\cdot\xi)u$ as in \cite[proof of Proposition~3.2]{WYYeven}. Then
\[
 \int(c+v\cdot\xi)^2u^{\frac{2n}{n-1}}=0.
\]
Since the integrand is nonnegative, $c+v\cdot\xi=0$ a.e. on $\{u>0\}$.
Let $\sigma$ be the normalized surface measure on $\mathbb S^n$ in \eqref{def:measures}.
If $(c,v)\ne(0,0)$, then
\[
 0<\sigma(\{u>0\})\le
 \sigma\bigl(\{\xi\in\mathbb S^n:c+v\cdot\xi=0\}\bigr)=0 .
\]
Hence $(c,v)=(0,0)$, so $D\mathcal C(u)\bigl(H^{1/2}(\mathbb S^n)\bigr)=\mathbb R^{n+2}$.
By the implicit function theorem, we can adjust $u$ in $n+2$ directions
to preserve the mass and centering constraints in \eqref{eq:mx-constraints}
as $\rho_i>0$ and $e_i\in\mathbb S^n$ vary locally.

Take $\mathcal E$ from \eqref{def:quadratic-energy} and $L$ from \eqref{def:operators}.
With $a,b$ as in \eqref{def:quadratic-form}, set
\begin{equation}\label{def:affine-multiplier}
 A(\xi)=a+b\cdot\xi,
\end{equation}
and write the Lagrangian as
\[
 \mathcal L=\mathcal E(u)+2^{-\frac{1}{n}}\sum_i\rho_i^{\frac{n-1}{n}}
 -\frac{n-1}{n}\left(\int A(\xi)|u|^{\frac{2n}{n-1}}
                 +\sum_i\rho_i A(e_i)-a\right).
\]
By the Lagrange multiplier theorem, there exist $a,b$ such that
\[
 \begin{aligned}
 \frac12 D_u\mathcal L[\varphi]
 &=\langle\varphi,Lu\rangle-\int A(\xi)u^{\frac{n+1}{n-1}}\varphi=0,\\
 \frac{n}{n-1}\partial_{\rho_i}\mathcal L
 &=(2\rho_i)^{-\frac{1}{n}}-A(e_i)=0,\\
 \frac{n}{n-1}D_{e_i}\mathcal L[w]
 &=-\rho_i b\cdot w=0 \qquad(w\perp e_i).
 \end{aligned}
\]
Take $\varphi=u$ in the first variational identity. By \eqref{eq:mx-constraints}
and $\partial_{\rho_i}\mathcal L=0$,
\[
 \mathcal E(u)=\int A(\xi)u^{\frac{2n}{n-1}}
 =a-\sum_i\rho_i A(e_i)
 =a-2^{-\frac{1}{n}}\sum_i\rho_i^{\frac{n-1}{n}} .
\]
Hence $a=I_*$. Since $u\ne0$, we have $\mathcal E(u)>0$, and
Lemma~\ref{lem:relaxed-attainment} gives $I_*\le1$.
With $a=I_*$, the three variational identities give
\eqref{eq:mx-stationary} and \eqref{eq:point-stationarity}.

\emph{(ii) Regularity and positivity.}
Let $U=U_u$ be the harmonic extension of $u$. With $A$ in
\eqref{def:affine-multiplier} and $a=I_*$, \eqref{def:operators} and
\eqref{eq:mx-stationary} give
\begin{equation}\label{def:regularity-coefficient}
 \Delta U(X)=0\quad(X\in B^{n+1}),\qquad
 \partial_\nu U=\Lambda u=Vu,\qquad
 V=\frac{n-1}{2^{1-1/n}}\big(A(\xi)u^{2/(n-1)}-1\big).
\end{equation}
Since $A$ is bounded, $|Vu|\le C(1+u^{(n+1)/(n-1)})$ on $\mathbb S^n$.
Applying Marino--Winkert \cite[Theorem~3.1 and Proposition~2.4]{MW} with $p=2$
gives $U\in L^\infty(B^{n+1})$ and $u\in L^\infty(\mathbb S^n)$.

Since $u$ and $V$ are bounded, $(I+\Lambda)u=(1+V)u\in L^\ell(\mathbb S^n)$
for every finite $\ell>n$. Elliptic estimates and Sobolev embedding
\cite[Sections~0.4 and~0.11]{TaylorPDO} give
\[
 u\in W^{1,\ell}(\mathbb S^n)\hookrightarrow C^{0,\alpha}(\mathbb S^n),
 \qquad 0<\alpha<1-n/\ell.
\]
Since $t\mapsto t^{(n+1)/(n-1)}$ is locally Lipschitz on $[0,\infty)$,
$(1+V)u\in C^{0,\alpha}$, hence $u\in C^{1,\alpha}$
by \cite[Section~2.2]{TaylorPDO}. As $u\ge0$ and $u\not\equiv0$, the Poisson integral formula gives $U>0$ in $B^{n+1}$.
At any $\xi_0$ with $u(\xi_0)=0$, the Hopf boundary lemma and \eqref{def:regularity-coefficient} would give
\[
 0>\partial_\nu U(\xi_0)=\Lambda u(\xi_0)=V(\xi_0)u(\xi_0)=0 .
\]
Thus $\min_{\mathbb S^n}u>0$. Since $t\mapsto t^{(n+1)/(n-1)}$ is smooth for $t>0$,
repeated elliptic estimates give $u\in C^\infty(\mathbb S^n)$.
\end{proof}

We now distinguish the cases $\eta\ne0$ and $\eta=0$ for $u\not\equiv0$.
\begin{corollary}\label{cor:relaxed-alternatives}
Let $(u,\eta)$ be a minimizer of \eqref{eq:relaxed-minimum} with $u\not\equiv0$.
Let $b$ be the vector multiplier in \eqref{eq:mx-stationary}.
\begin{enumerate}
\renewcommand{\labelenumi}{(\roman{enumi})}
\item If $\eta\ne0$, then $b\ne0$ and $\eta=\rho\delta_{b/|b|}$ for some $0<\rho<1/2$.
\item If $\eta=0$, then $I_*=\mathcal E(u)$, with $\mathcal E$ defined in
\eqref{def:quadratic-energy}. The function $u$ satisfies \eqref{def:critical-f}
and \eqref{def:stability-f}.
\end{enumerate}
\end{corollary}
\begin{proof}
\emph{(i)} Take $\rho_i,e_i$ as in \eqref{def:discrete-measure}.
Following \cite[(2.2)--(2.3)]{ZZconstraints}, integrate $(1+e_i\cdot\xi)/2$
against $u^{2n/(n-1)}d\sigma+\eta$. By \eqref{eq:mx-constraints}, we obtain
\[
 \rho_i\le\sum_j\frac{1+e_i\cdot e_j}{2}\rho_j
 =\frac12-\int\frac{1+e_i\cdot\xi}{2}\,u^{\frac{2n}{n-1}}<\frac12 .
\]
The integral is positive since $u>0$ and $1+e_i\cdot\xi>0$ for $\xi\ne-e_i$.
Since $I_*\le1$, \eqref{eq:point-stationarity} gives $b\cdot e_i=(2\rho_i)^{-1/n}-I_*>0$.
By \eqref{eq:point-stationarity}, $e_i=b/|b|$. Since the $e_i$ are distinct and $\eta\ne0$, $\eta=\rho\delta_{b/|b|}$ with $0<\rho<1/2$.

\emph{(ii)} When $\eta=0$, \eqref{eq:mx-constraints} and \eqref{eq:mx-stationary}
give \eqref{def:critical-f}. Take $v\in\mathcal T_u$ as in \eqref{def:tangent-space}.
Apply the implicit function theorem as in the proof of Lemma~\ref{lem:relaxed-stationarity}(i)
to obtain a $C^2$ curve $t\mapsto u_t\in H^{1/2}(\mathbb S^n)$ with $u_0=u$ and $u'_0=v$.
For small $|t|$, $u_t$ satisfies
\[
 \int |u_t|^{\frac{2n}{n-1}}=1,\qquad
 \int\xi |u_t|^{\frac{2n}{n-1}}=0.
\]
By \eqref{eq:absolute-value} and minimality, $\mathcal E(u_t)\ge\mathcal E(|u_t|)\ge\mathcal E(u)$.
Differentiate $\mathcal E(u_t)$ from \eqref{def:quadratic-energy} twice at $t=0$.
Using \eqref{eq:mx-stationary} and the two constraints to eliminate $u''_0$ gives
\[
 0\le \left.\frac12\frac{d^2}{dt^2}\mathcal E(u_t)\right|_{t=0}
 =\mathcal E(v)-\frac{n+1}{n-1}\int(\mathcal E(u)+b\cdot\xi)u^{\frac{2}{n-1}}v^2=Q(v,v).
\]
Since $v$ is arbitrary in $\mathcal T_u$, we obtain the stability inequality \eqref{def:stability-f}.
\end{proof}

\subsection{\texorpdfstring{$\eta=0$ when $u\not\equiv0$}{Vanishing of eta for nonzero u}}
Both \eqref{eq:mx-stationary} and \eqref{def:critical-f} have the form
$Lu=(a+b\cdot\xi)u^{(n+1)/(n-1)}$, with $a,b$ as in \eqref{def:quadratic-form}.
Let $u$ be a smooth positive solution, fix $e\in\mathbb S^n$, and take $x,Z_e$ from
\eqref{def:conformal-generator}. By \eqref{def:operators},
$L=2^{-1/n}P_1+(1-2^{-1/n})I$. The covariance formula \eqref{eq:conformal-cov} then gives
\[
 LZ_e=\nabla_S x\cdot\nabla_S(Lu)-\frac{n+1}{2}xLu+(1-2^{-\frac{1}{n}})xu .
\]
Substitute $Lu=(a+b\cdot\xi)u^{(n+1)/(n-1)}$ and use
$\nabla_S x\cdot\nabla_S(b\cdot\xi)=b\cdot e-x(b\cdot\xi)$ to obtain
\begin{equation}\label{eq:linearized-conformal}
 \big[L-\tfrac{n+1}{n-1}(a+b\cdot\xi)u^{\frac{2}{n-1}}\big]Z_e
 =(1-2^{-1/n})xu+\big(b\cdot e-x(b\cdot\xi)\big)u^{\frac{n+1}{n-1}}.
\end{equation}

\begin{proposition}\label{prop:no-mixed-minimizer}
Let $(u,\eta)$ be a minimizer of \eqref{eq:relaxed-minimum} with $u\not\equiv0$.
Then $\eta=0$.
\end{proposition}
\begin{proof}
Suppose $\eta\ne0$. Use the multiplier $b$ from \eqref{eq:mx-stationary}
and set $a=I_*$ in \eqref{def:quadratic-form}. By Corollary~\ref{cor:relaxed-alternatives}(i),
$\eta=\rho\delta_e$, $0<\rho<1/2$ and $b=|b|e$ with $|b|>0$.

\emph{Step 1. Vary $u$, $\rho$ and $e$.}
Take $\mathcal E$ from \eqref{def:quadratic-energy}.
For $w\in C^\infty(\mathbb S^n)$, define
\begin{equation}\begin{gathered}\label{def:mixed-path}
 g_t=u+tw,\quad V(t)=\int\xi g_t^{\frac{2n}{n-1}},\quad
 S(t)=\int g_t^{\frac{2n}{n-1}}+|V(t)|,\\
 \mathcal N(t)=\mathcal E(g_t)+{2^{-\frac{1}{n}}} |V(t)|^{\frac{n-1}{n}}.
\end{gathered}\end{equation}
By Lemma~\ref{lem:relaxed-stationarity}(ii), $\min u>0$. Since $V(0)=-\rho e$, \eqref{def:mixed-path} defines $C^2$ functions with $g_t>0$ and $|V(t)|>0$ for small $|t|$. Set $e(t)=-V(t)/|V(t)|$ and $\rho(t)=|V(t)|/S(t)$. Then $\rho(t)e(t)=-V(t)/S(t)$, and the pair \( \bigl(S(t)^{-\frac{n-1}{2n}}g_t,\ \rho(t)\delta_{e(t)}\bigr)\)
satisfies \eqref{eq:mx-constraints}, by the identities
\[
 \frac{\int g_t^{\frac{2n}{n-1}}+|V(t)|}{S(t)}=1,\qquad
 \frac{V(t)}{S(t)}-\frac{|V(t)|}{S(t)}\frac{V(t)}{|V(t)|}=0.
\]
Thus $\mathcal F(t):=S(t)^{-(n-1)/n}\mathcal N(t)\ge \mathcal F(0)$ for small $|t|$.
To compute $\mathcal F''(0)$, set $k=(n-1)/n$. By
\eqref{eq:mx-constraints} and Lemma~\ref{lem:relaxed-stationarity},
$S(0)=1$, $\mathcal N(0)=I_*$, and $\mathcal F'(0)=0$. Differentiating $\mathcal N=S^k\mathcal F$ twice gives
\[
 \mathcal F''(0)=\mathcal N''(0)-kI_*S''(0)+k(1-k)I_*S'(0)^2 .
\]
Since $V(0)=-\rho e$, differentiating $|V|=(V\cdot V)^{1/2}$ gives
\[
 |V|'(0)=-e\cdot V'(0),\qquad
 |V|''(0)=-e\cdot V''(0)
 +\frac{|V'(0)-(e\cdot V'(0))e|^2}{\rho}.
\]
Differentiating $g_t^{2n/(n-1)}$ in \eqref{def:mixed-path} at $t=0$ gives
\[
 \left.\frac{d}{dt}g_t^{\frac{2n}{n-1}}\right|_{0}
 =\frac{2n}{n-1}u^{\frac{n+1}{n-1}}w,\qquad
 \left.\frac{d^2}{dt^2}g_t^{\frac{2n}{n-1}}\right|_{0}
 =\frac{2n(n+1)}{(n-1)^2}u^{\frac{2}{n-1}}w^2 .
\]
Using \eqref{def:quadratic-form} and $2^{-1/n}\rho^{-1/n}=I_*+|b|$, we obtain
\[
 \begin{aligned}
 \frac{\mathcal F''(0)}2-Q(w,w)
 &=\frac{k(1-k)I_*}2 S'(0)^2
 -\frac{k(1-k)(I_*+|b|)}{2\rho}(e\cdot V'(0))^2\\
 &\quad+\frac{k|b|}{2\rho}|V'(0)-(e\cdot V'(0))e|^2 .
 \end{aligned}
\]
Since $\mathcal F''(0)\ge0$, $\mathcal H(w)=\mathcal F''(0)/2$ satisfies
\begin{align}
 0\le {\cal H}(w)={}& Q(w,w)+\frac{2I_*}{n-1}\left(\int(1-e\cdot\xi)u^{\frac{n+1}{n-1}}w\right)^2
  -\frac{2(I_*+|b|)}{(n-1)\rho}\left(\int (e\cdot\xi) u^{\frac{n+1}{n-1}}w\right)^2 \notag\\
 &+\frac{2n|b|}{(n-1)\rho}\left|\int (\xi-(e\cdot\xi)e)u^{\frac{n+1}{n-1}}w\right|^2.
 \label{eq:mx-hessian}
\end{align}
\emph{Step 2. Choose a direction with negative second variation.}
With $x,Z_e$ from \eqref{def:conformal-generator}, choose $w=Z_e-xu/2$
so that the coefficient of $\int x^2u^2$ in $Q(w,w)$ vanishes.
Write $\xi_\perp=\xi-xe$ and $d\nu=u^{2n/(n-1)}\,d\sigma$.
By \eqref{eq:mx-constraints}, we have
\[
 \int d\nu=1-\rho,\qquad \int x\,d\nu=-\rho,\qquad
 \int\xi_\perp\,d\nu=0.
\]
Set
\begin{equation}\label{def:mixed-integrals}
 m=\rho+\int x^2\,d\nu,\qquad v_\perp=\int x\xi_\perp\,d\nu .
\end{equation}
Since $\int\xi_\perp\,d\nu=0$, we may write
\[
 v_\perp=\int\left(x+\frac{\rho}{1-\rho}\right)\xi_\perp\,d\nu .
\]
To apply the Cauchy--Schwarz inequality, we compute
\[
 \int\left(x+\frac{\rho}{1-\rho}\right)^2d\nu=m-\frac{\rho}{1-\rho},\qquad
 \int|\xi_\perp|^2d\nu=1-m.
\]
Here $1-m>0$ since $u>0$ and $|\xi_\perp|>0$ away from $\{\pm e\}$.
The Cauchy--Schwarz inequality gives the bound for $|v_\perp|^2$ in \eqref{eq:mx-integrals}.
Set $m_3=\rho+\int x^3\,d\nu$. By \eqref{eq:mx-constraints},
$\mu=\nu+\rho\delta_e$ is a centered probability measure with
$\int x^2\,d\mu=m$ and $\int x^3\,d\mu=m_3$.
Using \eqref{eq:centered-vector-third} to bound $m_3$ and Cauchy--Schwarz to bound $v_\perp$, we have
\begin{equation}\label{eq:mx-integrals}
 \frac{\rho}{1-\rho}\le m<1,\qquad
 |v_\perp|^2\le\left(m-\frac{\rho}{1-\rho}\right)(1-m),\qquad
 m_3\le m(1-m).
\end{equation}
Here $b=|b|e$, so $b\cdot e-x(b\cdot\xi)=|b|(1-x^2)$ in \eqref{eq:linearized-conformal}.

By \eqref{eq:conformal-ibp} and integration by parts,
$\int xuZ_e=\frac12\int (2x^2-1)u^2$. Also $\int x(1-x^2)u^{2n/(n-1)}=-\rho-(m_3-\rho)=-m_3$.
Multiplying \eqref{eq:linearized-conformal} by $Z_e$ and integrating gives
\[
 Q(Z_e,Z_e)=\frac{1-2^{-\frac{1}{n}}}{2}\int (2x^2-1)u^2
 -\frac{(n-1)|b|}{n}m_3.
\]
Multiplying \eqref{eq:linearized-conformal} by $xu$ and integrating gives
\[
 Q(Z_e,xu)=(1-2^{-\frac{1}{n}})\int x^2u^2-|b|m_3.
\]
Finally, multiplying \eqref{eq:mx-stationary} by $x^2u$ and integrating gives
\[
 Q(xu,xu)
 =2^{-\frac{1}{n}}D_e(u)-\frac{2}{n-1}\{I_*(m-\rho)+|b|(m_3-\rho)\},
\]
where
\begin{equation}\label{def:mixed-commutator}
 D_e(u)=\langle xu,P_1(xu)\rangle-\langle x^2u,P_1u\rangle .
\end{equation}
By \eqref{def:operators} and \eqref{eq:coordinate-bound}, we obtain
\begin{equation}\label{eq:mixed-commutator-bound}
 D_e(u)\le2\|u\|_2^2/(n^2-1).
\end{equation}

Following \cite[proof of Proposition~7.1]{WYY}, let
\begin{equation}\label{def:mixed-test}
y=\frac{n-1+m}{2n},\qquad w=Z_e-\frac{xu}{2}.
\end{equation}
For $w$ in \eqref{def:mixed-test}, use \eqref{eq:conformal-ibp} with $F=1-x$, $x$ and each component of $\xi_\perp$ to obtain
\[
 \int(1-x)u^{\frac{n+1}{n-1}}w=y,\qquad
 \int xu^{\frac{n+1}{n-1}}w=\frac{\rho}{2}-y,\qquad
 \int\xi_\perp u^{\frac{n+1}{n-1}}w=-\frac{v_\perp}{2n}.
\]
In $Q(w,w)=Q(Z_e,Z_e)-Q(Z_e,xu)+Q(xu,xu)/4$, the coefficient of $\int x^2u^2$ is zero.
Also, by \eqref{eq:mixed-commutator-bound} and $2^{1/n}-1>(\log 2)/n>1/(n^2-1)$, we have
\[
 \frac{2^{-1/n}}4D_e(u)-\frac{1-2^{-1/n}}2\|u\|_2^2<0.
\]
Using $(\rho-2y)^2/\rho=\rho-4y+4y^2/\rho$ in \eqref{eq:mx-hessian} gives
\begin{equation}\label{def:mixed-hessian-bound}
 2(n-1)\mathcal H(w)<
 I_*(4y^2-m)+\frac{n-2}{n}|b|m_3
 +4(I_*+|b|)\left(y-\frac{y^2}{\rho}\right)
 +\frac{|b|\,|v_\perp|^2}{n\rho}.
\end{equation}
By \eqref{eq:mx-integrals}, $m_3\le m(1-m)$ and $\rho\le m/(1+m)$. Thus
\begin{equation}\label{eq:mixed-third-bound}
 \frac{n-2}{n}m_3\le\frac{n-2}{n}m(1-m)
 =4y^2-m-(2y-m)^2\le4y^2-m.
\end{equation}
Since $\rho\le m$ and $4ny^2=(n-1+m)^2/n\ge m$, \eqref{eq:mx-integrals} also gives
\begin{equation}\label{eq:mixed-perp-bound}
 \frac{|v_\perp|^2}{n\rho}
 \le\frac{m(1-m)}{n(1-\rho)}
 \left(\frac1\rho-\frac{1+m}{m}\right)
 \le4y^2\left(\frac1\rho-\frac{1+m}{m}\right).
\end{equation}
Substituting \eqref{eq:mixed-third-bound} and \eqref{eq:mixed-perp-bound} into \eqref{def:mixed-hessian-bound} and using $|b|\le I_*+|b|$, we obtain
\[
 0\le\frac{2(n-1)\mathcal H(w)}{I_*+|b|}
 <4y^2-m+4y-\frac{4(1+m)y^2}{m}
 =-\frac{(2y-m)^2}{m}\le0.
\]
This contradiction proves $\eta=0$.
\end{proof}

\section{Second variation and stability}\label{sec:variations}
By Theorem~\ref{thm:reduction}, it remains to prove that every smooth positive solution $u$ of \eqref{def:critical-f} satisfying $\mathcal E(u)\le1$ and \eqref{def:stability-f} is constant.
Unless otherwise stated, let $u$ be a smooth positive nonconstant solution of
\eqref{def:critical-f} with $\mathcal E(u)\le1$.
The identities for $b$ and $Q$ follow from \eqref{def:critical-f} alone.

\subsection{The second variation along eigenvectors}
Following \cite[Section~4.1]{WYYeven} and \cite[Lemma~2.3]{WYY}, we use eigenvectors of $M$
to construct variations for \eqref{def:quadratic-form}. Set
\begin{equation}\label{def:integrals}
 M=\int\xi\xi^Tu^{\frac{2n}{n-1}},\qquad m=\lambda_1(M)\ge\cdots\ge\lambda_{n+1}(M).
\end{equation}
For $e\in\mathbb S^n$,
the normalization in \eqref{def:critical-f} and positivity of $u$ give
\[
 e^TMe=\int(e\cdot\xi)^2u^{\frac{2n}{n-1}}>0,\qquad
 \operatorname{tr}M=\int |\xi|^2u^{\frac{2n}{n-1}}=1.
\]
Thus $1/(n+1)\le m<1$ and every eigenvalue $\lambda$ satisfies $0<\lambda\le m$.
Fix $e\in\mathbb S^n$ with $Me=\lambda e$. To obtain a variation in
$\mathcal T_u$ from \eqref{def:tangent-space}, we add a multiple of $xu$
to $Z_e$ in \eqref{def:conformal-generator}. Set
\begin{equation}\label{def:coordinate}
 x(\xi)=e\cdot\xi,\qquad t=\frac{(n-1)(1-\lambda)}{2n\lambda},\qquad
 \Phi_e=Z_e+txu .
\end{equation}

\begin{lemma}\label{lem:constrained-variations}
Let $u$ be a smooth positive nonconstant solution of \eqref{def:critical-f} with $\mathcal E(u)\le1$, where $\mathcal E$ is defined in \eqref{def:quadratic-energy}.
Let $\lambda\in(0,1)$ be an eigenvalue of $M$ in \eqref{def:integrals}
and let $e\in\mathbb S^n$ satisfy $Me=\lambda e$.
\begin{enumerate}
\renewcommand{\labelenumi}{(\roman{enumi})}
\item With $x,t,\Phi_e$ from \eqref{def:coordinate} and $\mathcal T_u$ from \eqref{def:tangent-space}, $\Phi_e\in\mathcal T_u$ and $b$ in \eqref{def:critical-f} satisfies
\begin{equation}\label{eq:conformal-multiplier}
 (I-M)b=-\frac{n}{n-1}\bigl(1-2^{-1/n}\bigr)\int \xi u^2.
\end{equation}
\item For $Q$ in \eqref{def:quadratic-form} with $a=\mathcal E(u)$, we have $0<r<1$ and
\begin{equation}\label{eq:large-Q}
 \frac{Q(\Phi_e,\Phi_e)}{\mathcal E(u)}
 =\bigl(1-2^{-1/n}\bigr)\left[(1+2t)Y-\frac r2\right]
 +\frac{t^2}{n-1}\bigl(2^{1-1/n}D-2\lambda\bigr)-wT,
\end{equation}
where
\begin{equation}\label{def:directional}
 \begin{aligned}
 r&=\frac{\|u\|_2^2}{\mathcal E(u)},&
 Y&=\frac{1}{\mathcal E(u)}\int x^2u^2,\\
 T&=\frac{1}{\mathcal E(u)}\int(b\cdot\xi)x^2u^{\frac{2n}{n-1}},&
 D&=\frac{\langle xu,\Lambda(xu)\rangle-\langle x^2u,\Lambda u\rangle}{\mathcal E(u)},
 \end{aligned}
\end{equation}
and
\begin{equation}\label{def:variation-coefficients}
 w=\frac{n-1}{n}+2t+\frac{2t^2}{n-1}.
\end{equation}
If $u$ satisfies \eqref{def:stability-f}, then $Q(\Phi_e,\Phi_e)\ge0$.
\end{enumerate}
\end{lemma}
\begin{proof}
Since $u$ is nonconstant, \eqref{def:quadratic-energy} and \eqref{def:harmonics}
give $0<r<1$ for $r$ in \eqref{def:directional}.
Take $Z_e$ from \eqref{def:conformal-generator}.
Apply \eqref{eq:conformal-ibp} with $F=1,\xi_1,\ldots,\xi_{n+1}$.
By \eqref{def:critical-f}, \eqref{def:coordinate} and $Me=\lambda e$ with $M$ from \eqref{def:integrals}, we get
\[
 \int u^{\frac{n+1}{n-1}}\Phi_e=0,\qquad
 \int\xi u^{\frac{n+1}{n-1}}\Phi_e
 =-\frac{n-1}{2n}(I-M)e+tMe=0.
\]
Thus $\Phi_e\in\mathcal T_u$ by \eqref{def:tangent-space}. By \eqref{def:critical-f}, we may take $a=\mathcal E(u)$ in \eqref{eq:linearized-conformal}.

Test \eqref{eq:linearized-conformal} with $u$ for $Q(u,Z_e)$. For $Q(Z_e,u)$, use
\eqref{def:critical-f} and \eqref{eq:conformal-ibp}. By \eqref{def:quadratic-form}, we have
\[
 \begin{aligned}
 Q(u,Z_e)&=(1-2^{-\frac{1}{n}})\int xu^2+e\cdot(I-M)b,\\
 Q(Z_e,u)&=-\frac{2}{n-1}\int(\mathcal E(u)+b\cdot\xi)u^{\frac{n+1}{n-1}}Z_e
           =\frac1n e\cdot(I-M)b .
 \end{aligned}
\]
Applying $Q(u,Z_e)=Q(Z_e,u)$ to an orthonormal eigenbasis of $M$ gives \eqref{eq:conformal-multiplier}.

For the second variation use $\Delta_S x=-nx$ and $|\nabla_S x|^2=1-x^2$.
Integration by parts gives $\int xuZ_e=\int(x^2-1/2)u^2$.
For $F=b\cdot e-x(b\cdot\xi)$ we have
\[
 \nabla_S x\cdot\nabla_S F=(2x^2-1)(b\cdot\xi)-x(b\cdot e),
 \qquad \int(\nabla_S x\cdot\nabla_S F)u^{\frac{2n}{n-1}}=2\mathcal E(u)T .
\]
To compute $Q(\Phi_e,\Phi_e)$, we evaluate $Q(Z_e,Z_e)$, $Q(Z_e,xu)$, and $Q(xu,xu)$.
Multiplying \eqref{eq:linearized-conformal} by $Z_e$ and $xu$ in turn and integrating gives
\[
 \begin{aligned}
 \frac{Q(Z_e,Z_e)}{\mathcal E(u)}&=(1-2^{-\frac{1}{n}})\left(Y-\frac{r}{2}\right)-\frac{(n-1)T}{n},\\
 \frac{Q(Z_e,xu)}{\mathcal E(u)}&=(1-2^{-\frac{1}{n}})Y-T.
 \end{aligned}
\]
Multiplying \eqref{def:critical-f} by $x^2u$ and integrating gives
\[
 \frac{Q(xu,xu)}{\mathcal E(u)}=\frac{2^{1-\frac{1}{n}}}{n-1}D-\frac{2}{n-1}(\lambda+T).
\]
Substituting into $Q(\Phi_e,\Phi_e)=Q(Z_e,Z_e)+2tQ(Z_e,xu)+t^2Q(xu,xu)$
gives \eqref{eq:large-Q}.
Since $\Phi_e\in\mathcal T_u$, applying \eqref{def:stability-f} to $\Phi_e$ gives
$Q(\Phi_e,\Phi_e)\ge0$.
\end{proof}

We next bound $D$, $T$, and $Y$ in \eqref{eq:large-Q}.
Recall $E_j$ from \eqref{def:vector-spectral}. For nonconstant $u$, write
\begin{equation}\label{def:spectral-ratios}
 E=\langle u,\Lambda u\rangle,\qquad
 E_*=\frac{E}{\mathcal E(u)}=\frac{(n-1)(1-r)}{2^{1-1/n}},\qquad
 E_j=\frac{j\|u_j\|_2^2}{E},\qquad G=\sum_{j\ge1}\frac{E_j}{j}.
\end{equation}
By \eqref{def:harmonics} and orthogonality, we have
\[
 \sum_{j\ge1}E_j=1,\qquad
 E_*G=\frac1{\mathcal E(u)}\sum_{j\ge1}\|u_j\|_2^2
 =r-\frac{(\int u)^2}{\mathcal E(u)}.
\]
Set
\begin{equation}\label{def:multiplier-C}
 \Gamma_n=\frac{n-1+2^{-\frac{1}{n}}}{n(1-2^{-\frac{1}{n}})}.
\end{equation}

\begin{lemma}\label{lem:multiplier-estimate}
Let $u$ be as in Lemma~\ref{lem:constrained-variations}.
Let $e\in\mathbb S^n$ satisfy $Me=\lambda e$ with $\lambda\in(0,1)$ and $M$ as in \eqref{def:integrals}.
For $D,r$ from \eqref{def:directional} and $E_*,G$ from \eqref{def:spectral-ratios}, we have
\begin{equation}\label{eq:spectral-commutator}
 0\le D\le\frac{r}{n+1}-\frac{2E_*G}{(n+1)(n+3)}
 \le\frac{r}{n+1}.
\end{equation}
For $b$ in \eqref{def:critical-f}, $\Gamma_n$ in \eqref{def:multiplier-C} and $V_0$ in \eqref{def:vector-spectral}, we have
\begin{equation}\label{eq:integral-multiplier}
 [M+\Gamma_n(I-M)]b=\frac{2^{1-\frac{1}{n}}}{n-1}V_0,\qquad
 |b|\le\frac{2^{1-\frac{1}{n}}}{n-1}\frac{|V_0|}{m+\Gamma_n(1-m)} .
\end{equation}
If $\lambda=m=\lambda_{\max}(M)$, then $T,Y$ in \eqref{def:directional} satisfy
\begin{equation}\label{eq:integral-bounds}
 |T|\le m\min\left\{\frac{(1-m)(1-r)}{m+\Gamma_n(1-m)},\frac{n(1-2^{-1/n})r}{n-1}\right\},
\end{equation}
and
\begin{equation}\label{eq:Ybound}
\begin{gathered}
 0\le Y\le\min\left\{r,2^{\frac{1}{n}}[1-(1-2^{-\frac{1}{n}})r]
                m^{\frac{n-1}{n}}(n+1)^{-\frac{1}{n}}\right\},\\
 m^{\frac{n-1}{n}}(n+1)^{-\frac{1}{n}}\le \frac{(n-1)m}{n}+\frac1{n(n+1)}.
\end{gathered}
\end{equation}
\end{lemma}
\begin{proof}
Take $\mathcal E$ from \eqref{def:quadratic-energy}, $L$ from \eqref{def:operators} and $\Lambda$ from \eqref{def:DN}.
By \eqref{eq:coordinate-bound}, \eqref{def:directional}, and \eqref{def:spectral-ratios},
\[
 D\le\frac{1}{\mathcal E(u)}\sum_{j\ge0}\frac{\|u_j\|_2^2}{2j+n+1}
 \le\frac{r-E_*G}{n+1}+\frac{E_*G}{n+3}.
\]

For any $e\in\mathbb S^n$, write $x=e\cdot\xi$. Testing \eqref{def:critical-f} with $xu$
gives $\langle xu,Lu\rangle=e\cdot Mb$ by the centering constraint and the definition of $M$
in \eqref{def:integrals}. Expand $L$ using \eqref{def:operators} and substitute
$\langle xu,\Lambda u\rangle=e\cdot V_0+\tfrac12\int xu^2$ from \eqref{eq:vector-boundary}.
Since $e$ is arbitrary, the resulting formula for $e\cdot Mb$ gives the vector identity
\begin{equation}\label{def:vector-V}
 Mb=\left(1+\frac{2^{-\frac{1}{n}}}{n-1}\right)\int\xi u^2
       +\frac{2^{1-\frac{1}{n}}}{n-1}V_0 .
\end{equation}
Eliminating $\int\xi u^2$ from \eqref{def:vector-V} using \eqref{eq:conformal-multiplier} gives \eqref{eq:integral-multiplier}.
Since $(n+1)2^{-1/n}>1$, \eqref{def:multiplier-C} gives $\Gamma_n>1$ and
\[
 \lambda_{\min}(M+\Gamma_n(I-M))=\Gamma_n-(\Gamma_n-1)m=m+\Gamma_n(1-m)>0 .
\]
The inverse has norm $1/[m+\Gamma_n(1-m)]$, giving the bound on $|b|$ in \eqref{eq:integral-multiplier}.
Take $Me=me$. Applying \eqref{eq:centered-vector-third} to $u^{2n/(n-1)}d\sigma$ gives
\[
 |T|\le \frac{|b|}{\mathcal E(u)}m(1-m).
\]
By \eqref{def:vector-spectral} and Lemma~\ref{lem:spectral-estimates}, $|V_0|\le\langle u,\Lambda u\rangle$.
Substituting $|V_0|\le\langle u,\Lambda u\rangle$ and $2^{1-1/n}\langle u,\Lambda u\rangle/(n-1)=\mathcal E(u)(1-r)$ into \eqref{eq:integral-multiplier} gives the first bound in \eqref{eq:integral-bounds}.
For the second bound in \eqref{eq:integral-bounds}, \eqref{eq:conformal-multiplier} gives
$(1-m)|b|\le |(I-M)b|\le n(1-2^{-1/n})\|u\|_2^2/(n-1)$.

Since $|e\cdot\xi|\le1$, $Y\le r$. By H\"older's inequality with exponents $n/(n-1)$ and $n$, we have
\[
 \mathcal E(u)Y\le\left(\int(e\cdot\xi)^2u^{\frac{2n}{n-1}}\right)^{\frac{n-1}{n}}
       \left(\int(e\cdot\xi)^2\right)^{\frac{1}{n}}
 =m^{\frac{n-1}{n}}(n+1)^{-\frac{1}{n}}.
\]
By \eqref{eq:classical}, $1=\|u\|_{2n/(n-1)}^2\le\langle u,P_1u\rangle
=2^{1/n}\mathcal E(u)[1-(1-2^{-1/n})r]$. Division by $\mathcal E(u)$ and the weighted arithmetic--geometric mean inequality give \eqref{eq:Ybound}.
\end{proof}

\subsection{Stability implies that \texorpdfstring{$u$}{u} is constant}
For $m=\lambda_{\max}(M)$ in \eqref{def:integrals}, choose $e\in\mathbb S^n$ with $Me=me$.
With $t,\Phi_e$ from \eqref{def:coordinate} and $D,T,Y,r$ from \eqref{def:directional}, set
\begin{equation}\label{def:directional-R}
 \mathcal R=\frac{2^{1-\frac{1}{n}}}{n-1}D+T-(1-2^{-\frac{1}{n}})Y .
\end{equation}
A lower bound on $\mathcal R$ lets us eliminate $Y$ from \eqref{eq:large-Q}.

\begin{proposition}\label{prop:directional-stability}
Let $u$ be a smooth positive nonconstant solution of \eqref{def:critical-f}
with $\mathcal E(u)\le1$, where $\mathcal E$ is defined in \eqref{def:quadratic-energy}.
For $m$ in \eqref{def:integrals}, choose $e\in\mathbb S^n$ with $Me=me$.
Use $t,\Phi_e$ from \eqref{def:coordinate} and $r,D,T$ from \eqref{def:directional}.
For $n\ge4$, $\mathcal R$ in \eqref{def:directional-R} satisfies
\begin{equation}\label{eq:RN}
 \mathcal R\ge (1+\theta)m(\mathcal E(u)^{-1}-1)+\theta(1-2^{-\frac{1}{n}})rm,
 \qquad \theta=\frac{1}{2n(1-2^{-\frac{2}{n}})-1}.
\end{equation}
For $n\ge2$ and $\ell\in\mathbb R$ with $\ell\le\mathcal R$, $Q$ in \eqref{def:quadratic-form} satisfies
\begin{equation}\label{eq:remove-Y}
 \begin{aligned}
 \frac{Q(\Phi_e,\Phi_e)}{\mathcal E(u)}
 &\le -(1-2^{-\frac{1}{n}})\frac{r}{2}+\frac{2^{1-\frac{1}{n}}}{n-1}(1+t)^2D
       -\frac{2mt^2}{n-1}+\left(\frac1n-\frac{2t^2}{n-1}\right)T-(1+2t)\ell .
 \end{aligned}
\end{equation}
\end{proposition}

\begin{proof}
Take $m,M$ from \eqref{def:integrals}, $x,t$ from \eqref{def:coordinate} and $r,Y$ from \eqref{def:directional}.
For $\lambda=m$, add $(1+2t)(\mathcal R-\ell)\ge0$ to the right side of
\eqref{eq:large-Q} to eliminate $Y$ by \eqref{def:directional-R}.
Since \eqref{def:variation-coefficients} gives $1+2t-w=1/n-2t^2/(n-1)$, we obtain \eqref{eq:remove-Y}.

For $n\ge4$, set $X(\xi)=(e\cdot\xi)/\sqrt m$ and $\E g=\int g u^{2n/(n-1)}\,d\sigma$.
By \eqref{def:critical-f} and \eqref{def:integrals}, $\E X=0$ and $\E X^2=1$.
For $y\in\mathbb R$, write
\begin{equation}\label{def:signed-parts}
 y_s=\max\{sy,0\},\qquad s=\pm1.
\end{equation}
We apply the proof of \cite[(5.2)]{WYY} with dimension parameter $N=2n\ge8$.
The only conditions on $X$ used there are $\E X=0$ and $\E X^2=1$.
Since $2N/(N-2)=2n/(n-1)$ and $[N(1-2^{-4/N})-1]^{-1}=\theta$ by \eqref{eq:RN}, we obtain
\begin{equation}\label{eq:translated-average}
 2^{-1-1/n}\sum_{\epsilon,s=\pm1}
 \left(\E\big[(X+\epsilon\sqrt{\theta})_s^{\frac{2n}{n-1}}\big]\right)^{\frac{n-1}{n}}
 \ge 1+\theta .
\end{equation}

For $\epsilon=\pm1$, set
$f_\epsilon=(X+\epsilon\sqrt\theta)u$.
For $f\in H^{1/2}$, write $f=f_+-f_-$ and $|f|=f_++f_-$.
By \eqref{def:P1} and \eqref{eq:absolute-value},
\[
 4\langle f_+,P_1 f_-\rangle
 =\langle |f|,P_1|f|\rangle-\langle f,P_1 f\rangle\le0.
\]
Applying \eqref{eq:classical} to $f_+$ and $f_-$ gives
\begin{equation}\label{eq:signed-trace-bound}
 \sum_{s=\pm}\|(f)_s\|_{\frac{2n}{n-1}}^2
 \le\sum_{s=\pm}\langle(f)_s,P_1(f)_s\rangle\le\langle f,P_1 f\rangle .
\end{equation}
Applying \eqref{eq:signed-trace-bound} to $f_\epsilon$, averaging over $\epsilon=\pm1$
and using \eqref{eq:translated-average}, we obtain
\[
 1+\theta\le2^{-1-\frac{1}{n}}\sum_{\epsilon=\pm1}\langle f_\epsilon,P_1f_\epsilon\rangle
 =2^{-\frac{1}{n}}\big[\langle Xu,P_1(Xu)\rangle+\theta\langle u,P_1u\rangle\big].
\]
With $\mathcal E$ from \eqref{def:quadratic-energy}, multiplying \eqref{def:critical-f} by $x^2u$ and $u$ in turn and integrating gives
\[
 \frac{2^{-\frac{1}{n}}}{\mathcal E(u)}\langle Xu,P_1(Xu)\rangle=1+\frac{\mathcal R}{m},\qquad
 \frac{2^{-\frac{1}{n}}}{\mathcal E(u)}\langle u,P_1u\rangle=1-(1-2^{-\frac{1}{n}})r .
\]
Thus $(1+\theta)/\mathcal E(u)\le 1+\mathcal R/m+\theta[1-(1-2^{-1/n})r]$. Solving for $\mathcal R$ gives \eqref{eq:RN}.
\end{proof}

To apply Proposition~\ref{prop:directional-stability}, we need a lower bound for
$\mathcal R$ in \eqref{def:directional-R}. For $n\ge4$, \eqref{eq:RN} and $\mathcal E(u)\le1$
give $\mathcal R\ge\theta(1-2^{-1/n})rm$. For $n=2,3$, the next lemma gives a
lower bound that also controls the component of $b$ along $e_{\max}$.

\begin{lemma}\label{lem:fourth-integral}
For $n=2,3$, let $u$ be a smooth positive nonconstant solution of
\eqref{def:critical-f} with $\mathcal E(u)\le1$, where $\mathcal E$ is defined in \eqref{def:quadratic-energy}. For $m=\lambda_{\max}(M)$ in \eqref{def:integrals}, choose $e_{\max}\in\mathbb S^n$ with $Me_{\max}=me_{\max}$. Take $e=e_{\max}$ in
\eqref{def:coordinate}, \eqref{def:directional} and \eqref{def:directional-R}. Then
\begin{equation}\label{eq:hermite}
 (1-2{(1-2^{-\frac{1}{n}})}r)\mathcal R\ge {(1-2^{-\frac{1}{n}})}rm+2m^2(1+2t)^2\left(\frac{b\cdot e_{\max}}{\mathcal E(u)}\right)^2 .
\end{equation}
\end{lemma}
\begin{proof}
We adapt the proof of \cite[Lemma~2.6]{WYY} to the trace inequality \eqref{eq:classical}.
For $m$ in \eqref{def:integrals}, set $X=(e_{\max}\cdot\xi)/\sqrt m$ and $\E g=\int g u^{2n/(n-1)}\,d\sigma$.
By \eqref{def:critical-f} and \eqref{def:integrals}, $\E X=0$ and $\E X^2=1$.
Define
\begin{equation}\label{def:hermite-points}
z_\pm=\frac{\E X^3\pm\sqrt{(\E X^3)^2+4}}2,\qquad \rho_\pm=\frac{1}{1+z_\pm^2}.
\end{equation}
For $b$ in \eqref{def:critical-f}, taking the scalar product of \eqref{eq:conformal-multiplier} with $e_{\max}$ gives
${(1-2^{-1/n})}\int (e_{\max}\cdot\xi)u^2=-\frac{(n-1)(1-m)(b\cdot e_{\max})}{n}$. With $P_1$ from \eqref{def:P1} and $\mathcal E$ from \eqref{def:quadratic-energy},
use $t,r,\mathcal R$ from \eqref{def:coordinate}, \eqref{def:directional} and \eqref{def:directional-R}.
The quadratic form ${2^{-1/n}}\langle (v_0+v_1X)u,P_1((v_0+v_1X)u)\rangle/\mathcal E(u)$ has matrix
\begin{equation}\label{def:hermite-matrix}
 \mathsf H=\begin{pmatrix}1-{(1-2^{-\frac{1}{n}})} r&\sqrt m(1+2t)\frac{b\cdot e_{\max}}{\mathcal E(u)}\\
 \sqrt m(1+2t)\frac{b\cdot e_{\max}}{\mathcal E(u)}&1+\frac{\mathcal R}{m}\end{pmatrix}.
\end{equation}
Since $P_1>0$ and $u>0$, $\mathsf H$ is positive definite.
For $\mathsf H$ in \eqref{def:hermite-matrix} and $v=(v_0,v_1)^T$, apply \eqref{eq:classical} to $(v_0+v_1X)u$.
For $2n/(n-1)\in\{3,4\}$, the Hermite interpolation bound \cite[(2.25)]{WYY}
applies to $x\mapsto v_0+v_1x$. Using the lower bound at $z_\pm$ and
$\mathcal E(u)\le1$, we obtain
\[
 v^T\mathsf H v\ge\frac{{2^{-\frac{1}{n}}}}{\mathcal E(u)}
   \left(\E|v_0+v_1X|^{\frac{2n}{n-1}}\right)^{\frac{n-1}{n}}
 \ge{2^{-\frac{1}{n}}} \rho_\pm^{\frac{n-1}{n}}|v_0+v_1z_\pm|^2.
\]
Taking $v=\mathsf H^{-1}(1,z_\pm)^T$ and dividing by $v^T\mathsf H v>0$ gives
$(1,z_\pm)\mathsf H^{-1}(1,z_\pm)^T\le2^{1/n}\rho_\pm^{-\frac{n-1}{n}}$.
The weights in \eqref{def:hermite-points} satisfy
$\sum_\pm\rho_\pm=1$, $\sum_\pm\rho_\pm z_\pm=0$ and $\sum_\pm\rho_\pm z_\pm^2=1$.
Thus $\sum_\pm\rho_\pm(1,z_\pm)^T(1,z_\pm)=I_2$, the $2\times2$ identity, and
\[
 \operatorname{tr}\mathsf H^{-1}
 =\sum_\pm \rho_\pm(1,z_\pm)\mathsf H^{-1}(1,z_\pm)^T
 \le2^{\frac{1}{n}}\sum_\pm \rho_\pm^{\frac{1}{n}}\le2 .
\]
Since $\operatorname{tr}(\mathsf H^{-1})=\operatorname{tr}(\mathsf H)/\det\mathsf H$ and $\det\mathsf H>0$, we have
\[
 0\le m(2\det \mathsf H-\operatorname{tr}\mathsf H)
 =[1-2(1-2^{-\frac{1}{n}})r]\mathcal R
 -(1-2^{-\frac{1}{n}})rm-2m^2(1+2t)^2\left(\frac{b\cdot e_{\max}}{\mathcal E(u)}\right)^2 .
\]
Since $r\le1$, $1-2(1-2^{-1/n})r\ge2^{1-1/n}-1>0$.
This proves \eqref{eq:hermite}.
\end{proof}

We now combine the estimates of Section~\ref{sec:variations} with \eqref{def:stability-f} to prove that $u$ is constant.

\begin{theorem}\label{thm:stable-classification}
For every $n\ge2$, a smooth positive solution of \eqref{def:critical-f} with
$\mathcal E(u)\le1$ and \eqref{def:stability-f} is constant, where $\mathcal E$ is defined in \eqref{def:quadratic-energy}.
\end{theorem}
\begin{proof}
Suppose $u$ is nonconstant. The largest eigenvalue $m$ of $M$ in \eqref{def:integrals} satisfies
$1/(n+1)\le m<1$, and $Q(\Phi_e,\Phi_e)\ge0$ for every eigenvector $e\in\mathbb S^n$ of $M$
by Lemma~\ref{lem:constrained-variations}(ii), with $Q,\Phi_e$ from \eqref{def:quadratic-form} and \eqref{def:coordinate}.
Choose $e\in\mathbb S^n$ with $Me=me$.
For $n\ge5$, Lemmas~\ref{lem:high-small-t} and~\ref{lem:high-large-t} give
$Q(\Phi_e,\Phi_e)<0$ for $0<t\le(n-1)/2$.
For $n=4$, Lemmas~\ref{lem:four-small} and~\ref{lem:four-large} give
$Q(\Phi_e,\Phi_e)<0$ for $1/5\le m<1$.
For $n=3$, Lemmas~\ref{lem:three-small} and~\ref{lem:three-large} contradict
\eqref{def:stability-f} for $1/4\le m<1$.
For $n=2$, Lemma~\ref{lem:low-exclusion} gives $m>2/3$.
Lemmas~\ref{lem:middle-exclusion} and~\ref{lem:upper-exclusion} then contradict \eqref{def:stability-f}.
Thus $u$ is constant.
\end{proof}

\section{\texorpdfstring{Instability in dimensions $n\ge5$}{Instability in dimensions n >= 5}}\label{sec:high}

Assume $n\ge5$ and let $u$ be as in Proposition~\ref{prop:directional-stability}.
Choose $e\in\mathbb S^n$ with $Me=me$, where $m=\lambda_{\max}(M)$ in \eqref{def:integrals}.
For $t,\Phi_e$ in \eqref{def:coordinate}, write $Q=Q(\Phi_e,\Phi_e)$ as in \eqref{def:quadratic-form}.
To prove Theorem~\ref{thm:stable-classification} for $n\ge5$, it suffices to show
$Q<0$, contradicting \eqref{def:stability-f}.

Recall $r,T$ from \eqref{def:directional} and $\theta$ from \eqref{eq:RN}. Set
\begin{subequations}
\begin{equation}\label{def:high-parameters}
 d=\frac{n-1}{2},\qquad h=1-2^{-\frac{1}{n}},\qquad f=\frac{2^{-\frac{1}{n}}}{n+1}.
\end{equation}
By \eqref{def:coordinate}, $m^{-1}=1+nt/d$ and $0<t\le d$. Define
\begin{equation}\label{eq:high-functions-A-B}
\begin{aligned}
 A(t)&=(d-t)\left[\frac{hd}{n+1}(1+2t)-\frac{nf}{d}t^2\right],\\
 B(t)&=f\left(1+\frac{nt}{d}\right)(1+t)^2-t^2-hd\left[\frac{d+nt}{2d}+\theta(1+2t)\right].
\end{aligned}
\end{equation}
The coefficient of $T$ in \eqref{eq:remove-Y} is
\begin{equation}\label{def:high-Z}
 Z=\frac1n-\frac{t^2}{d}.
\end{equation}
With $w$ from \eqref{def:variation-coefficients}, write
\begin{equation}\label{def:high-upper-bounds}
\begin{aligned}
 \mathcal U_A
 &=(1-r)\left[\frac{hd}{1-h}(1+2t)-t^2\right]+rA(t)+dw\frac{|T|}{m},\\
 \mathcal U_B
 &=-(1-r)t^2+rB(t)+d|Z|\frac{|T|}{m}.
\end{aligned}
\end{equation}
\end{subequations}

Lemma~\ref{lem:high-common} bounds $Qd/(m\mathcal E(u))$ by $\mathcal U_A$ and $\mathcal U_B$ in \eqref{def:high-upper-bounds}, with $d$ from \eqref{def:high-parameters}.
For $t\le1/\sqrt2$, Lemma~\ref{lem:high-small-t} uses only $\mathcal U_B$.
For $t\ge1/\sqrt2$, Lemma~\ref{lem:high-large-t} combines $\mathcal U_A$ and $\mathcal U_B$ so that the cubic coefficient vanishes.

\begin{lemma}\label{lem:high-common}
Take $m$ from \eqref{def:integrals} and $d,h,f$ from \eqref{def:high-parameters}.
For $e\in\mathbb S^n$ with $Me=me$, let $t,\Phi_e$ be as in \eqref{def:coordinate} and write
$Q=Q(\Phi_e,\Phi_e)$ as in \eqref{def:quadratic-form}.
With $T,r$ from \eqref{def:directional} and
$\Gamma_n$ from \eqref{def:multiplier-C}, we have
\begin{equation}\label{eq:high-T}
 \frac{|T|}{m}\le\min\left\{\frac{nh}{2d}r,\frac{1-r}{\Gamma_n}\right\}.
\end{equation}
With $\mathcal E$ from \eqref{def:quadratic-energy} and $\mathcal U_A,\mathcal U_B$ in \eqref{def:high-upper-bounds}, we have
\begin{equation}\label{eq:high-two-bounds}
 \frac{Qd}{m\mathcal E(u)}\le\min\{\mathcal U_A,\mathcal U_B\}.
\end{equation}
With $\theta$ from \eqref{eq:RN}, we also have
\begin{equation}\label{eq:high-uniform}
 f\le\frac7{48},\qquad \frac nd=\frac{2n}{n-1}\le\frac52,\qquad
 hd\ge\frac14,\qquad nh\ge\frac58,\qquad \theta>\frac59 .
\end{equation}
\end{lemma}
\begin{proof}
Take $m$ from \eqref{def:integrals}, $\Gamma_n$ from \eqref{def:multiplier-C} and $r,T,D,Y$ from \eqref{def:directional}.
By \eqref{eq:integral-bounds} and $(1-m)/(m+\Gamma_n(1-m))\le1/\Gamma_n$, we have \eqref{eq:high-T}.

Take $d,h,f$ from \eqref{def:high-parameters}, $t$ from \eqref{def:coordinate} and $\mathcal U_A,\mathcal U_B$ from \eqref{def:high-upper-bounds}.
For \eqref{eq:high-two-bounds}, use $D\le r/(n+1)$ from \eqref{eq:spectral-commutator}
in both \eqref{eq:large-Q} and \eqref{eq:remove-Y}.
For $\mathcal U_A$ in \eqref{eq:high-two-bounds}, \eqref{eq:Ybound} and $m^{-1}=1+nt/d$ give
\[
 \frac Ym\le\frac{1-hr}{1-h}\frac{n+t/d}{n+1}.
\]
Take $Q$ from \eqref{def:quadratic-form}, $\mathcal E$ from \eqref{def:quadratic-energy} and $A,B$ from \eqref{eq:high-functions-A-B}.
In \eqref{eq:large-Q} with $\lambda=m$, multiply by $d/m$ and factor out $1-r$ and $r$ as below.
Since $t\le d$, with $w$ from \eqref{def:variation-coefficients} we obtain
\[
 \frac{Qd}{m\mathcal E(u)}
 \le (1-r)\left[\frac{hd}{1-h}(1+2t)\frac{n+t/d}{n+1}-t^2\right]
       +rA(t)+dw\frac{|T|}{m}\le\mathcal U_A.
\]
Here the coefficient of $r$ is
\[
 A(t)=hd\left[(1+2t)\frac{n+t/d}{n+1}-\frac{d+nt}{2d}\right]
 +\left[f\left(1+\frac{nt}{d}\right)-1\right]t^2 .
\]
Factoring out $d-t$ gives \eqref{eq:high-functions-A-B}.
For $\mathcal R$ in \eqref{def:directional-R}, $\mathcal E(u)\le1$ and \eqref{eq:RN} give $\mathcal R\ge\theta hrm$.
Taking $\ell=\theta hrm$ in \eqref{eq:remove-Y} gives $\mathcal U_B$.

For $y\ge5$, we have $2^{1/y}>1+(\log 2)/y$ and $(y+1)\log 2<y^2$. Hence
\[
 \frac{d}{dy}\big[y(1-2^{-\frac{1}{y}})\big]
 =1-\left(1+\frac{\log 2}{y}\right)2^{-\frac{1}{y}}>0,\qquad
 \frac{d}{dy}\log\frac{2^{-\frac{1}{y}}}{y+1}
 =\frac{\log 2}{y^2}-\frac1{y+1}<0 .
\]
Thus $nh$ and $hd=(1-1/n)nh/2$ increase, while $f$ and $n/d$ decrease.
Evaluating at $n=5$ and using $2^{-1/5}<7/8$ gives the first four bounds in \eqref{eq:high-uniform}.
Finally, $2n(1-2^{-2/n})<4\log2<14/5$ gives $\theta>5/9$ by \eqref{eq:RN}.
\end{proof}

\begin{lemma}\label{lem:high-small-t}
For $m$ in \eqref{def:integrals}, choose $e\in\mathbb S^n$ with $Me=me$.
Take $t,\Phi_e$ from \eqref{def:coordinate} and write $Q=Q(\Phi_e,\Phi_e)$ as in \eqref{def:quadratic-form}.
If $0<t\le1/\sqrt2$, then $Q<0$.
\end{lemma}
\begin{proof}
Take $t$ from \eqref{def:coordinate}, $d,h,f$ from \eqref{def:high-parameters} and $Z$ from \eqref{def:high-Z}.
We use both bounds in \eqref{eq:high-T} to estimate $d|Z||T|/m$ in $\mathcal U_B$ from \eqref{def:high-upper-bounds}.
Take $\Gamma_n$ from \eqref{def:multiplier-C}, $m$ from \eqref{def:integrals} and $r,T$ from \eqref{def:directional}.
Since $1-2t^2\ge0$ and $\Gamma_n>1$, we have
\[
 \begin{aligned}
 d|Z|\frac{|T|}{m}
 &=\left|\frac dn(1-2t^2)-\frac{t^2}{n}\right|\frac{|T|}{m}
 \le\frac{hr}{2}(1-2t^2)+\frac{(1-r)t^2}{n\Gamma_n}\\
& \le\frac r{15}(1-2t^2)+(1-r)t^2,
 \end{aligned}
\]
where $h\le1-2^{-1/5}<2/15$. For $Q$ in \eqref{def:quadratic-form} and $\mathcal E$ in \eqref{def:quadratic-energy}, \eqref{def:high-upper-bounds} and
\eqref{eq:high-two-bounds} give
\[
 \frac{Qd}{m\mathcal E(u)}\le r\left[B(t)+\frac{1-2t^2}{15}\right].
\]
Substituting \eqref{eq:high-uniform} into the formula for $B(t)$ in \eqref{eq:high-functions-A-B} gives
\[
 \begin{aligned}
 B(t)+\frac{1-2t^2}{15}
 &\le\frac7{48}\left(1+\frac{5t}{2}\right)(1+t)^2-t^2
 -\frac14\left[\frac12+\frac59(1+2t)\right]-\frac5{16}t+\frac{1-2t^2}{15}\\
 &\le-\frac1{20}+\frac{t}{15}
   +t^2\left(\frac{35}{96}t-\frac{31}{120}\right)<0.
 \end{aligned}
\]
Here $t\le1/\sqrt2$ and $35/(96\sqrt2)<31/120$. Thus $Q<0$.
\end{proof}

\begin{lemma}\label{lem:high-large-t}
For $m$ in \eqref{def:integrals}, choose $e\in\mathbb S^n$ with $Me=me$.
Take $t,\Phi_e$ from \eqref{def:coordinate} and write $Q=Q(\Phi_e,\Phi_e)$ as in \eqref{def:quadratic-form}.
If $1/\sqrt2\le t\le d$ with $d$ from \eqref{def:high-parameters}, then $Q<0$.
\end{lemma}
\begin{proof}
Take $A,B$ from \eqref{eq:high-functions-A-B}, $t$ from \eqref{def:coordinate} and $d,h,f$ from \eqref{def:high-parameters}.
Since $A(t)$ contains the factor $d-t$, we choose the weights $t/d$ and $1-t/d$
in \eqref{eq:high-two-bounds}. The weighted average of $\mathcal U_A$ and $\mathcal U_B$
from \eqref{def:high-upper-bounds} bounds $Qd/(m\mathcal E(u))$ by
\begin{equation}\label{eq:high-convex-combination}
 \frac{Qd}{m\mathcal E(u)}\le\frac{t}{d}\mathcal U_A+
                    \left(1-\frac{t}{d}\right)\mathcal U_B .
\end{equation}
Since $t^2\ge1/2>d/n$, \eqref{def:high-Z} gives $|Z|=t^2/d-1/n$. By \eqref{def:variation-coefficients}
and \eqref{eq:high-functions-A-B}, we obtain
\[
 tw+(d-t)|Z|=t+3t^2-\frac dn,\qquad
 \frac td A(t)+\left(1-\frac td\right)B(t)=\left(1-\frac td\right)J(t),
\]
where, for $\theta$ in \eqref{eq:RN} and $\Gamma_n$ in \eqref{def:multiplier-C}, we set
\begin{equation}\label{def:high-J}
 \begin{aligned}
 J(t)&=B(t)+t\left[\frac{hd}{n+1}(1+2t)-\frac{nf}{d}t^2\right]=j_0+j_1t+j_2t^2,\\
 P(t)&=\frac{h}{1-h}t(1+2t)-t^2+\frac{t+3t^2-\frac{d}{n}}{\Gamma_n}.
 \end{aligned}
\end{equation}
For $r,T$ in \eqref{def:directional}, using $|T|/m\le(1-r)/\Gamma_n$ from \eqref{eq:high-T} in \eqref{eq:high-convex-combination} gives
\begin{equation}\label{eq:high-weighted-bound}
 \frac{Qd}{m\mathcal E(u)}\le (1-r)P(t)+r\left(1-\frac{t}{d}\right)J(t).
\end{equation}
Since $1-r>0$ and $r(1-t/d)\ge0$, it suffices to show $P(t)<0$ and $J(t)\le0$.

Since $h$ decreases with $n\ge5$, we have
\[
 \frac{h}{1-h}\le2^{1/5}-1<\frac3{20},\qquad
 \Gamma_n^{-1}=\frac{h}{1-h/n}\le\Gamma_5^{-1}<\frac2{15}.
\]
By \eqref{def:high-J} and $d/n\ge2/5$, we obtain
\[
 P(t)<\frac3{20}t(1+2t)-t^2+\frac2{15}\left(t+3t^2-\frac25\right)=-\frac3{10}t^2+\frac{17}{60}t-\frac4{75}
 <0.
\]
The quadratic is negative at $t=1/\sqrt2$ and decreasing for $t\ge1/\sqrt2$.

The cubic coefficient of $J(t)$ in \eqref{def:high-J} is zero.
By \eqref{eq:high-uniform}, the coefficients of $1$ and $t$ in $J(t)$ satisfy
\[
 \begin{aligned}
 j_0 &= f-hd\left(\frac{1}{2}+\theta\right)
      \le \frac7{48}-\frac14\left(\frac12+\frac59\right)
      <-\frac19,\\
 j_1 &= f\left(2+\frac{n}{d}\right)-\frac{nh}{2}-2hd\left(\theta-\frac1{2(n+1)}\right)
      \le \frac{21}{32}-\frac5{16}-\frac12\left(\frac59-\frac1{12}\right)
      <\frac19 .
 \end{aligned}
\]
The coefficient of $t^2$ in \eqref{def:high-J} is
\[
 j_2=f(1+\frac{2n}{d})-1+\frac{2hd}{n+1}
    =-\frac{2h+\frac{(1-h)n(n-5)}{n-1}}{n+1}.
\]
For $n=5$, $j_2=-h/3<-1/24$. For $n\ge6$, $1-h>1/2$ gives
$-j_2\ge(n-5)/[2(n+1)]\ge1/14$. Thus $j_2\le-1/24$ and
\[
 J(t)\le-\frac19+\frac t9-\frac{t^2}{24}
       =-\frac{3(t-\frac{4}{3})^2+\frac{8}{3}}{72}<0 .
\]
Thus \eqref{eq:high-weighted-bound} gives $Qd/(m\mathcal E(u))\le(1-r)P(t)<0$.
\end{proof}

\section{Instability in dimension four}\label{sec:four}
Let $n=4$ and let $u$ be as in Proposition~\ref{prop:directional-stability}.
Choose $e\in\mathbb S^4$ with $Me=me$, where $m=\lambda_{\max}(M)$ in \eqref{def:integrals}.
Using \eqref{def:coordinate}, \eqref{def:directional} and \eqref{def:quadratic-form}, set
\begin{equation}\label{def:four-notation}
 Q=Q(\Phi_e,\Phi_e),\qquad t=\frac{3(1-m)}{8m},\qquad
 h=1-2^{-1/4},\qquad Z=\frac14-\frac23t^2.
\end{equation}
By \eqref{eq:RN}, $\theta=(7+4\sqrt2)/17$ and $\mathcal R\ge\theta hrm$.
We use $\ell=\theta hrm$ in \eqref{eq:remove-Y} throughout this section.

To prove Theorem~\ref{thm:stable-classification} for $n=4$, it suffices to show
$Q<0$, contradicting \eqref{def:stability-f}.
We split at $m=3/7$, which corresponds to $t=1/2$ in \eqref{def:four-notation}.
For $m\ge3/7$, Lemma~\ref{lem:four-large} uses $D\le r/5$.
For $m\le3/7$, Lemma~\ref{lem:four-spectral-bounds} sharpens the bounds on $D$ and $|T|$,
and Lemma~\ref{lem:four-small} then uses convexity in $r$.

\begin{lemma}\label{lem:four-large}
For $m$ in \eqref{def:integrals}, take $e\in\mathbb S^4$ with $Me=me$ and $Q$ as in \eqref{def:four-notation}.
If $3/7\le m<1$, then $Q<0$.
\end{lemma}
\begin{proof}
Take $m$ from \eqref{def:integrals}, $Q,t,h,Z$ from \eqref{def:four-notation} and $r,T,D$ from \eqref{def:directional}.
Here $0<t\le1/2$ and $m^{-1}=1+8t/3$.
By \eqref{def:multiplier-C} and \eqref{eq:integral-bounds},
$\Gamma_4>6$ and
\begin{equation}\label{eq:four-T}
 \frac{|T|}{m}\le\min\left\{\frac{4hr}{3},\frac{1-r}{\Gamma_4}\right\}.
\end{equation}
To apply both bounds in \eqref{eq:four-T}, write
\[
 0\le Z=\frac38(1-2t)+\frac{11}{24}t^2-\frac{(1-3t)^2}{8}.
\]
Since $Z\le3(1-2t)/8+11t^2/24$, the two bounds in \eqref{eq:four-T} give
\[
 Z\frac{|T|}{m}
 \le\frac38(1-2t)\frac{4hr}{3}+\frac{11t^2}{24}\frac{1-r}{\Gamma_4}
 \le\frac{hr}{2}(1-2t)+\frac23(1-r)t^2.
\]
Substituting the bound for $Z|T|/m$ and $D\le r/5$ from \eqref{eq:spectral-commutator}
into \eqref{eq:remove-Y} with $\ell=\theta hrm$ gives
\[
 \frac{Q}{m\mathcal E(u)}\le r\Pi_4(t),\qquad
 \Pi_4(t)=\frac{2(1-h)}{15}\left(1+\frac{8t}{3}\right)(1+t)^2
 -h\left[\frac{7t}{3}+\theta(1+2t)\right]-\frac{2t^2}{3}.
\]
Since $1-h=2^{-1/4}>4/5$ and $t\ge0$, we have
\[
 \Pi_4''(t)=\frac{76(1-h)}{45}-\frac43+\frac{32(1-h)}{15}t>0.
\]
Using $h=1-2^{-1/4}$ and $\theta=(7+4\sqrt2)/17$, we obtain
\[
 \begin{aligned}
 \Pi_4(0)&=\frac{2(1-h)}{15}-h\theta<0,\\
 \Pi_4(1/2)&=\frac{7(1-h)}{10}-h\left(\frac76+2\theta\right)-\frac16<0.
 \end{aligned}
\]
By convexity, $Q/(m\mathcal E(u))\le r\max\{\Pi_4(0),\Pi_4(1/2)\}<0$.
\end{proof}

For $1/5\le m\le3/7$, a lower bound on $G$ in \eqref{def:spectral-ratios}
improves both \eqref{eq:vector-harmonic-gain} and \eqref{eq:spectral-commutator}.

\begin{lemma}\label{lem:four-spectral-bounds}
Take $m$ from \eqref{def:integrals}, $G$ from \eqref{def:spectral-ratios}
and $r,T,D$ from \eqref{def:directional} for $e\in\mathbb S^4$ with $Me=me$.
If $1/5\le m\le3/7$, then $G\ge r/2$ and
\begin{equation}\label{def:four-bounds}
 |T|\le H:=\frac{m(1-m)(1-r)}{6-5m}\left(1-\frac r4\right),
 \qquad \frac{2^{\frac{3}{4}}}3 D\le D_*:=\frac{2^{\frac{3}{4}}r}{15}-\frac{r(1-r)}{35}.
\end{equation}
\end{lemma}
\begin{proof}
Take $G,E_*,E$ from \eqref{def:spectral-ratios}, $r,D,T$ from \eqref{def:directional} and $\mathcal E$ from \eqref{def:quadratic-energy}.
Suppose $G<r/2$.
Since $(2^{3/4}/3)E_*=1-r$ and $2^{3/4}/3>1/2$, we have
\[
 E_*G<r(1-r),\qquad \frac{(\int u)^2}{\mathcal E(u)}=r-E_*G>r^2.
\]
Take $b$ from \eqref{def:critical-f}, $m$ from \eqref{def:integrals} and $V_0,E_1$ from \eqref{def:vector-spectral}.
Set $z_i=\int\xi u^i$ for $i=1,2$. By \eqref{eq:integral-multiplier} and $|V_0|\le E$ from Lemma~\ref{lem:spectral-estimates},
$|b|/\mathcal E(u)\le1-r<1$. Thus $\mathcal E(u)+b\cdot\xi>0$.
Integrating \eqref{def:critical-f} and applying the weighted H\"older and
arithmetic--geometric mean inequalities gives
\begin{equation}\label{eq:four-integrated}\begin{aligned}
 \int u
 &\le \left(\mathcal E(u)\int u+b\cdot z_1\right)^{\frac13}(\mathcal E(u)\|u\|_2^2+b\cdot z_2)^{\frac23}\\
 &\le \mathcal E(u) (\int u)^{\frac13} \|u\|_2^{\frac43}
  \left(1+\frac{(\frac13)b\cdot z_1}{\mathcal E(u) \int u}
           +\frac{{\frac23} b\cdot z_2}{\mathcal E(u)\|u\|_2^2}\right).
\end{aligned}\end{equation}
By \eqref{eq:conformal-multiplier}, $b\cdot z_2=-3b^T(I-M)b/(4h)\le-3(1-m)|b|^2/(4h)$.
Completing the square in $|b|$ and using $|z_1|^2=EE_1/5$ from \eqref{def:vector-spectral} gives
\begin{equation}\label{eq:four-linear-bound}
 \begin{aligned}
 \frac{b\cdot z_1}{3\mathcal E(u)\int u}+\frac{2b\cdot z_2}{3\mathcal E(u)\|u\|_2^2}
 &\le\frac1{\mathcal E(u)}\left(\frac{|b||z_1|}{3\int u}
 -\frac{(1-m)|b|^2}{2h\|u\|_2^2}\right)\\
 &\le\frac{hrE_*E_1\mathcal E(u)}{90(1-m)(\int u)^2}
 \le\frac{E_*G}{64r}.
 \end{aligned}
\end{equation}
Here $E_1\le G$, $h<1/5$, $1-m\ge4/7$ and $(\int u)^2>r^2\mathcal E(u)$.
Since $E_*G<r$ and $(1+z)^3\le1+4z$ for $0\le z\le1/4$, we conclude that
\[
 r-E_*G\le r^2\left(1+\frac{E_*G}{64r}\right)^3
 \le r^2+\frac{rE_*G}{16}.
\]
Consequently $G\ge(2^{3/4}/3)r/(1+r/16)>r/2$,
since $2^{3/4}/3>17/32$, contrary to $G<r/2$.

By \eqref{eq:vector-harmonic-gain}, $|V_0|/E\le1-G/2$.
Since $\Gamma_4>6$ by \eqref{def:multiplier-C} and $G\ge r/2$, \eqref{eq:centered-vector-third} and \eqref{eq:integral-multiplier} give
\[
 |T|\le\frac{m(1-m)|b|}{\mathcal E(u)}
 \le\frac{m(1-m)(1-r)}{m+\Gamma_4(1-m)}\left(1-\frac G2\right)\le H.
\]
For $D$, use $(2^{3/4}/3)E_*=1-r$ in \eqref{eq:spectral-commutator} to get
\[
 \frac{2^{3/4}}3D\le\frac{2^{3/4}r}{15}-\frac{2(1-r)}{35}G\le D_*.
\]
The bounds for $|T|$ and $D$ in \eqref{def:four-bounds} follow.
\end{proof}

\begin{lemma}\label{lem:four-small}
For $m$ in \eqref{def:integrals}, take $e\in\mathbb S^4$ with $Me=me$ and $Q$ as in \eqref{def:four-notation}.
If $1/5\le m\le3/7$, then $Q<0$.
\end{lemma}
\begin{proof}
Take $m$ from \eqref{def:integrals}, $Q,t,h,Z$ from \eqref{def:four-notation} and $r$ from \eqref{def:directional}.
For fixed $m$, set
\begin{equation}\label{def:four-F-Z-r0}
 y_m=m^{3/4}5^{-1/4},\qquad r_0=\frac3{11}(1+6m)\in(0,1).
\end{equation}
Take $\mathcal E$ from \eqref{def:quadratic-energy} and $\theta$ from \eqref{eq:RN}.
Using \eqref{def:four-bounds} and \eqref{eq:Ybound} in \eqref{eq:large-Q} and \eqref{eq:remove-Y} gives
\[
 Q/\mathcal E(u)\le\min\{S_0(r),S_{1+2t}(r)\}.
\]
Here $w$ is given by \eqref{def:variation-coefficients} and
\begin{equation}\label{def:four-hessians}
\begin{aligned}
 S_0(r)&=\frac{h}{1-h}(1+2t)y_m(1-hr)-\frac{hr}2+t^2D_*+wH-\frac23mt^2,\\
 S_{1+2t}(r)&=-hr\left(\frac12+(1+2t)\theta m\right)+(1+t)^2D_*+|Z|H-\frac23mt^2.
\end{aligned}
\end{equation}
By \eqref{def:four-bounds}, $D_*''(r),H''(r)>0$, so both functions are convex.
It suffices to show
\[
 S_{1+2t}(0)<0,\qquad S_0(1)\le0,\qquad
 \max\{S_0(r_0),S_{1+2t}(r_0)\}<0.
\]
Since $t\ge1/2$, $|Z|\le2t^2/3$ and $S_{1+2t}(0)\le m(|Z|/6-2t^2/3)<0$.
For $r=1$, use $y_m\le(3m+1/5)/4$ and $(1-m)^2/(2m^2+m+1)\ge2/11>h$ to get
\[
 S_0(1)\le\frac{3(m-1/5)}{32m^2}
 \left[h(2m^2+m+1)-(1-m)^2\right]\le0.
\]

It remains to prove $S_0(r_0)<0$ and $S_{1+2t}(r_0)<0$.
Since $(8/9)^3(2/7)>1/5$, the arithmetic--geometric
mean inequality gives the bound on $y_m$ below. For $|Z|$, we use
$(3/2-t)^2/6-2Z=(t-1/2)(3t/2+1/4)\ge0$. Thus
\begin{equation}\label{eq:four-r0-substitution}
 y_m\le\left[\left(\frac{8m}{9}\right)^3\frac27\right]^{1/4}
 \le\frac{2m}{3}+\frac1{14},\qquad
 |Z|\le -Z+\frac{(\frac32-t)^2}{6}.
\end{equation}
At $r=r_0$ in \eqref{def:four-F-Z-r0}, replace $y_m$ and $|Z|$ in
\eqref{def:four-hessians} by their bounds in \eqref{eq:four-r0-substitution}.
Denote the resulting bounds by $s_0(m)$ and $s_1(m)$, keeping $h$ and $\theta$ exact. Thus
\begin{equation}\label{eq:four-r0-upper}
 S_0(r_0)\le s_0(m),\qquad S_{1+2t}(r_0)\le s_1(m).
\end{equation}
Write $m=1/5+8z/35$ with $0\le z\le1$. For $i=0,1$, expand
\begin{equation}\label{def:four-expansion}
 -m^2(6-5m)s_i(m)=\sum_{j=0}^6 p_{ij}z^j
 =\sum_{k=0}^{15}\beta_{ik}\binom{15}k z^k(1-z)^{15-k}.
\end{equation}
Expanding $z^j[z+(1-z)]^{15-j}$ in \eqref{def:four-expansion} gives
\[
 \beta_{ik}=\sum_{j=0}^{\min(k,6)}p_{ij}\frac{\binom kj}{\binom{15}j}>0
 \qquad (i=0,1,\ 0\le k\le15).
\]
To verify $\beta_{ik}>0$, recover the power coefficients $p_{ij}$ by interpolating
$-m^2(6-5m)s_i(m)$ at $z=l/6$ for $0\le l\le6$, then use the formula for $\beta_{ik}$.
The binomial theorem gives $\sum_{k=0}^{15}\binom{15}kz^k(1-z)^{15-k}=1$.
Hence $-m^2(6-5m)s_i(m)\ge\min_k\beta_{ik}>0$.
By \eqref{eq:four-r0-upper}, $S_0(r_0)\le s_0(m)<0$ and $S_{1+2t}(r_0)\le s_1(m)<0$.
We now use convexity of $S_{1+2t}$ on $[0,r_0]$ and of $S_0$ on $[r_0,1]$.
Since $S_0(1)\le0$, we obtain
\[
 \begin{aligned}
 S_{1+2t}(r)&\le\max\{S_{1+2t}(0),S_{1+2t}(r_0)\}<0 &&(0\le r\le r_0),\\
 S_0(r)&\le\frac{1-r}{1-r_0}S_0(r_0)<0 &&(r_0\le r<1).
 \end{aligned}
\]
Thus $Q/\mathcal E(u)\le\min\{S_0(r),S_{1+2t}(r)\}<0$, so $Q<0$ for $1/5\le m\le3/7$.
\end{proof}

\section{Instability in dimension three}\label{sec:three}
To prove Theorem~\ref{thm:stable-classification} for $n=3$, we show that
no smooth positive nonconstant solution of \eqref{def:critical-f} with $\mathcal E(u)\le1$
satisfies \eqref{def:stability-f}.
Let $m=\lambda_{\max}(M)$ as in \eqref{def:integrals}.
Since $\operatorname{tr}M=1$, we have $1/4\le m<1$.
For $m\le3/10$, every eigenvalue satisfies $1/10\le1-3m\le\lambda_i\le3/10$.
We use the same concavity estimate in all four directions and take a weighted sum to eliminate $T$.
For $m\ge3/10$, we show that $Q(\Phi_e,\Phi_e)<0$ for $Me=me$.
Both arguments use $G\ge2^{-1/3}r$ and $r<7/10$ from Lemma~\ref{lem:three-r}.

\begin{lemma}\label{lem:three-r}
Let $u$ be a smooth positive nonconstant solution of \eqref{def:critical-f} with
$\mathcal E(u)\le1$, where $\mathcal E$ is defined in \eqref{def:quadratic-energy}. For $r,G$ in \eqref{def:directional} and \eqref{def:spectral-ratios},
we have $G\ge2^{-1/3}r$ and $r<7/10$.
\end{lemma}
\begin{proof}
Take $\mathcal E$ from \eqref{def:quadratic-energy}, $r$ from \eqref{def:directional} and $m,M$ from \eqref{def:integrals}.
Write $c=2/[3(1-2^{-1/3})]$. Integrating \eqref{def:critical-f} and using \eqref{eq:conformal-multiplier} gives
\[
 0<\int u=\mathcal E(u)^2r-c\,b^T(I-M)b\le \mathcal E(u)^2r .
\]
Since $\mathcal E(u)\le1$, \eqref{def:spectral-ratios} gives
$E_*G=r-(\int u)^2/\mathcal E(u)\ge r(1-r)=2^{-1/3} rE_*$. Dividing by $E_*>0$ gives $G\ge2^{-1/3}r$.

Suppose $r\ge7/10$. Since $63^3>2\cdot50^3$, we have $G\ge7/(10\sqrt[3]2)>5/9$.
With $\Gamma_3$ from \eqref{def:multiplier-C}, set
\begin{equation}\label{def:three-matrices}
 \mathsf A_3=M+\Gamma_3(I-M),\qquad \mathsf B_3=c(I-M)-\mathcal E(u)^{-1}\int\xi\xi^T u^2 .
\end{equation}
Multiplying \eqref{def:critical-f} by $\xi$ and integrating, we obtain from
\eqref{eq:conformal-multiplier} and \eqref{eq:integral-multiplier}
\[
 (1+2^{-1/3})\int\xi u=-\mathcal E(u)\mathsf B_3 b
 =-2^{-1/3}\mathcal E(u)\mathsf B_3\mathsf A_3^{-1}V_0 .
\]

By $0\le\mathcal E(u)^{-1}\int\xi\xi^Tu^2\le rI$,
\[
 \left\|\mathsf B_3-\left[c(I-M)-\frac r2 I\right]\right\|\le\frac r2 .
\]
$y\mapsto\frac{cy-r/2}{1+(\Gamma_3-1)y}$ increases on $[0,1]$. Since
$\mathsf A_3=I+(\Gamma_3-1)(I-M)$, diagonalizing $I-M$ gives
\[
 \left\|\left[c(I-M)-\frac r2 I\right]\mathsf A_3^{-1}\right\|
 =\max_{y\in\operatorname{spec}(I-M)}
 \left|\frac{cy-r/2}{1+(\Gamma_3-1)y}\right|
 \le\max\left\{\frac r2,\frac{c-r/2}{\Gamma_3}\right\}.
\]
The triangle inequality and $\|\mathsf A_3^{-1}\|\le1$ give
\[
 \|\mathsf B_3\mathsf A_3^{-1}\|
 \le\frac r2+\max\left\{\frac r2,\frac{c-r/2}{\Gamma_3}\right\}
 =\max\{r,g(r)\},\qquad g(r)=\frac c{\Gamma_3}+\frac{1-\Gamma_3^{-1}}2 r .
\]
From \eqref{def:multiplier-C}, $g(7/10)\le1$ is equivalent to
$2^{-1/3}\le7/8$. Also $g(r)\ge c/\Gamma_3>1/2$ and $0<g'<1/2$.
For $r\ge7/10$, we have $2(1-r)g'<g(r)$, so $(1-r)g(r)^2$ decreases.
Thus $(1-r)\max\{r,g(r)\}^2\le3/10$.
By \eqref{def:vector-spectral}, $EE_1=4|\int\xi u|^2$. Using $2^{-1/3}E=\mathcal E(u)(1-r)$ and \eqref{eq:vector-harmonic-gain}, we get
\[
 E_1\le (1-r)\|\mathsf B_3\mathsf A_3^{-1}\|^2\left(\frac{|V_0|}{E}\right)^2
 \le\frac3{10}\left(1-\frac G2\right)^2<\frac16,
\]
where $\mathcal E(u)\le1$ and $4\cdot2^{-1/3}\le(1+2^{-1/3})^2$.
Since $2G-1>1/9$, we have
\[
 \frac13\sum_{j\ge3}E_j\le\sum_{j\ge3}\left(1-\frac2j\right)E_j
 =E_1-(2G-1)<\frac{E_1}{3}.
\]
In \eqref{eq:spectral-vector}, $c_1=1/\sqrt2$ and $c_j\le1$.
The Cauchy--Schwarz inequality for $j\ge2$ gives
\[
 \frac{|V_0|}{E}\le\sqrt{\frac{E_1E_2}{2}}+
 \sqrt{(1-E_1)\sum_{j\ge3}E_j}
 <(1+1/\sqrt2)\sqrt{E_1}.
\]
Thus $0<E_1<\frac3{10}(1+1/\sqrt2)^2 E_1<E_1$, a contradiction.
\end{proof}

For $e\in\mathbb S^3$ with $Me=\lambda e$, Lemma~\ref{lem:three-r} gives
$E_*G\ge r(1-r)$ by \eqref{def:spectral-ratios}. Thus \eqref{eq:spectral-commutator} yields
\begin{equation}\label{eq:three-D}
 D\le\frac r4-\frac{E_*G}{12}\le\frac{r(2+r)}{12}.
\end{equation}

\begin{lemma}\label{lem:three-small}
Let $u$ be as in Lemma~\ref{lem:three-r} and let $m=\lambda_{\max}(M)$ be as in \eqref{def:integrals}.
If $1/4\le m\le3/10$, then $u$ does not satisfy \eqref{def:stability-f}.
\end{lemma}
\begin{proof}
Assume \eqref{def:stability-f}. For $m,M$ in \eqref{def:integrals}, choose an orthonormal basis $e_1,\ldots,e_4$ with
$Me_i=\lambda_i e_i$. Since $\sum_i\lambda_i=1$, we have
$1/10\le1-3m\le\lambda_i\le m\le3/10$. Set
\begin{equation}\label{def:three-weights}
 \psi(\lambda)=1+4\lambda+\lambda^2,\qquad \omega(\lambda)=\frac{9\lambda^2}{\psi(\lambda)}.
\end{equation}
For $e=e_i$, write $r,T_i,Y_i,D_i$ as in \eqref{def:directional}.
By \eqref{def:coordinate} and \eqref{def:variation-coefficients},
$t_i=(1-\lambda_i)/(3\lambda_i)$ and $w_i=2/3+2t_i+t_i^2$.
Take $Q$ from \eqref{def:quadratic-form} and $\mathcal E$ from \eqref{def:quadratic-energy}.
To use $\sum_i T_i=0$, divide \eqref{eq:large-Q} by $w_i$ and sum.
Since $1/w_i=\omega(\lambda_i)>0$, \eqref{def:stability-f} gives
\begin{equation}\label{eq:three-weighted-sum}
 0\le\sum_{i=1}^4\frac{Q(\Phi_{e_i},\Phi_{e_i})}{w_i\mathcal E(u)}
 =(1-2^{-1/3})\sum_{i=1}^4\frac{(1+2t_i)Y_i-r/2}{w_i}
 +\sum_{i=1}^4\frac{t_i^2}{w_i}(2^{-1/3}D_i-\lambda_i)-\sum_{i=1}^4T_i.
\end{equation}
Since $\sum_i(e_i\cdot\xi)^2=1$, we have $\sum_iY_i=r$ and
$\sum_iT_i=b\cdot\int\xi u^3/\mathcal E(u)=0$ by \eqref{def:critical-f}.
By Lemma~\ref{lem:three-r} and \eqref{eq:three-D},
$2^{-1/3}D_i\le2^{-1/3}r(2+r)/12<2/15$.

Since $\sum_i\psi(\lambda_i)=8+\sum_i \lambda_i^2<9$, the Cauchy--Schwarz inequality gives $\sum_i\omega(\lambda_i)\ge9(\sum_i \lambda_i)^2/\sum_i\psi(\lambda_i)>1$.
Using $\psi$ in \eqref{def:three-weights}, the coefficients of $Y_i$ inside the
first sum and of $2^{-1/3}D_i-\lambda_i$ in the second sum of \eqref{eq:three-weighted-sum} are
\[
 \frac{1+2t_i}{w_i}=\frac{3\lambda_i(2+\lambda_i)}{\psi(\lambda_i)}<1,\qquad
 \frac{t_i^2}{w_i}=v(\lambda_i),\qquad v(\lambda)=\frac{(1-\lambda)^2}{\psi(\lambda)} .
\]
Using $\sum_iY_i=r$, $r<7/10$ and $1-2^{-1/3}<3/14$ in \eqref{eq:three-weighted-sum} gives
\begin{equation}\label{eq:three-weighted-upper}
 \sum_i\left(\lambda_i-\frac{2}{15}\right)v(\lambda_i)
 \le (1-2^{-\frac{1}{3}})r\left(1-\frac12\sum_i\omega(\lambda_i)\right)<\frac{3}{40} .
\end{equation}

We now bound the sum in \eqref{eq:three-weighted-upper} from below.
For $f(y)=(y-2/15)v(y)$ on $[1/10,3/10]$, we have
\[
 f''(y)=\frac{4(62y^3+45y^2-6y-23)}{5(y^2+4y+1)^3}<0.
\]
By concavity on $[1/10,3/10]$,
$f(\lambda_i)\ge(3/2-5\lambda_i)f(1/10)+(5\lambda_i-1/2)f(3/10)$.
Summing over $i$ and using $\sum_i\lambda_i=1$ gives
\[
 \sum_i f(\lambda_i)\ge f(1/10)+3f(3/10)>-\frac1{50}+\frac3{30}=\frac2{25}>\frac3{40}.
\]

This contradicts \eqref{eq:three-weighted-upper}.
Thus $u$ cannot satisfy \eqref{def:stability-f} when $1/4\le m\le3/10$.
\end{proof}

For $m\ge3/10$, choose $e_{\max}\in\mathbb S^3$ with $Me_{\max}=me_{\max}$.
By \eqref{def:coordinate}, $0<t=(1-m)/(3m)\le7/9$. Set
\begin{equation}\label{def:three-h}
 h=1-2^{-1/3}.
\end{equation}
\begin{lemma}\label{lem:three-large}
Let $u$ be as in Lemma~\ref{lem:three-r}. If $m=\lambda_{\max}(M)\ge3/10$ in
\eqref{def:integrals}, then $u$ does not satisfy \eqref{def:stability-f}.
\end{lemma}
\begin{proof}
Take $r,T$ from \eqref{def:directional} with $e=e_{\max}$ and $h$ from \eqref{def:three-h}.
By \eqref{eq:integral-bounds} and $\Gamma_3>4$,
\[
 \frac{|T|}{mr}\le\min\left\{\frac{3h}{2},\frac{1-r}{4r}\right\}.
\]
By \eqref{eq:hermite}, we may take $\ell=hrm/(1-2hr)$ in \eqref{eq:remove-Y}.
For $Q$ in \eqref{def:quadratic-form} and $\Phi_{e_{\max}}$ in \eqref{def:coordinate}, we use \eqref{eq:three-D} and $m^{-1}=1+3t$ to bound $Q(\Phi_{e_{\max}},\Phi_{e_{\max}})/(\mathcal E(u)mr)$ by
\begin{equation}\label{eq:three-middle-Q}
 U(t)=\frac{(1-h)(2+r)}{12}(1+t)^2(1+3t)
 -\frac{h(1+3t)}2-\frac{h(1+2t)}{1-2hr}-\frac{t^2}{r}
 +\left(\frac13-t^2\right)\frac{T}{mr}.
\end{equation}
Hold $r$ and $T/(mr)$ fixed as $t$ varies, and set $L=7/9$.
Since $t^3\le Lt^2$ for $0\le t\le L$ and the coefficient of $t^3$ is positive, we have
\[
 U(t)\le(1-t/L)\big[(1+t/L)U(0)+tU'(0)\big]+(t/L)^2U(L).
\]
By Lemma~\ref{lem:three-r}, $r<7/10$. Using $|T|/(mr)\le3h/2$,
$10/49<h<3/14$, and $(1-2hr)^{-1}\ge1+2hr$, we obtain
\[
 \begin{aligned}
 U(0)&\le(2+r)/15-h-2h^2r<-1/15,\\
 U'(0)&\le(2+r)/3-7h/2-4h^2r<1/12 .
 \end{aligned}
\]
Hence $(1+t/L)U(0)+tU'(0)<-1/15+L/12<0$.

At $t=L$, use $|T|/(mr)\le(1-r)/(4r)$ in \eqref{eq:three-middle-Q} to get
\[
 U(L)\le\frac{(1-h)(2+r)}{12}(1+L)^2(1+3L)
 -\frac{h(1+3L)}2-\frac{h(1+2L)}{1-2hr}
 -\frac{L^2}{r}+\left(L^2-\frac13\right)\frac{1-r}{4r}.
\]
For $0<r\le7/10$, the upper bound for $U(L)$ increases with $r$. Indeed, the part proportional to $2+r$ increases, and
\[
 \frac{d}{dr}\left[-\frac{h(1+2L)}{1-2hr}-\frac{L^2}{r}
 +\left(L^2-\frac13\right)\frac{1-r}{4r}\right]
 =\frac{3L^2+1/3}{4r^2}-\frac{2h^2(1+2L)}{(1-2hr)^2}>0
\]
because $2hr<3/10$ and $h<3/14$. Substituting $r=7/10$ and $L=7/9$
in the bound for $U(L)$ and using $1-h<4/5$ and $h>10/49$ gives $U(L)<0$.
Thus $U(t)<0$, contrary to \eqref{def:stability-f}.
\end{proof}

\section{\texorpdfstring{Spectral and dual estimates in dimension two}{Spectral and dual estimates in dimension two}}\label{sec:two}
Let $n=2$ and $m=\lambda_{\max}(M)$ as in \eqref{def:integrals}.
To prove Theorem~\ref{thm:stable-classification}, we need two estimates.
For $r$ in \eqref{def:directional}, Theorem~\ref{thm:two-first-r} gives $r<3/4$ when $m\le2/3$.
For all $m$, Theorem~\ref{thm:signed-dual} relates the dual integral
$\langle u^3,K(u^3)\rangle$ with $K$ from \eqref{def:dual-kernel} to the spherical harmonics of $u$.
Section~\ref{sec:two-cases} uses the bound on $r$ and the dual inequality.

\subsection{The first spherical harmonic and the dual inequality}
For $u\in H^{1/2}(\mathbb S^2)$ with $\int u^4=1$, set
\begin{equation}\label{def:two-X}
 X=u/\sqrt{\mathcal E(u)},\qquad X_j=\operatorname{proj}_{\mathcal H_j}X,\qquad X_0=\int X,
\end{equation}
where $\mathcal E$ and $\mathcal H_j$ are as in \eqref{def:quadratic-energy} and \eqref{def:harmonic-projection}.
Then \eqref{def:directional} and \eqref{def:spectral-ratios} give
\begin{equation}\label{def:two-normalization}
 \int X^2=r,\qquad \langle X,\Lambda X\rangle=E_*=\frac{1-r}{\sqrt2}.
\end{equation}
We first project \eqref{def:critical-f} onto $\mathcal H_1$ to bound $r$.

\begin{theorem}\label{thm:two-first-r}
Let $u$ be a smooth positive nonconstant solution of \eqref{def:critical-f}
with $\mathcal E(u)\le1$, where $\mathcal E$ is defined in \eqref{def:quadratic-energy}.
For $m=\lambda_{\max}(M)$ in \eqref{def:integrals} and $r$ in \eqref{def:two-normalization},
we have $r<3/4$ whenever $m\le2/3$.
\end{theorem}
\begin{proof}
Take $X,X_0,X_j$ from \eqref{def:two-X}, $E_j,G$ from \eqref{def:spectral-ratios} and $r,E_*$ from \eqref{def:two-normalization}.
Set $z_1=\int\xi X$ and let $V_0(X)$ be given by \eqref{def:vector-spectral}.

For $n=2$, the constants in \eqref{eq:conformal-multiplier} and
\eqref{def:multiplier-C} simplify to
\begin{equation}\label{def:two-coordinate-constants}
 c_0=\frac{1}{2(1-1/\sqrt2)}=1+\frac1{\sqrt2},\qquad
 \Gamma_2=\frac32+\sqrt2.
\end{equation}
Take $b$ from \eqref{def:critical-f} and $m,M$ from \eqref{def:integrals}.
We eliminate $b$ from \eqref{eq:conformal-multiplier} using
\eqref{eq:integral-multiplier}. Expanding $\int\xi X^2$ about $X_0$ then gives
\begin{equation}\label{def:first-degree-matrix}
 2X_0z_1=-\int\xi(X-X_0)^2-\mathsf A_2 V_0(X),\qquad
 \mathsf A_2=\sqrt2\,c_0(I-M)[M+\Gamma_2(I-M)]^{-1}.
\end{equation}
Since $0\le M\le I$, diagonalizing $M$ in \eqref{def:first-degree-matrix} gives
\[
 \mathsf A_2=\mathsf A_2^{\mathsf T},\qquad 0\le \mathsf A_2\le\frac{\sqrt2\,c_0}{\Gamma_2}I=2(\sqrt2-1)I.
\]

Since $u$ is positive and nonconstant, $X_0>0$, $0<r<1$ and $E_*>0$.
The definitions in \eqref{def:vector-spectral} and
\eqref{def:spectral-ratios} give
\begin{equation}\label{def:two-projections}
 E_j=\frac{j\|X_j\|_2^2}{E_*}\quad(j\ge1),\qquad
 E_*G=\sum_{j\ge1}\|X_j\|_2^2=r-X_0^2 .
\end{equation}
For $v_j=\int\xi X_jX_{j+1}$, orthogonality gives
$\int\xi(X-X_0)^2=2\sum_{j\ge1}v_j$, and \eqref{eq:adjacent-vector} gives
$V_0(X)=2\sum_{j\ge1}jv_j$. Thus \eqref{def:coordinate-coefficients} and \eqref{def:first-degree-matrix} give
\[
 |v_j|\le\frac{j+1}{\sqrt{(2j+1)(2j+3)}}\|X_j\|_2\|X_{j+1}\|_2,
 \qquad
 2X_0z_1=-2\sum_{j\ge1}(I+j\mathsf A_2)v_j.
\]
Apply the triangle inequality with $\|I+j\mathsf A_2\|\le1+2j(\sqrt2-1)$ and $\|X_j\|_2=\sqrt{E_*E_j/j}$. Using $|z_1|^2=E_*E_1/3$ and dividing by $E_*$ gives
\begin{equation}\label{def:first-degree-coefficients}
 2X_0\sqrt{\frac{E_1}{3E_*}}\le2\sum_{j\ge1}\chi_j\sqrt{E_jE_{j+1}},\qquad
 \chi_j=\left(2(\sqrt2-1)+\frac{1}{j}\right)\sqrt{\frac{j(j+1)}{(2j+1)(2j+3)}}.
\end{equation}
Suppose $m\le2/3$ and $r\ge3/4$. By Lemma~\ref{lem:two-variance}, $G\ge r/\sqrt2$ and
$X_0^2E_1\le(9r/2)(G-r/\sqrt2)$.
Since $X_0^2/r\ge1-E_*/r\ge1-1/(3\sqrt2)>3/4$, we obtain
\[
 G\ge\frac{3}{4\sqrt2}+\frac{E_1}{6}.
\]
Set $z=\sum_{j\ge3}E_j$. Since $2G-1\le E_1-z/3$, we have
\begin{equation}\label{eq:two-tail-bound}
 0\le z\le2E_1-3(3\sqrt2/4-1)<2E_1-\frac16,\qquad
 G\le\frac{1+E_1}{2}.
\end{equation}
Both factors in
\[
 \chi_j^2=\left(\sqrt2-1+\frac{2-\sqrt2}{2j+1}\right)
       \left(\sqrt2-1+\frac{2-\sqrt2+1/j}{2j+3}\right)
\]
decrease with $j$. In particular $\chi_j\le \chi_2$ for $j\ge2$, and direct
substitution of $j=1,2$ gives $\chi_1^2+\chi_2^2<3/4$.
We have $E_1>0$, as follows from \eqref{eq:two-tail-bound}.
Apply Cauchy--Schwarz to the sum over $j\ge2$ in \eqref{def:first-degree-coefficients},
then to the resulting two summands. This gives
\[
 \begin{aligned}
 X_0\sqrt{\frac{E_1}{3E_*}}
 &\le \chi_1\sqrt{E_1(1-E_1-z)}+\chi_2\sqrt{(1-E_1)z}\\
 &\le\sqrt{(\chi_1^2+\chi_2^2)\bigl[E_1(1-E_1-z)+(1-E_1)z\bigr]}.
 \end{aligned}
\]
Since $X_0^2/E_*=r/E_*-G$, use $r/E_*\ge3\sqrt2$ and \eqref{eq:two-tail-bound} to get
\begin{equation}\label{eq:first-degree-upper}
 \frac{3\sqrt2-1/2}{6}
 \le\frac{X_0^2}{6E_*}+\frac{E_1}{12}
 \le\frac38\left(1-E_1-z+\frac{1-E_1}{E_1}z\right)+\frac{E_1}{12}.
\end{equation}
The right side is linear in $z$. At $z=0$ it is at most $3/8$.
At $z=2E_1-1/6$, substitution and the arithmetic--geometric mean inequality give
\[
 \frac38\left(1-E_1-z+\frac{1-E_1}{E_1}z\right)+\frac{E_1}{12}
 \le\frac54-\frac{16E_1}{9}-\frac1{16E_1}
 \le\frac7{12}<\frac{3\sqrt2-1/2}{6}.
\]
This contradicts \eqref{eq:first-degree-upper} and proves $r<3/4$.
\end{proof}

For $n=2$, the dual of \eqref{eq:classical} is the sharp Hardy--Littlewood--Sobolev
inequality \cite{Lieb,FrankLieb}
\begin{equation}\label{eq:two-dual-trace}
 \langle g,P_1^{-1}g\rangle\le\|g\|_{4/3}^2,\qquad g\in L^{4/3}(\mathbb S^2).
\end{equation}
We average \eqref{eq:two-dual-trace} over directions on $\mathbb S^2$.

Let $K$ be the integral operator on $\mathbb S^2$ with kernel $K(\xi\cdot\eta)$, where for $-1\le t<1$,
\begin{equation}\label{def:dual-kernel}
 K(t)=\sqrt2 \Psi(t)\mathcal G(t),\quad
 \Psi(t)=\frac{\sqrt{1-t^2}+(\pi-\arccos t)t}{\pi},\quad
 \mathcal G(t)=(2-2t)^{-1/2}.
\end{equation}
For $\mathcal H_j$ in \eqref{def:harmonic-projection}, define
\begin{equation}\label{def:dual-spectrum}
 K|_{\mathcal H_j}=\kappa_j I,\qquad
 D_j=1+\sqrt2 j-\kappa_j^{-1}.
\end{equation}

\begin{theorem}\label{thm:signed-dual}
Let $u\in H^{1/2}(\mathbb S^2)$ satisfy $u\ge0$,
$\int u^4=1$, $\int\xi u^4=0$ and $\mathcal E(u)\le1$, where $\mathcal E$ is defined in \eqref{def:quadratic-energy}.
\begin{enumerate}
\renewcommand{\labelenumi}{(\roman{enumi})}
\item With $X_0,X_j$ from \eqref{def:two-X}, $K$ from \eqref{def:dual-kernel} and $\kappa_0,D_j$ from \eqref{def:dual-spectrum}, we have
\begin{equation}\label{eq:dual}
 1-\langle u^3,K(u^3)\rangle
 \le (1-\kappa_0)\mathcal E(u)\left(\int u^3\right)^2
 -\left(\sqrt{\mathcal E(u)}\int u^3-X_0\right)^2
 -\sum_{j\ge1}D_j\|X_j\|_2^2.
\end{equation}
\item For $h=1-1/\sqrt2$, the coefficients in \eqref{def:dual-spectrum} satisfy
\[
 D_j\ge h\quad(j\ge1),\qquad h+\tfrac14<D_1<h+\tfrac13<D_2,\quad D_3>h+\tfrac16.
\]
\end{enumerate}
\end{theorem}
\begin{proof}
Take $\mathcal E$ from \eqref{def:quadratic-energy}, $\mathcal H_j$ from \eqref{def:harmonic-projection} and $L$ from \eqref{def:operators}.
Set $f=\sqrt{\mathcal E(u)}\,u^3\in L^{4/3}(\mathbb S^2)$.
For each $j\ge0$, define $f_j\in\mathcal H_j$ by
$\int f_jY=\int fY$ for every $Y\in\mathcal H_j$.
The identity $\int f_jY=\int fY$ determines $f_j$ uniquely by the $L^2$ inner product on $\mathcal H_j$.
By \eqref{def:two-X}, $\langle f,X\rangle=\int u^4=1=\langle X,LX\rangle$.
Since $\mathcal E(u)\le1$ and the kernel in \eqref{def:dual-kernel} is nonnegative, we have
\[
 1-\langle u^3,K(u^3)\rangle
 \le 1-\langle f,Kf\rangle
 =2\langle f,X\rangle-\langle X,LX\rangle-\langle f,Kf\rangle .
\]
We complete the square separately for each $j\ge1$.
By \eqref{def:dual-spectrum} and Lemma~\ref{lem:two-kernel-spectrum}, $\kappa_j>0$ and
\begin{equation}\label{eq:dual-degree-j}
\begin{aligned}
 \mathcal B_j
 &=2\langle f_j,X_j\rangle-(1+\sqrt2 j)\|X_j\|_2^2-\kappa_j\|f_j\|_2^2\\
 &=-\kappa_j\|f_j-\kappa_j^{-1}X_j\|_2^2-D_j\|X_j\|_2^2 .
\end{aligned}
\end{equation}
For $j=0$, we have $f_0=\sqrt{\mathcal E(u)}\int u^3$ and
\[
 2f_0X_0-X_0^2-\kappa_0f_0^2=(1-\kappa_0)f_0^2-(f_0-X_0)^2 .
\]
To sum \eqref{eq:dual-degree-j} for $f\in L^{4/3}$, we first bound $\langle f,Kf\rangle$.
Since $\Psi(-1)=0$, $\Psi(1)=1$ and $\Psi'(t)=1-\arccos(t)/\pi\ge0$,
we have $0\le K(t)\le\sqrt2\,\mathcal G(t)$.
By Lemma~\ref{lem:zonal-comparison} and \eqref{def:P1}, $\mathcal G$ is the kernel of $P_1^{-1}$.
For $g,h\in L^{4/3}(\mathbb S^2)$, the Cauchy--Schwarz inequality for
$\langle g,P_1^{-1}h\rangle$ and \eqref{eq:two-dual-trace} give
\[
 |\langle g,Kh\rangle|
 \le\sqrt2\,\langle |g|,P_1^{-1}|h|\rangle
 \le\sqrt2\,\|g\|_{\frac{4}{3}}\|h\|_{\frac{4}{3}}.
\]
For the Poisson operator $T_s$ in \eqref{def:poisson-operator}, $(T_sf)_j=s^jf_j$.
As $s\uparrow1$, we have $T_sf\to f$ in $L^{4/3}$. The bound on $|\langle g,Kh\rangle|$,
orthogonality, and monotone convergence for $\kappa_j>0$ give
\[
 \langle f,Kf\rangle=\lim_{s\uparrow1}\langle T_sf,K(T_sf)\rangle
 =\lim_{s\uparrow1}\sum_{j\ge0}s^{2j}\kappa_j\|f_j\|_2^2
 =\sum_{j\ge0}\kappa_j\|f_j\|_2^2 .
\]
The harmonic sums of $X$ converge in $H^{1/2}$ and hence in $L^4$, so
$\langle f,X\rangle=\sum_{j\ge0}\langle f_j,X_j\rangle$. Evaluating the expression at $j=0$ and using \eqref{eq:dual-degree-j} for $j\ge1$ gives
\begin{equation}\label{eq:dual-full}
 1-\langle u^3,K(u^3)\rangle
 \le (1-\kappa_0)f_0^2-(f_0-X_0)^2+\sum_{j\ge1}\mathcal B_j .
\end{equation}
Since $\mathcal B_j\le-D_j\|X_j\|_2^2$ by \eqref{eq:dual-degree-j},
\eqref{eq:dual-full} implies \eqref{eq:dual}. Lemma~\ref{lem:two-kernel-spectrum} proves (ii).
\end{proof}

\subsection{A lower bound for the variance}
Under the hypotheses of Theorem~\ref{thm:two-first-r}, we derive the bound on $G$
used in its proof. Recall $c_0,\Gamma_2$ from \eqref{def:two-coordinate-constants}.
By \eqref{eq:vector-harmonic-gain}, $|V_0(X)|\le E_*(1-7G/15)$.
Since $V_0(u)=\mathcal E(u)V_0(X)$ and $\sqrt2 E_*=1-r$, \eqref{eq:integral-multiplier}
and \eqref{eq:conformal-multiplier} give
\begin{equation}\label{def:two-multiplier}
 \frac{|b|}{\mathcal E(u)}\le\frac{(1-r)(1-7G/15)}{d_m},\qquad
 d_m=m+\Gamma_2(1-m),\qquad
 \int\xi X^2=-c_0(I-M)\frac{b}{\mathcal E(u)}.
\end{equation}

\begin{lemma}\label{lem:two-variance}
Let $u$ satisfy the hypotheses of Theorem~\ref{thm:two-first-r}.
For $m=\lambda_{\max}(M)$ in \eqref{def:integrals} and $c_0$ in \eqref{def:two-coordinate-constants}, set
\begin{equation}\label{def:variance-c}
 c=\frac{m}{c_0(1-m)}.
\end{equation}
With $G,r,d_m$ from \eqref{def:spectral-ratios}, \eqref{def:directional} and \eqref{def:two-multiplier} and the positive part in \eqref{def:signed-parts}, we have
\begin{equation}\label{eq:scalar-phi}
 \frac{\sqrt2\,r}{G}
 \le 2+\min\left\{\frac{m(1-r)}{d_m^2},\frac{(c-2)_+^2}{4c}\right\}.
\end{equation}
If $m\le2/3$, then for $X_0$ in \eqref{def:two-X} and $E_1$ in \eqref{def:spectral-ratios},
\begin{equation}\label{eq:two-weighted-first}
 X_0^2E_1\le\frac{9r}{2}\left(G-\frac r{\sqrt2}\right).
\end{equation}
\end{lemma}
\begin{proof}
With $\mathcal E$ from \eqref{def:quadratic-energy} and $b$ from \eqref{def:critical-f},
set $w=(\mathcal E(u)+b\cdot\xi)u^2$. For $X,X_0$ in \eqref{def:two-X} and $L$ in
\eqref{def:operators}, $LX=Xw$ and $L1=1$ give $\int X=\int Xw$.
Using $r$ from \eqref{def:two-normalization}, $M$ from \eqref{def:integrals}
and $c_0$ from \eqref{def:two-coordinate-constants}, we obtain from
\eqref{def:critical-f} and \eqref{def:two-multiplier}
\[
 \int X(1-w)=0,\qquad \int w=\mathcal E(u)^2r-c_0 b^T(I-M)b,\qquad \int w^2=\mathcal E(u)^2+b^TMb .
\]
Set $\omega=1-\int w\ge1-r>0$. The identity $\int X(1-w)=0$ gives
$\omega=\int(1-X_0X/r)(1-w)$. By Cauchy--Schwarz, we have
\[
 \omega^2=\left(\int\left(1-\frac{X_0X}{r}\right)(1-w)\right)^2
 \le \frac{r-X_0^2}{r}\int(1-w)^2\le\frac{r-X_0^2}{r}(2\omega+b^TMb).
\]
Here $\int(1-X_0X/r)^2=1-X_0^2/r$ and
$\int(1-w)^2=2\omega+\mathcal E(u)^2-1+b^TMb\le2\omega+b^TMb$.
Using $r-X_0^2=(1-r)G/\sqrt2$ from \eqref{def:two-projections}, we obtain
\begin{equation}\label{eq:variance-omega}
 \frac{\sqrt2\,r}{G}
 \le \frac{1-r}{\omega}\left(2+\frac{b^TMb}{\omega}\right).
\end{equation}
For $m$ in \eqref{def:integrals}, using $b^TMb\le m|b|^2$, $|b|\le(1-r)/d_m$ from \eqref{def:two-multiplier} and $\omega\ge1-r$ gives
$\sqrt2\,r/G\le 2+m(1-r)/d_m^2$ in \eqref{eq:scalar-phi}.

For $c$ in \eqref{def:variance-c} and the second bound in \eqref{eq:scalar-phi}, set $y=1-(1-r)/\omega\in[0,1)$. Since
$M\le mI$ and $\mathcal E(u)\le1$, we have
\begin{equation}\label{eq:variance-quadratic}
 b^TMb\le\frac{m}{1-m}b^T(I-M)b
 =c\bigl[\omega-(1-\mathcal E(u)^2r)\bigr]\le c\omega y .
\end{equation}
Using \eqref{eq:variance-quadratic} in \eqref{eq:variance-omega} and completing the square in $y$ gives
\[
 \frac{\sqrt2\,r}{G}\le (1-y)(2+cy)
 \le 2+(c-2)_+y-cy^2\le 2+\frac{(c-2)_+^2}{4c}.
\]
This proves \eqref{eq:scalar-phi}.

Now assume $m\le2/3$. Following the idea of \cite[Lemma~6.6]{WYY}, we estimate the first
spherical harmonic by keeping the square in the Cauchy--Schwarz inequality.
Set
\[
 R=1-w-2(1-X_0X/r),\qquad B=2c_0(I-M)-M .
\]
Since $\int X(1-w)=0$ and $r-X_0^2=E_*G$, we obtain
\[
 \begin{aligned}
 \|R\|_2^2
 &=\int(1-w)^2-4\omega+\frac{4E_*G}{r}\\
 &=\frac{4E_*}{r}\left(G-\frac r{\sqrt2}\right)
 -(1+2r)(1-\mathcal E(u)^2)-b^TBb .
 \end{aligned}
\]
Let $N=\int\xi\xi^T X^2$. Since $0\le N\le rI\le I$, we have $\|N-I/2\|\le1/2$.
For $1/3\le y\le1$, convexity and the values at $1/3,1$ give
\[
 2(c_0y-1/2)^2+1/2\le\frac76[(2c_0+1)y-1].
\]
Substituting each eigenvalue of $I-M$ for $y$ in the quadratic inequality gives
\[
 |[c_0(I-M)-N]b|^2
 \le2|[c_0(I-M)-I/2]b|^2+\frac12|b|^2\le\frac76 b^TBb .
\]
By \eqref{def:two-multiplier}, $\int\xi w=\mathcal E(u)[N-c_0(I-M)]b$.
Writing $w_1,R_1$ for the projections onto $\mathcal H_1$, we get
$\|w_1\|_2^2=3|\int\xi w|^2\le(7/2)b^TBb$.
Since $R_1+w_1=2X_0X_1/r$, the Cauchy--Schwarz inequality gives
\[
 \frac{4X_0^2E_*E_1}{r^2}
 =\|R_1+w_1\|_2^2
 \le\frac92\bigl(\|R\|_2^2+b^TBb\bigr)
 \le\frac{18E_*}{r}\left(G-\frac r{\sqrt2}\right).
\]
This proves \eqref{eq:two-weighted-first}.
\end{proof}

\subsection{The averaged kernel and its eigenvalues}

To compute the spectrum of the averaged kernel in \eqref{def:dual-kernel},
we first record the formulas for zonal kernels on $\mathbb S^2$.
We use Rodrigues' formula for the Legendre polynomials \cite[Section~18.5(ii)]{DLMF}
\begin{equation}\label{def:legendre}
 \mathsf P_j(t)=\frac{1}{2^j j!}\frac{d^j}{dt^j}(t^2-1)^j,
 \qquad j=0,1,\ldots,\quad -1\le t\le1.
\end{equation}
Their generating function \cite[(18.12.11)]{DLMF} is
\begin{equation}\label{eq:legendre-generating}
 (1-2tz+z^2)^{-\frac{1}{2}}=\sum_{j\ge0}\mathsf P_j(t)z^j,
 \qquad |z|<1,\quad -1\le t\le1.
\end{equation}

The Funk--Hecke formula gives the eigenvalues of the kernels used below.
\begin{lemma}\label{lem:zonal-comparison}
Let $F\in L^1(-1,1)$ and $Y\in\mathcal H_j$ as in \eqref{def:harmonic-projection} on $\mathbb S^2$.
With $d\sigma$ from \eqref{def:measures} and $\mathsf P_j$ from \eqref{def:legendre}, we have for $\xi\in\mathbb S^2$
\begin{equation}\label{eq:zonal-eigenvalue}
 \int_{\mathbb S^2}F(\xi\cdot\eta)Y(\eta)\,d\sigma(\eta)
 =\lambda_j(F)Y(\xi),\qquad
 \lambda_j(F)=\frac12\int_{-1}^1 F(t)\mathsf P_j(t)\,dt.
\end{equation}

For $F(t)=(2-2t)^{-1/2}$, we have $\lambda_j(F)=1/(2j+1)$.
If $F(t)=\sum_{k=0}^{\infty}c_kt^k$ on $(-1,1)$ with $c_k\ge0$ for $k\ge1$, then $\lambda_j(F)\ge0$ for $j\ge1$.
\end{lemma}
\begin{proof}
With $d\sigma=dS/(4\pi)$ from \eqref{def:measures}, the Funk--Hecke formula
\cite[Theorem~1.2.9]{DaiXu} gives \eqref{eq:zonal-eigenvalue}.

Take $\mathsf P_j$ from \eqref{def:legendre}.
For $0<z<1$, use \eqref{eq:legendre-generating} and the orthogonality of the Legendre polynomials to compute
\[
 \frac12\int_{-1}^1\frac{\mathsf P_j(t)}{\sqrt{1-2zt+z^2}}\,dt
 =\sum_{k=0}^{\infty}z^k\,\frac12\int_{-1}^1\mathsf P_k(t)\mathsf P_j(t)\,dt
 =\frac{z^j}{2j+1}.
\]
Here $|\mathsf P_k(t)|\le1$ gives uniform convergence for each fixed $z<1$.
For $1/2\le z<1$, we have $(1-z)^2+2z(1-t)\ge1-t$, so
\[
 \frac{|\mathsf P_j(t)|}{\sqrt{1-2zt+z^2}}\le (1-t)^{-\frac{1}{2}},
 \qquad \int_{-1}^1(1-t)^{-\frac{1}{2}}\,dt=2\sqrt2 .
\]
The dominated convergence theorem therefore gives
\[
 \frac12\int_{-1}^1\frac{\mathsf P_j(t)}{\sqrt{2-2t}}\,dt
 =\lim_{z\uparrow1}\frac{z^j}{2j+1}=\frac{1}{2j+1}.
\]

For $k\ge1$ and a real spherical harmonic $Y$, the kernel $(\xi\cdot\eta)^k$
has nonnegative quadratic form, since
\[
 \iint(\xi\cdot\eta)^kY(\xi)Y(\eta)\,d\sigma(\xi)d\sigma(\eta)
 =\left|\int \xi^{\otimes k}Y(\xi)\,d\sigma(\xi)\right|^2.
\]
For $j\ge1$, $\int Y=0$, so $\lambda_j(\sum_{k=0}^N c_kt^k)\ge0$.
Since $|\mathsf P_j(t)|\le1$ and
$\sum_{k=1}^N c_k|t|^k\le F(|t|)-c_0\in L^1(-1,1)$,
the dominated convergence theorem in \eqref{eq:zonal-eigenvalue} gives $\lambda_j(F)\ge0$.
\end{proof}

As in \cite[Section~3]{FJWX}, we apply the dual trace inequality to $(z\cdot\xi)_\pm u^3$ separately and average over $z$.
\begin{lemma}\label{lem:two-average}
Let $u\in L^4(\mathbb S^2)$ satisfy $u\ge0$, $\int u^4=1$ and $\int\xi u^4=0$. Put $M=\int\xi\xi^T u^4$ as in \eqref{def:integrals}. For $K$ in \eqref{def:dual-kernel}, we have
\begin{equation}\label{eq:dual-average-bound}
 \langle u^3,K(u^3)\rangle\le\sqrt{\frac2\pi+(1-\frac2\pi)\operatorname{tr}(M^2)}.
\end{equation}
\end{lemma}
\begin{proof}
Fix $z\in\mathbb S^2$. Using \eqref{def:signed-parts}, set $A_\pm=\int(\xi\cdot z)_\pm u^4$ and
$B_\pm=\int(\xi\cdot z)_\pm^2u^4$.
Since $\int\xi u^4=0$, we have $A_+=A_-$. H\"older's inequality gives
\[
 \int(\xi\cdot z)_\pm^{\frac{4}{3}}u^4\le A_\pm^{\frac{2}{3}}B_\pm^{\frac{1}{3}},\qquad
 A_+=A_-=\frac12\int|\xi\cdot z|u^4.
\]
Since $\sqrt{B_+}+\sqrt{B_-}\le\sqrt{2(B_++B_-)}$, we obtain
\begin{equation}\label{eq:signed-norms}
 \sum_\pm\|(\xi\cdot z)_\pm u^3\|_{\frac{4}{3}}^2
 \le\frac1{\sqrt2}\left(\int|\xi\cdot z|u^4\right)
 \left(\int(\xi\cdot z)^2u^4\right)^{\frac{1}{2}}.
\end{equation}
To average over $z$, we first bound the integral of $|z\cdot\xi||z\cdot\eta|$.
Take $K,\Psi,\mathcal G$ from \eqref{def:dual-kernel}.
For $0<t<1$, we have
\[
 \frac{d}{d(t^2)}\bigl(\sqrt{1-t^2}+t\arcsin t\bigr)
 =\frac{\arcsin t}{2t}=\frac12\int_0^1(1-t^2s^2)^{-1/2}\,ds.
\]
Thus $\sqrt{1-t^2}+t\arcsin t$ is convex in $t^2$, so
\[
 \sqrt{1-t^2}+t\arcsin t\le (1-t^2)\cdot1+t^2\cdot\frac{\pi}{2}
 \qquad (|t|\le1).
\]
Write $t=\xi\cdot\eta=\cos\alpha$ with $0\le\alpha\le\pi$.
In coordinates with $\xi=(1,0,0)$ and $\eta=(\cos\alpha,\sin\alpha,0)$,
$\int(z_1^2+z_2^2)\,d\sigma=2/3$. Integrating in the polar angle gives
\begin{equation}\label{eq:averaged-absolute-product}
\begin{aligned}
 3\int |z\cdot\xi||z\cdot\eta|\,d\sigma(z)
 &=\frac2\pi\int_{-\pi/2}^{\pi/2}\cos v\,|\cos(v-\alpha)|\,dv\\
 &=\frac2\pi\big[\sin\alpha+(\pi/2-\alpha)\cos\alpha\big]
 \le\frac2\pi+\left(1-\frac2\pi\right)t^2 .
\end{aligned}
\end{equation}
Using $\int(z\cdot\xi)(z\cdot\eta)\,d\sigma(z)=t/3$ and the identity
\[
 \sum_{\pm}(z\cdot\xi)_\pm(z\cdot\eta)_\pm
 =\frac12\left[|z\cdot\xi||z\cdot\eta|+(z\cdot\xi)(z\cdot\eta)\right],
\]
the exact integral in \eqref{eq:averaged-absolute-product} gives
$3\sum_\pm\int(z\cdot\xi)_\pm(z\cdot\eta)_\pm d\sigma(z)=\Psi(t)$.
For $P_1$ in \eqref{def:P1}, the kernel of $P_1^{-1}$ is $\mathcal G$ by Lemma~\ref{lem:zonal-comparison}.
Applying \eqref{eq:two-dual-trace} to $(z\cdot\xi)_\pm u^3$ and averaging gives
\begin{equation}\label{eq:two-averaged-norm}
 \langle u^3,K(u^3)\rangle
 \le 3\sqrt2\int_{\mathbb S^2}\sum_\pm\|(z\cdot\xi)_\pm u^3\|_{\frac{4}{3}}^2\,d\sigma(z).
\end{equation}
Take $M$ from \eqref{def:integrals}.
Put $I(z)=\int|z\cdot\xi|u(\xi)^4\,d\sigma(\xi)$.
By \eqref{eq:signed-norms}, \eqref{eq:two-averaged-norm} and the Cauchy--Schwarz inequality in $z$, we obtain
\[
 \langle u^3,K(u^3)\rangle
 \le 3\int I(z)\sqrt{z^TMz}\,d\sigma(z)
 \le \left(3\int I(z)^2\,d\sigma(z)\right)^{\frac{1}{2}},
\]
since $\int z^TMz\,d\sigma(z)=1/3$. Expanding $I(z)^2$ and using \eqref{eq:averaged-absolute-product} gives
\[
 3\int I(z)^2\,d\sigma(z)\le \frac2\pi+
 \left(1-\frac2\pi\right)
 \iint(\xi\cdot\eta)^2u(\xi)^4u(\eta)^4\,d\sigma(\xi)d\sigma(\eta)
 =\frac2\pi+\left(1-\frac2\pi\right)\operatorname{tr}(M^2).
\]
Taking the square root proves \eqref{eq:dual-average-bound}.
\end{proof}

\begin{lemma}\label{lem:two-kernel-spectrum}
For the kernel $K$ in \eqref{def:dual-kernel}, the coefficients in \eqref{def:dual-spectrum}
satisfy Theorem~\ref{thm:signed-dual}(ii). Moreover, $\kappa_0=16\sqrt2/(9\pi)$ and for $j\ge1$ we have
\[
 \kappa_j\ge\frac{\sqrt2}{2j+1},\qquad D_j\ge1-\frac{1}{\sqrt2}.
\]
\end{lemma}
\begin{proof}
We first compute $\kappa_j$ in \eqref{def:dual-spectrum}, then compare it with $\sqrt2/(2j+1)$.
For $q_i=4^{-i}\binom{2i}{i}$, we claim that
\begin{equation}
 \kappa_j=\frac{\sqrt2}{\pi}\sum_{i=0}^j
 \frac{q_i q_{j-i}}{[1-(2i-j+\frac{1}{2})^2]^2}. \label{eq:keigen}
\end{equation}
Expanding $(1-ze^{i\theta})^{-1/2}(1-ze^{-i\theta})^{-1/2}$ in
\eqref{eq:legendre-generating} and comparing coefficients of $z^j$ gives
\[
 \mathsf P_j(\cos\theta)=\sum_{k=0}^j q_k q_{j-k}\cos((2k-j)\theta).
\]
Take $\Psi,\mathcal G$ from \eqref{def:dual-kernel}.
In \eqref{eq:zonal-eigenvalue}, set $t=\cos\theta$. Then
$\mathcal G(\cos\theta)\sin\theta=\cos(\theta/2)$ and
$\pi\Psi(\cos\theta)=\mathcal P(\theta):=\sin\theta+(\pi-\theta)\cos\theta$.
Since $\mathcal P''+\mathcal P=2\sin\theta$ and
$\mathcal P'(0)=\mathcal P'(\pi)=\mathcal P(\pi)=0$, two integrations by parts give
\[
 (1-s^2)\int_0^\pi\mathcal P(\theta)\cos(s\theta)\,d\theta
 =2\int_0^\pi\sin\theta\cos(s\theta)\,d\theta
 =\frac{2}{1-s^2},\qquad s\in\mathbb Z+\tfrac12 .
\]
In the Funk--Hecke formula \eqref{eq:zonal-eigenvalue}, the two frequencies
$2i-j\pm1/2$ from the cosine product give equal sums under $i\mapsto j-i$.
This proves \eqref{eq:keigen}, with
\[
 \frac{\pi}{\sqrt2}(\kappa_0,\kappa_1,\kappa_2)
 =\left(\frac{16}{9},\frac{272}{225},\frac{7696}{11025}\right).
\]
For $j=1,2,3$, substitute \eqref{eq:keigen} into $D_j=1+\sqrt2 j-1/\kappa_j$.
Using $31/10<\pi<22/7$ gives the bounds in Theorem~\ref{thm:signed-dual}(ii).

To compare $K$ with $\sqrt2\mathcal G$, write $\Psi(t)=\sum_{\ell\ge0}\gamma_\ell t^\ell$.
Since $\Psi'(t)=1/2+\arcsin(t)/\pi$, all $\gamma_\ell\ge0$,
$(\gamma_0,\gamma_1,\gamma_2)=(1/\pi,1/2,1/(2\pi))$ and
$\sum\gamma_\ell=\Psi(1)=1$, $\sum\ell\gamma_\ell=\Psi'(1)=1$.
The coefficient of $t^k$ in the Taylor series of $\sqrt2(\Psi-1)\mathcal G$, divided by $q_k$, is
\begin{equation}\label{eq:kernel-coefficient-bound}
 \sum_{\ell=0}^k\gamma_\ell\left(\frac{q_{k-\ell}}{q_k}-1\right)-\sum_{\ell>k}\gamma_\ell
 \ge\frac1{2(2k-1)}-\sum_{\ell>k}\gamma_\ell \qquad(k\ge1),
\end{equation}
since $q_k$ decreases and $q_{k-1}/q_k=1+1/(2k-1)$.
For $k=1$ the right side of \eqref{eq:kernel-coefficient-bound} is $1/\pi$. For $k\ge2$, use $\ell\ge k+1$ in the tail and $\sum_\ell\ell\gamma_\ell=1$ to obtain
\[
 (k+1)\sum_{\ell>k}\gamma_\ell\le1-\gamma_1-2\gamma_2=\frac{1}{2}-\frac{1}{\pi}<\frac{1}{4} ,
\]
so $1/[2(2k-1)]-\sum_{\ell>k}\gamma_\ell>0$.
The kernel $(\Psi-1)\mathcal G$ is integrable. Lemma~\ref{lem:zonal-comparison} therefore gives
$\kappa_j/\sqrt2-1/(2j+1)\ge0$ for $j\ge1$. Taking reciprocals gives $\kappa_j^{-1}\le(2j+1)/\sqrt2$. Thus \eqref{def:dual-spectrum} gives $D_j\ge1+\sqrt2 j-(2j+1)/\sqrt2=1-1/\sqrt2$.
\end{proof}

\subsection{Angular averages and low-degree harmonics}
To bound $\langle u^3,K(u^3)\rangle$ in \eqref{eq:dual}, we estimate the variance over $z\in\mathbb S^2$.
With $\mathsf P_j$ from \eqref{def:legendre}, define
\begin{equation}\label{def:angular-coefficients}
\zeta_j=\frac12\int_0^1 t^{\frac{4}{3}}\mathsf P_j(t)\,dt\qquad(j=0,1,\ldots).
\end{equation}
Integration of the first four Legendre polynomials gives
\begin{equation}\label{def:legendre-coefficients}
 \zeta_0=\frac3{14},\quad \zeta_1=\frac3{20},\quad \zeta_2=\frac4{13}\zeta_0,\quad \zeta_3=\frac1{16}\zeta_1 .
\end{equation}
For $0\le\tau\le1$ define
\begin{equation}\label{def:angular-variance}
 \mathcal V(\tau)=5\zeta_2^2\frac{3\tau-1}{2}+\frac{35}{8}\zeta_3^2
       +\frac3{22}-\sum_{j=0}^3(2j+1)\zeta_j^2 .
\end{equation}

\begin{lemma}\label{lem:angular-dual}
Let $u$ be as in Lemma~\ref{lem:two-average}, with $u\in C^\infty(\mathbb S^2)$ and $u>0$.
With $M$ from \eqref{def:integrals} and $\mathcal V$ from \eqref{def:angular-variance}, set
\begin{equation}\label{def:angular-second}
 \tau=\operatorname{tr}(M^2),\qquad S_*=6\sqrt{2\zeta_0\bigl(\zeta_0^2+\mathcal V(\tau)\bigr)}.
\end{equation}
For $K$ in \eqref{def:dual-kernel}, we have
\begin{equation}\label{def:angular-simple}
 \langle u^3,Ku^3\rangle\le
 \min\left\{
 \sqrt{\frac2\pi+\left(1-\frac2\pi\right)\tau},
 S_*
 \right\}.
\end{equation}
\end{lemma}
\begin{proof}
For $z\in\mathbb S^2$, use \eqref{def:signed-parts} and set
\begin{equation}\label{def:angular-function}
 d\mu=u^4d\sigma,\qquad \mathcal D(z)=\int(z\cdot\xi)_+^{\frac43}\,d\mu(\xi).
\end{equation}

In \eqref{eq:two-averaged-norm}, the contributions from the positive and negative parts have equal integrals by $z\mapsto-z$. Thus for $K$ in \eqref{def:dual-kernel}, we have
\[
 \langle u^3,K(u^3)\rangle\le6\sqrt2\int \mathcal D(z)^{\frac{3}{2}}\,d\sigma(z).
\]
To estimate $\int\mathcal D^{3/2}$, we first bound the variance of $\mathcal D$.
By \eqref{def:angular-function} and \eqref{def:angular-coefficients}, $\int\mathcal D=\zeta_0$.
For $Z=\xi\cdot\eta$, write $\E g(Z)=\iint g(\xi\cdot\eta)\,d\mu(\xi)d\mu(\eta)$.
Since $\E Z=|\int\xi\,d\mu|^2=0$, the addition formula for spherical harmonics \cite[Section~1.6]{DaiXu} gives
\begin{equation}\label{eq:angular-series}
 \operatorname{Var}(\mathcal D):=\int_{\mathbb S^2}(\mathcal D(z)-\zeta_0)^2\,d\sigma(z)=
 \sum_{j\ge2}(2j+1)\zeta_j^2\,\E\mathsf P_j(Z).
\end{equation}
The series in \eqref{eq:angular-series} converges absolutely since $|\mathsf P_j|\le1$ and $\sum_j(2j+1)\zeta_j^2<\infty$.
Take $M$ from \eqref{def:integrals} and $\tau,S_*$ from \eqref{def:angular-second}.
Since $\E Z=0$ and $Z\le1$, we have
$\frac14-\E Z^3=\E[(1-Z)(Z+1/2)^2]\ge0$.
Using $\E Z^3\le1/4$ and $\E Z^2=\tau$ in the Legendre polynomials gives
\[
 \E\mathsf P_2(Z)=(3\tau-1)/2,\qquad \E\mathsf P_3(Z)\le5/8.
\]
For $j\ge4$ use $|\mathsf P_j|\le1$. Parseval's identity gives
$\sum_{j\ge0}(2j+1)\zeta_j^2=\tfrac12\int_0^1t^{8/3}\,dt=3/22$,
so \eqref{eq:angular-series} yields $\operatorname{Var}(\mathcal D)\le\mathcal V(\tau)$.
Finally, the Cauchy--Schwarz inequality gives
\[
 \int\mathcal D^{3/2}\le
 \left(\int\mathcal D\int\mathcal D^2\right)^{1/2}
 \le\sqrt{\zeta_0\bigl(\zeta_0^2+\mathcal V(\tau)\bigr)}.
\]
The bound for $\int\mathcal D^{3/2}$ gives $\langle u^3,Ku^3\rangle\le S_*$.
Together with \eqref{eq:dual-average-bound}, we obtain \eqref{def:angular-simple}.
\end{proof}
We sharpen \eqref{eq:dual} by using \eqref{def:critical-f} to relate
$f_0-X_0$ to $f_1$ for $f=\sqrt{\mathcal E(u)}\,u^3$.

For $\kappa_j,D_j$ in \eqref{def:dual-spectrum} and $1-2^{-1/2}\le\vartheta<D_1$, set
\begin{equation}\label{def:c-vartheta}
 c_\vartheta=3\left(\kappa_1-\frac{1}{1+\sqrt2-\vartheta}\right)>0.
\end{equation}
\begin{lemma}\label{lem:dual-j01}
Let $u$ satisfy the hypotheses of Theorem~\ref{thm:two-first-r}.
Take $b$ from \eqref{def:critical-f}, $\mathcal E$ from \eqref{def:quadratic-energy},
$X_0$ from \eqref{def:two-X} and $E_*,E_1,E_j$ from \eqref{def:spectral-ratios}.
Let $\kappa_0,D_1,D_j$ be as in \eqref{def:dual-spectrum},
$c_\vartheta$ as in \eqref{def:c-vartheta} and $S_*$ as in \eqref{def:angular-second}.
For $1-2^{-1/2}\le\vartheta<D_1$ and $H\ge |b|/\mathcal E(u)$, we have
\begin{equation}\label{eq:dual-j01}
 1-S_*+E_*\left(\vartheta E_1+\sum_{j\ge2}\frac{D_jE_j}{j}\right)
 \le (1-\kappa_0)X_0^2\frac{H^2+c_\vartheta}{\kappa_0H^2+c_\vartheta}.
\end{equation}
\end{lemma}
\begin{proof}
With $X,X_0,X_1$ from \eqref{def:two-X} and $\mathcal E$ from \eqref{def:quadratic-energy}, set $f=\sqrt{\mathcal E(u)}\,u^3$.
Integrating \eqref{def:critical-f} gives
$X_0-f_0=(b/\mathcal E(u))\cdot\int\xi f$.
Since $\{\sqrt3\,\xi_i\}_{i=1}^3$ is an orthonormal basis of $\mathcal H_1$ in
\eqref{def:harmonic-projection}, for $H\ge |b|/\mathcal E(u)$ we have
\begin{equation}\label{eq:dual-mean}
 3(X_0-f_0)^2\le 3H^2\left|\int\xi f\right|^2=H^2\|f_1\|_2^2.
\end{equation}
To use \eqref{eq:dual-mean}, we complete the square in $X_1$ instead of $f_1$.
For $j=1$, completing the square in \eqref{eq:dual-degree-j} and using \eqref{def:c-vartheta} gives
\[
 \mathcal B_1+\vartheta\|X_1\|_2^2
 =-(1+\sqrt2-\vartheta)\left\|X_1-\frac{f_1}{1+\sqrt2-\vartheta}\right\|_2^2
 -\frac{c_\vartheta}{3}\|f_1\|_2^2.
\]
Take $\kappa_0,D_j$ from \eqref{def:dual-spectrum}.
By \eqref{eq:dual-mean}, write $f_0=X_0+Hv$ with $3v^2\le\|f_1\|_2^2$
(take $v=0$ if $H=0$). Combining the contributions from degrees $0$ and $1$ and completing the square in $v$ give
\[
\begin{aligned}
 &(1-\kappa_0)f_0^2-(f_0-X_0)^2+\mathcal B_1+\vartheta\|X_1\|_2^2\\
 &\quad\le (1-\kappa_0)X_0^2+2(1-\kappa_0)HX_0v-(\kappa_0H^2+c_\vartheta)v^2\\
 &\quad\le (1-\kappa_0)X_0^2\frac{H^2+c_\vartheta}{\kappa_0H^2+c_\vartheta}.
\end{aligned}
\]
Take $S_*$ from \eqref{def:angular-second} and $K$ from \eqref{def:dual-kernel}.
For $j\ge2$, \eqref{eq:dual-degree-j} and \eqref{def:two-projections} give
$\mathcal B_j\le-D_jE_*E_j/j$. Substitution in \eqref{eq:dual-full} and
$\langle u^3,K(u^3)\rangle\le S_*$ from \eqref{def:angular-simple} prove \eqref{eq:dual-j01}.
\end{proof}

\section{\texorpdfstring{Instability in dimension two}{Instability in dimension two}}\label{sec:two-cases}
Let $u$ satisfy the hypotheses of Theorem~\ref{thm:two-first-r}, with $m=\lambda_{\max}(M)$
and $r$ as in \eqref{def:integrals} and \eqref{def:directional}. Write $h=1-2^{-1/2}$ throughout this section.
Since $\operatorname{tr}M=1$, we have $1/3\le m<1$.
For $m\le2/3$, we use \eqref{eq:dual-j01} to contradict $r<3/4$
from Theorem~\ref{thm:two-first-r}, without using \eqref{def:stability-f}.
In the proofs of Lemmas~\ref{lem:middle-exclusion} and~\ref{lem:upper-exclusion}, we use \eqref{eq:dual} to obtain
$r>3/8$ for $2/3<m\le6/7$ and $r>8(1-m)/3$ for $6/7<m<1$.
Each lemma uses its lower bound on $r$ to show $Q(\Phi_z,\Phi_z)<0$ for
$z\in\mathbb S^2$ with $Mz=mz$, contrary to \eqref{def:stability-f}.

\subsection{The range \texorpdfstring{$1/3\le m\le2/3$}{1/3 <= m <= 2/3}}
Take $\vartheta=1/2$ in \eqref{def:c-vartheta} and set
\begin{equation}\label{def:low-g}
 g_1=\tfrac14,\qquad g_2=\tfrac23 .
\end{equation}
We use \eqref{eq:two-weighted-first} to control the contribution of $E_1$ in \eqref{eq:dual-j01}.
\begin{lemma}\label{lem:low-exclusion}
Let $u$ satisfy the hypotheses of Theorem~\ref{thm:two-first-r} and let $m=\lambda_{\max}(M)$ be as in \eqref{def:integrals}. Then $m>2/3$.
\end{lemma}
\begin{proof}
Take $m,M$ from \eqref{def:integrals}, $r,E_*$ from \eqref{def:two-normalization} and $G,E_1$ from \eqref{def:spectral-ratios}.
Suppose $m\le2/3$. By Theorem~\ref{thm:two-first-r}, $0<r<3/4$.
Since $1/3\le m\le2/3$ and $\lambda_2(M)+\lambda_3(M)=1-m$, we have
$\tau=\operatorname{tr}(M^2)\le m^2+(1-m)^2\le5/9$.
With $\zeta_2$ from \eqref{def:angular-coefficients}, \eqref{def:angular-variance}
gives $\mathcal V'(\tau)=15\zeta_2^2/2>0$.
Thus \eqref{def:angular-second} gives
\begin{equation}\label{def:low-S}
 S_*\le S:=6\sqrt{2\zeta_0\bigl(\zeta_0^2+\mathcal V(5/9)\bigr)} .
\end{equation}

For $X_0$ in \eqref{def:two-X}, set $P=r(1+r)/2$ and $\varepsilon_r=G-r/\sqrt2\ge0$.
By \eqref{def:two-projections} and \eqref{eq:two-weighted-first},
\begin{equation}\label{eq:low-delta-bounds}
 X_0^2=P-E_*\varepsilon_r,\qquad PE_1=X_0^2E_1+E_*\varepsilon_r E_1\le(9r/2+E_*)\varepsilon_r .
\end{equation}
For $g_1,g_2$ in \eqref{def:low-g}, set $g(r)=g_1+(g_2-g_1)r^2$.
By Theorem~\ref{thm:signed-dual}(ii),
$3g_1/4\le1/2-h$, $g_2/2\le D_2-h$ and $g_2/4\le D_3-h$.
Since $G-1/4\le3E_1/4+E_2/4+E_3/12$ and $D_j\ge h$, we have
\[
 \frac{E_1}{2}+\sum_{j\ge2}\frac{D_jE_j}{j}
 \ge hG+g(r)(G-1/4)-\frac34(g_2-g_1)r^2E_1 .
\]
Take $\kappa_0$ from \eqref{def:dual-spectrum} and $c_{1/2}$ from \eqref{def:c-vartheta}.
For $b$ in \eqref{def:critical-f}, \eqref{def:two-multiplier} gives
\[
 \frac{|b|}{\mathcal E(u)}\le H:=\frac{(1-r)(1-7r/(15\sqrt2))}{d_{2/3}},\qquad
 \frac{H^2+c_{1/2}}{\kappa_0H^2+c_{1/2}}\le1+\frac{(1-\kappa_0)H^2}{c_{1/2}}.
\]
In \eqref{eq:dual-j01}, use $\vartheta=1/2$ and
$X_0^2(1+(1-\kappa_0)H^2/c_{1/2})\le P(1+(1-\kappa_0)H^2/c_{1/2})-E_*\varepsilon_r$.
By \eqref{eq:low-delta-bounds}, we obtain
\begin{equation}\label{def:low-Fi}
\begin{aligned}
 0&\le F_*(r)-\frac{2E_*\varepsilon_r}{1+r}\mathcal C_2(r),\\
 F_*(r)&=S-1+(1-\kappa_0)P\left(1+\frac{(1-\kappa_0)H^2}{c_{1/2}}\right)-E_*\left[h\frac r{\sqrt2}+g(r)\left(\frac r{\sqrt2}-\frac14\right)\right],\\
 \mathcal C_2(r)&=\frac{1+r}{2}\left[1-\kappa_0+h+g(r)\right]
 -\frac34(g_2-g_1)r(9r/2+E_*).
\end{aligned}
\end{equation}
Since $E_*=(1-r)/\sqrt2$, we have
$\mathcal C_2''(r)=(g_2-g_1)[1+3r-\frac32(9/2-1/\sqrt2)]<0$.
Thus $\mathcal C_2(r)\ge\min\{\mathcal C_2(0),\mathcal C_2(3/4)\}>0$.

It remains to bound $F_*$. Put $\nu=7/(15\sqrt2)$ and
$k=(1-\kappa_0)^2/(2c_{1/2}d_{2/3}^2)$. Since $0<\nu<1/2$ and $\nu>1/5$, differentiation gives
\[
 \max_{0\le r\le1}(1+r)(1-\nu r)^2
 =\frac{4(1+\nu)^3}{27\nu}.
\]
Both $1-\kappa_0<1/5$ and $4k(1+\nu)^3/(27\nu)<1/8$ follow on replacing
$\pi$ by its upper bound $1571/500$, since $1-\kappa_0$ increases and
$c_{1/2}$ decreases with $\pi$. Thus $k(1+r)(1-\nu r)^2<1/8$ and $F_*(r)\le F(r)$, where
\[
 F(r)=S-1+\frac{r(1+r)}{10}+\frac{r(1-r)^2}{8}
 -\frac{1-r}{\sqrt2}
 \left[h\frac r{\sqrt2}+g(r)\left(\frac r{\sqrt2}-\frac14\right)\right].
\]
Differentiating twice gives
\[
 F''(r)=\frac{19}{20}-\frac{19\sqrt2}{48}
 -\left(\frac12+\frac{5\sqrt2}{16}\right)r+\frac52r^2
 >\frac13-r+\frac52r^2>0.
\]
By \eqref{def:legendre-coefficients} and \eqref{def:low-S}, $S^2<(457/500)^2$.
Using $\sqrt2<17/12$, we obtain
\[
 F(0)=S-1+\frac{\sqrt2}{32}<0,\qquad
 F(3/4)=S-1+\frac{127\sqrt2-21/5}{2048}<0.
\]
Thus $F_*(r)\le F(r)\le\max\{F(0),F(3/4)\}<0$, contradicting
$F_*(r)\ge0$ from \eqref{def:low-Fi}. Hence $m>2/3$.
\end{proof}

\subsection{The range \texorpdfstring{$2/3\le m\le6/7$}{2/3 <= m <= 6/7}}
We first derive a dual estimate for both remaining ranges of $m$.
For $j\ge1$, let $v_j=\|X_j\|_2^2$ with $X_j$ from \eqref{def:two-X}.
Write $\delta=D_1-h$ with $D_1$ from \eqref{def:dual-spectrum}, and define
\begin{equation}\label{def:middle-polynomials}
 F(m)=q+\frac{q^2}{2},\qquad q=\left(1-\frac{2}{\pi}\right)m(1-m).
\end{equation}
Using $\operatorname{tr}(M^2)\le m^2+(1-m)^2$ in \eqref{eq:dual-average-bound} gives
\[
 1-\langle u^3,K(u^3)\rangle\ge1-\sqrt{1-2q}\ge F(m).
\]
For the second inequality, $0\le q\le1/4$ ensures $1-F(m)>0$, and
\[
 (1-F(m))^2-(1-2q)=q^3+\frac{q^4}{4}\ge0.
\]

Set $f_0=\sqrt{\mathcal E(u)}\int u^3$. By Cauchy--Schwarz, we have
\[
 f_0^2\le\mathcal E(u)\int u^2\int u^4=r\mathcal E(u)^2\le r.
\]
Thus the contribution from degree zero in \eqref{eq:dual} satisfies
\[
 (1-\kappa_0)f_0^2-(f_0-X_0)^2
 =(\kappa_0^{-1}-1)X_0^2-\kappa_0(f_0-X_0/\kappa_0)^2
 \le\min\{(1-\kappa_0)r,(\kappa_0^{-1}-1)X_0^2\}.
\]
By Theorem~\ref{thm:signed-dual}(ii), $D_2>D_1>h$ and $D_j\ge h$ for $j\ge3$.
Since $\sum_{j\ge1}v_j=E_*G$ by \eqref{def:two-projections}, \eqref{eq:dual} yields
\begin{equation}\label{eq:interval-dual}
 F(m)+hE_*G+\delta(v_1+v_2)
 \le\min\{(1-\kappa_0)r,(\kappa_0^{-1}-1)X_0^2\}.
\end{equation}
We use the first bound in Lemma~\ref{lem:middle-exclusion} and the second in
Lemma~\ref{lem:upper-exclusion}.

\begin{lemma}\label{lem:middle-exclusion}
Let $u$ satisfy the hypotheses of Theorem~\ref{thm:two-first-r} and let $m=\lambda_{\max}(M)$ be as in \eqref{def:integrals}.
If $2/3\le m\le6/7$, then $u$ does not satisfy \eqref{def:stability-f}.
\end{lemma}
\begin{proof}
Assume \eqref{def:stability-f}. Take $F$ from \eqref{def:middle-polynomials}
and $\kappa_0$ from \eqref{def:dual-spectrum}.

\emph{Step 1. Prove $r>3/8$.}
For $c=m/[c_0(1-m)]$ in \eqref{def:variance-c}, the function
$m\mapsto(c-2)_+^2/(4c)$ is convex since $m\mapsto c$ is convex and
$c\mapsto(c-2)_+^2/(4c)$ is convex and nondecreasing.
At $m=2/3$ we have $c<2$, and at $m=6/7$ we have $c<18/5$.
Since $(18/5-2)^2/(4\cdot18/5)<4/21$, convexity gives
\[
 \frac{(c-2)_+^2}{4c}\le m-\frac23 .
\]
By \eqref{eq:scalar-phi} and $1/(2+y)\ge1/2-y/4$ for $y\ge0$,
\begin{equation}\label{def:middle-ranges}
 \frac{G}{\sqrt2\,r}\ge\frac1{2+m-2/3}
 \ge\phi(m):=\frac12-\frac14\left(m-\frac23\right)>\frac49.
\end{equation}
Thus $E_*G\ge\phi(m)r(1-r)$. Since $F$ decreases with $m$ and
$1-\kappa_0>\frac49(1-2^{-1/2})$, for $r\le3/8$ we would have by \eqref{eq:interval-dual}
\[
 F(6/7)\le F(m)\le
 r\left[1-\kappa_0-\frac49(1-2^{-1/2})(1-r)\right]
 \le\frac38\left[1-\kappa_0-\frac5{18}(1-2^{-1/2})\right]<F(6/7).
\]
Hence $r>3/8$.

\emph{Step 2. Bound the second variation.}
Choose $e\in\mathbb S^2$ with $Me=me$ and take $D,T$ from \eqref{def:directional}.
To sharpen the estimate for $D$, separate the contributions from $j=1,2$ in \eqref{eq:coordinate-bound}.
With $v_j$ and $\delta$ as in \eqref{eq:interval-dual}, we obtain
\[
 \frac r3-D\ge\sum_{j\ge1}\left(\frac13-\frac1{2j+3}\right)v_j
 \ge\frac2{15}v_1+\frac4{21}v_2+\frac29\sum_{j\ge3}v_j .
\]
Since $\sum_{j\ge1}v_j=E_*G$ and $2/63<4/45$, the first bound in
\eqref{eq:interval-dual} and $E_*G\ge\phi(m)r(1-r)$ from \eqref{def:middle-ranges} give
\begin{equation}\label{def:middle-B-H}
\begin{aligned}
 D&\le\frac r3-\frac{2E_*G}{9}+\frac4{45}v_1+\frac2{63}v_2\le H(m,r),\\
 H(m,r)&=\frac r3-\frac29\phi(m)r(1-r)+\frac4{45\delta}\left[(1-\kappa_0)r-F(m)-(1-2^{-1/2})\phi(m)r(1-r)\right].
\end{aligned}
\end{equation}
With $0<t=(1-m)/(4m)\le1/8$ from \eqref{def:coordinate} and $d_m$ from \eqref{def:two-multiplier}, set
\begin{equation}\label{def:middle-functions}
 k(m)=\sqrt2(1+t)^2,\qquad W(m)=\frac{m(1-m)}{2d_m}.
\end{equation}
For $b$ in \eqref{def:critical-f}, we use \eqref{eq:centered-vector-third}, \eqref{def:two-multiplier} and $G\ge\sqrt2\,\phi(m)r$ to obtain
\[
 (1/2-2t^2)T\le |T|/2\le\frac{m(1-m)|b|}{2\mathcal E(u)}
 \le W(m)(1-r)\left(1-\frac{7\sqrt2\,\phi(m)r}{15}\right).
\]
For $Q$ in \eqref{def:quadratic-form} and $\Phi_e$ in \eqref{def:coordinate}, use $\ell=(1-2^{-1/2})rm/[1-(2-\sqrt2)r]$ from \eqref{eq:hermite} in \eqref{eq:remove-Y}.
Since $m(1+2t)=(1+m)/2$, \eqref{def:stability-f} gives
\begin{equation}\label{def:middle-J}
\begin{aligned}
 0&\le\frac{Q(\Phi_e,\Phi_e)}{\mathcal E(u)}\le -\Omega(m,r),\\
 \Omega(m,r)&=\frac{(1-2^{-1/2})r}{2}\left(1+\frac{1+m}{1-(2-\sqrt2)r}\right)
 +\frac{(1-m)^2}{8m}\\
 &\quad-W(m)(1-r)\left(1-\frac{7\sqrt2\,\phi(m)r}{15}\right)-k(m)H(m,r).
\end{aligned}
\end{equation}

\emph{Step 3. Prove $\Omega(m,r)>0$.}
Set $m=2/3+4z/21$ and $r=3/8+y$, with $0\le z\le1$ and $y>0$.
The product on the left of \eqref{eq:middle-polynomial} is a polynomial of degree
at most $7$ in $z$ and $3$ in $y$.
\begin{equation}\label{eq:middle-polynomial}
 600m^2d_m[1-(2-\sqrt2)r]\Omega(m,r)
 =\sum_{i=0}^7\sum_{j=0}^3 p_{ij}z^i(1-z)^{7-i}y^j .
\end{equation}
To compute $p_{ij}$, substitute $z=x/(1+x)$ into the left side of
\eqref{eq:middle-polynomial} and multiply by $(1+x)^7$. Then $p_{ij}$ is the
coefficient of $x^iy^j$. Substituting \eqref{def:middle-polynomials},
\eqref{def:middle-B-H} and \eqref{def:middle-functions} gives
\[
 p_{00}>1,\qquad p_{01}>-7,\qquad p_{03}>60,\qquad
 p_{ij}>0\quad\bigl((i,j)\ne(0,1)\bigr).
\]
Equivalently, recover $p_{ij}$ by interpolating the transformed polynomial
at $x=k/7$ and $y=l/3$ for $0\le k\le7$ and $0\le l\le3$.
For rigorous bounds on $p_{ij}$ in \eqref{eq:middle-polynomial} and
$\beta_{ik}$ in \eqref{def:four-expansion},
one may enclose each square root between
consecutive multiples of $10^{-32}$ by squaring. For $\pi$, use
$\pi=16\arctan(1/5)-4\arctan(1/239)$ and the $23$rd and $24$th
partial sums of the alternating series for each arctangent.
For $i=0$, the arithmetic--geometric mean inequality gives
\[
 \sum_{j=0}^3p_{0j}y^j> \frac12+\frac12+60y^3-7y
 \ge(3\sqrt[3]{15}-7)y>0 .
\]
Thus \eqref{eq:middle-polynomial} gives $\Omega(m,r)>0$, contrary to \eqref{def:middle-J}.
\end{proof}

\subsection{The range \texorpdfstring{$6/7\le m<1$}{6/7 <= m < 1}}
We use the lower bound $r>8(1-m)/3$ from the dual inequality to estimate
the contribution of $T$ in \eqref{eq:remove-Y}.
\begin{lemma}\label{lem:upper-exclusion}
Let $u$ satisfy the hypotheses of Theorem~\ref{thm:two-first-r} and let $m=\lambda_{\max}(M)$ be as in \eqref{def:integrals}.
If $6/7\le m<1$, then $u$ does not satisfy \eqref{def:stability-f}.
\end{lemma}
\begin{proof}
Assume \eqref{def:stability-f} and, for $m$ in \eqref{def:integrals}, put $s=1-m\in(0,1/7]$.

\emph{Step 1. Prove $r>8s/3$.}
Let $X_0$ be as in \eqref{def:two-X} and $G$ as in \eqref{def:spectral-ratios}.
By \eqref{def:two-normalization} and \eqref{def:two-projections},
$r-X_0^2=E_*G=(1-r)G/\sqrt2$. By \eqref{eq:scalar-phi} and $d_m=1+(\Gamma_2-1)s$ from \eqref{def:two-multiplier}, we obtain
\begin{equation}\label{def:upper-phi}
 \frac{E_*G}{r}\ge (1-r)\phi(r),\qquad
 \phi(r)=\frac1{2+\frac{(1-s)(1-r)}{(1+(\Gamma_2-1)s)^2}}.
\end{equation}
Here $\Gamma_2=3/2+\sqrt2$ by \eqref{def:two-coordinate-constants}.

Set $\vartheta=\kappa_0^{-1}-1=9\pi/(16\sqrt2)-1$ by Lemma~\ref{lem:two-kernel-spectrum}.
Using $F(m)\ge q=(1-2/\pi)s(1-s)$ from \eqref{def:middle-polynomials}
and $X_0^2=r-E_*G$ in the second bound of \eqref{eq:interval-dual}, we obtain
\begin{equation}\label{eq:upper-dual}
 \left(1-\frac{2}{\pi}\right)s(1-s)\le\vartheta r-(\vartheta+1-2^{-1/2})E_*G.
\end{equation}
Substituting $r=8s/3$ into \eqref{def:upper-phi}, the inequality
$\phi(8s/3)\ge(1+2s)/3$ reduces to the nonnegativity of the difference below.
Since $\Gamma_2-1>15/8$ and $1-4s>0$,
\[
 \begin{aligned}
 &(1-4s)\bigl(1+(\Gamma_2-1)s\bigr)^2
 -(1+2s)(1-s)\left(1-\frac{8s}{3}\right)\\
 &\quad\ge (1-4s)\left(1+\frac{15s}{4}+\frac72s^2\right)
 -(1+2s)(1-s)\left(1-\frac{8s}{3}\right)\\
 &\quad=\frac{s}{12}(17-82s-232s^2)>0
 \qquad (0<s\le1/7).
 \end{aligned}
\]

Suppose $r\le8s/3$. Since $y/(2+my/d_m^2)$ increases for $y\ge0$, taking $y=1-r\ge1-8s/3$ in \eqref{def:upper-phi} gives
\[
 \frac{E_*G}{r}\ge\left(1-\frac{8s}{3}\right)\frac{1+2s}{3}
 =\frac{3-2s-16s^2}{9}>\frac14.
\]
Dividing \eqref{eq:upper-dual} by $s$ and using $r/s\le8/3$ gives
\[
 \frac67\left(1-\frac2\pi\right)\le\left(1-\frac2\pi\right)(1-s)
 \le\frac83\left[\vartheta-\frac14(\vartheta+1-2^{-1/2})\right]<\frac67\left(1-\frac2\pi\right).
\]
Hence $r>8s/3$. Since $\phi$ is increasing, \eqref{def:upper-phi} gives
\[
 \frac{E_*G}{r}\ge(1-r)\phi(8s/3)\ge\frac{(1-r)(1+2s)}3.
\]

\emph{Step 2. Reduce the estimate for $Q$ to $r=8s/3$.}
Choose $z\in\mathbb S^2$ with $Mz=mz$. For $b$ in \eqref{def:critical-f}, write $b_\perp=b-(b\cdot z)z$ and $y=|b\cdot z|/\mathcal E(u)$.
On $z^\perp$, both eigenvalues of $M$ are at most $\lambda_2(M)+\lambda_3(M)=1-m$.
Projecting \eqref{eq:conformal-multiplier} onto $z^\perp$ gives
\[
 m|b_\perp|\le |(I-M)b_\perp|\le (2-\sqrt2)\|u\|_2^2=(2-\sqrt2)r\mathcal E(u).
\]
Take $e=z$ in \eqref{def:coordinate} and \eqref{def:directional}. Then $t=s/(4m)$. Set $Z=1/2-2t^2\in(0,1/2]$.
By \eqref{eq:centered-vector-third} and the concavity of the square root, we obtain
\[
 \begin{aligned}
 Z|T|&\le\frac{ms}{2}\sqrt{\left(\frac{(2-\sqrt2)r}{m}\right)^2+y^2}\\
 &\le (1-2^{-1/2})rs+\frac{m^2s}{8(1-2^{-1/2})r}y^2
 \le (1-2^{-1/2})rs+2m^2y^2 ,
 \end{aligned}
\]
where $s/r<3/8$ and $1-2^{-1/2}>1/4$.
In \eqref{eq:remove-Y}, use the full lower bound \eqref{eq:hermite} for $\mathcal R$ in \eqref{def:directional-R}.
The resulting coefficient of $y^2$ is $2m^2[1-(1+2t)^3/(1-(2-\sqrt2)r)]\le0$.
By \eqref{eq:spectral-commutator}, $D\le r/3-2E_*G/15$. Thus for $Q$ in \eqref{def:quadratic-form}, $Q(\Phi_z,\Phi_z)/(\mathcal E(u)r)\le \mathcal K(r)$, where
\begin{equation}\label{def:upper-K}
 \mathcal K(r)=\sqrt2(1+t)^2\left[\frac{1}{3}-\frac{2(1+2s)(1-r)}{45}\right]
 -(1-2^{-1/2})\left[\frac{1}{2}-s+\frac{1-\frac{s}{2}}{1-(2-\sqrt2)r}\right]
 -\frac{s^2}{8(1-s)r}.
\end{equation}
For $8s/3\le r\le1$, differentiate \eqref{def:upper-K} and use
$s/r\le3/8$ and $(1-(2-\sqrt2)r)^{-2}\ge1$ to obtain
\begin{equation}\label{eq:upper-K-derivative}
 \begin{aligned}
 \mathcal K'(r)&\le
 \frac{2\sqrt2(1+2s)}{45}\left(1+\frac{s}{4(1-s)}\right)^2
 +\frac{1}{8(1-s)}\left(\frac38\right)^2
 -2(1-2^{-1/2})^2\left(1-\frac{s}{2}\right)<0 .
 \end{aligned}
\end{equation}
The upper bound in \eqref{eq:upper-K-derivative} increases with $s$ and is negative at $s=1/7$.
Thus $\mathcal K(r)<\mathcal K(8s/3)$.

\emph{Step 3. Prove $\mathcal K(8s/3)<0$.}
At $r=8s/3$, we have
\[
 -\frac{s^2}{8(1-s)r}=-\frac{3s}{64(1-s)}\le-\frac{3s}{64}.
\]
Thus \eqref{def:upper-K} gives $\mathcal K(8s/3)\le \mathcal K_1(s)-\mathcal K_2(s)$, where
\[
 \begin{aligned}
 \mathcal K_1(s)&=\sqrt2\left(1+\frac{s}{4(1-s)}\right)^2
             \left(\frac{13}{45}+\frac{4s+32s^2}{135}\right),\\
 \mathcal K_2(s)&=(1-2^{-1/2})\left(\frac12-s+\frac{1-\frac{s}{2}}{1-cs}\right)+\frac{3s}{64},\qquad c=\frac{16}{3}(1-2^{-1/2}).
 \end{aligned}
\]
Both factors of $\mathcal K_1$ are positive, increasing and convex, so $\mathcal K_1$ is convex.
Since $c>1/2$, we have $\mathcal K_2''(s)=2(1-2^{-1/2})c(c-1/2)/(1-cs)^3>0$.
Let $\ell$ be the tangent to $\mathcal K_2$ at $s=1/7$. Then $\ell\le \mathcal K_2$ and
$\ell-\mathcal K_1$ is concave. Substituting $s=0$ and $s=1/7$ gives
\begin{equation}\label{eq:upper-gap}
 \begin{aligned}
 \mathcal K_2(s)-\mathcal K_1(s)&\ge\ell(s)-\mathcal K_1(s)\\
 &\ge\min\{\mathcal K_2(1/7)-\tfrac17\mathcal K_2'(1/7)-\mathcal K_1(0),\,\mathcal K_2(1/7)-\mathcal K_1(1/7)\}>0.
 \end{aligned}
\end{equation}

Thus \eqref{eq:upper-K-derivative} gives
\[
 \frac{Q(\Phi_z,\Phi_z)}{\mathcal E(u)r}\le \mathcal K(r)\le \mathcal K(8s/3)\le \mathcal K_1(s)-\mathcal K_2(s)<0 .
\]
Since $\mathcal E(u)r>0$, we have $Q(\Phi_z,\Phi_z)<0$ for every $6/7\le m<1$,
contrary to \eqref{def:stability-f}.
\end{proof}

Lemmas~\ref{lem:low-exclusion}--\ref{lem:upper-exclusion} cover $1/3\le m<1$.
This completes the proof of Theorem~\ref{thm:stable-classification} in dimension two.

\section{Proofs of the main results}\label{sec:main-proofs}
\begin{proof}[Proof of Theorem~\ref{thm:main}]
\emph{Step 1. Prove $I_*=1$ in \eqref{eq:relaxed-minimum}.}
Let $(u,\eta)$ minimize \eqref{eq:relaxed-minimum} and recall $\mathcal E$ from \eqref{def:quadratic-energy}. If $u=0$, Theorem~\ref{thm:reduction} gives, for some $e\in\mathbb S^n$,
\[
 (u,\eta)=\left(0,\frac{\delta_e+\delta_{-e}}{2}\right),\qquad
 \mathcal E(0)+2^{1-\frac1n}\left(\frac12\right)^{\frac{n-1}{n}}=1 .
\]
If $u\ne0$, then $\eta=0$ and Theorem~\ref{thm:stable-classification}
gives $u\equiv c>0$. By \eqref{eq:mx-constraints}, $c^{2n/(n-1)}=1$, so
\[
 (u,\eta)=(1,0),\qquad \mathcal E(1)=1 .
\]
In both cases, \eqref{eq:relaxed-minimum} gives $I_*=1$.

\emph{Step 2. Prove the inequality and characterize equality.}
Let $u\in H^{1/2}(\mathbb S^n)$ be nonzero and satisfy
$\int_{\mathbb S^n}\xi|u|^{\frac{2n}{n-1}}\,d\sigma=0$.
With the norms in \eqref{def:norms}, the function \(v=\frac{u}{\|u\|_{\frac{2n}{n-1}}}\) satisfies
\[  
 \int |v|^{\frac{2n}{n-1}}=1,\qquad
 \int\xi|v|^{\frac{2n}{n-1}}=0 .
\]
Thus $(|v|,0)$ satisfies \eqref{eq:mx-constraints}. By Step~1 and
\eqref{eq:absolute-value}, we have
\[
 1\le\mathcal E(|v|)\le\mathcal E(v)
 =\frac{\mathcal E(u)}{\|u\|_{\frac{2n}{n-1}}^2}.
\]
The bound $\mathcal E(u)\ge\|u\|_{2n/(n-1)}^2$ is \eqref{eq:main} by
\eqref{def:quadratic-energy}. Equality forces $(|v|,0)=(1,0)$ by Step~1
and, by \eqref{eq:absolute-value}, either $v\ge0$ a.e. or $v\le0$ a.e.
Hence $v\equiv\pm1$ and $u\equiv\pm\|u\|_{2n/(n-1)}$. Conversely, every constant
gives equality because $\Lambda1=0$.

\emph{Step 3. Prove optimality of both coefficients.}
Suppose that for some $A,B>0$ and every $u\in H^{1/2}(\mathbb S^n)$ with $\int\xi|u|^{2n/(n-1)}=0$, we have
\begin{equation}\label{eq:optimal-general}
 \|u\|_{\frac{2n}{n-1}}^2\le A\|u\|_2^2+B\langle u,\Lambda u\rangle.
\end{equation}
Taking $u\equiv1$ gives $A\ge1$. For any extension $U\in H^1(B^{n+1})$ of $u$,
the Dirichlet principle gives $|\mathbb S^n|\langle u,\Lambda u\rangle\le\int_{B^{n+1}}|\nabla U|^2$.
Multiply \eqref{eq:optimal-general} by $|\mathbb S^n|^{(n-1)/n}$ and use
$dS=|\mathbb S^n|\,d\sigma$ to obtain
\[
 \left(\int_{\mathbb S^n}|u|^{\frac{2n}{n-1}}\,dS\right)^{\frac{n-1}{n}}
 \le\frac{A\int_{\mathbb S^n}u^2\,dS+B\int_{B^{n+1}}|\nabla U|^2\,dX}{|\mathbb S^n|^{1/n}} .
\]
The mean-zero polynomials of degree at most one on $\mathbb S^n$ are spanned by the
coordinate functions $\xi_1,\ldots,\xi_{n+1}$. Thus
$\int\xi|u|^{2n/(n-1)}=0$ is the case $m=1$ of the condition in
\cite[Proposition~1]{CWW}. Applying the proposition in dimension $n+1$ with
\cite[Proposition~3.1]{HW} gives
\[
 \frac{B}{|\mathbb S^n|^{1/n}}\ge
 \frac{2^{1-1/n}}{(n-1)|\mathbb S^n|^{1/n}}.
\]

Thus $A\ge1$ and $B\ge2^{1-1/n}/(n-1)$, proving optimality in \eqref{eq:main}.
\end{proof}

\begin{proof}[Proof of Corollary~\ref{cor:ball}]
Let $u=\operatorname{Tr}v$ and let $U_u$ be its harmonic extension from
\eqref{def:harmonic}. Since $v-U_u$ has zero trace, weak harmonicity of $U_u$ gives
\begin{equation}\label{eq:ball-energy-split}
 \int_{B^3}|\nabla v|^2\,dx
 =\int_{B^3}|\nabla U_u|^2\,dx+\int_{B^3}|\nabla(v-U_u)|^2\,dx .
\end{equation}
Apply \eqref{eq:main} with $n=2$. Using $d\sigma=dS/(4\pi)$ from \eqref{def:measures}
and the energy identities \eqref{def:dirichlet-integral} and \eqref{eq:ball-energy-split},
we obtain \eqref{eq:ball-original}.
If equality holds in \eqref{eq:ball-original}, then $u$ is constant by
\eqref{eq:main} and $\nabla(v-U_u)=0$ by \eqref{eq:ball-energy-split}.
Since $v-U_u$ has zero trace, $v=U_u$ is constant.
Conversely, every constant gives equality. Taking $v=U_u$ reduces
\eqref{eq:ball-original} to \eqref{eq:main} for $n=2$ after normalization,
which proves optimality of both coefficients in \eqref{eq:ball-original}.
\end{proof}

\paragraph{Acknowledgements.}
Yimei Li is supported by the National Natural Science Foundation of China
(Grant No.~12371200).

\begin{center}
\large\textsc{Declaration of AI use}
\end{center}
The author used ChatGPT to help find and check references, review mathematical
arguments, simplify proofs, verify algebraic calculations, and edit and typeset
the manuscript. The author takes full responsibility for the mathematical
results and all other content of this paper.

\bigskip
\noindent\begin{minipage}{\linewidth}
\small
\textbf{Yimei Li}\\
School of Mathematics and Statistics, Beijing Jiaotong University, Beijing 100044, China\\
E-mail: \href{mailto:liyimei@bjtu.edu.cn}{\nolinkurl{liyimei@bjtu.edu.cn}}
\end{minipage}
\end{document}